\documentclass[a4paper,11pt]{article}
\usepackage[T1]{fontenc}
\usepackage{mathpazo,amsmath,amsthm,amsfonts,amssymb,graphicx,float,microtype,thmtools,underscore,mathtools,xurl,thm-restate}
\usepackage[dvipsnames,svgnames,table]{xcolor}
\definecolor{darkgreen}{rgb}{0.0,0.5,0.0}
\usepackage{tikz}
\usetikzlibrary{decorations.pathreplacing}
\usepackage[shortlabels]{enumitem}
\setlist[itemize]{topsep=0ex,itemsep=0ex,parsep=0ex}
\setlist[enumerate]{topsep=0ex,itemsep=0ex,parsep=0ex}
\usepackage[unicode=true]{hyperref}
\hypersetup{
colorlinks,
breaklinks=true,
linkcolor={Navy},
citecolor={Navy},
urlcolor={Navy},
pdftitle={Iterated Treewidth}}
\usepackage[capitalise, compress, nameinlink, noabbrev]{cleveref}
\crefname{lem}{Lemma}{Lemmas}
\crefname{rmk}{Remark}{Remarks}
\crefname{thm}{Theorem}{Theorems}
\crefname{cor}{Corollary}{Corollaries}
\newcommand{\defn}[1]{\textcolor{Maroon}{\emph{#1}}}
\newcommand{\mathdefn}[1]{\textcolor{Maroon}{#1}}
\usepackage[longnamesfirst,numbers,sort&compress]{natbib}
\makeatletter
\def\NAT@spacechar{~}
\makeatother
\usepackage[tmargin=25mm,bmargin=25mm,lmargin=25mm,rmargin=25mm]{geometry}
\renewcommand{\baselinestretch}{1.05}
\DeclareMathOperator{\dist}{dist}
\DeclareMathOperator{\bn}{bn}
\DeclareMathOperator{\rad}{rad}
\DeclareMathOperator{\tw}{tw}
\DeclareMathOperator{\pw}{pw}

\DeclareMathOperator{\ltw}{ltw}

\DeclareMathOperator{\pad}{pad}
\DeclareMathOperator{\ttw}{tree-tw}

\DeclareMathOperator{\boxicity}{box}
\DeclarePairedDelimiter{\floor}{\lfloor}{\rfloor}
\DeclarePairedDelimiter{\ceil}{\lceil}{\rceil}

\DeclarePairedDelimiter{\set}{\lbrace}{\rbrace} 

\renewcommand{\epsilon}{\varepsilon}
\renewcommand{\emptyset}{\varnothing}

\renewcommand{\geq}{\geqslant}
\renewcommand{\leq}{\leqslant}

\newcommand{\bP}{\mathbb{P}}

\newcommand{\GG}{\mathcal{G}}

\newcommand{\LL}{\mathcal{L}}
\newcommand{\NN}{\mathbb{N}}

\newcommand{\TT}{\mathcal{T}}

\newcommand{\XX}{\mathcal{X}}

\newcommand{\X}{{\mathcal X}}

\DeclareMathOperator{\ITW}{itw}
\DeclareMathOperator{\IPW}{ipw}
\DeclareMathOperator{\ipw}{\IPW^{\ast}\!}
\DeclareMathOperator{\itw}{\ITW^{\ast}\!}
\newcommand{\bfs}[1]{\textup{bfs}^{\ast}_{#1}}
\newcommand{\BFS}[1]{\textup{bfs}_{#1}}
\newcommand{\lay}[1]{\textup{lay}_{\!#1}^{\ast}}
\newcommand{\LAY}[1]{\textup{lay}_{\!#1}}

\renewcommand{\thefootnote}{\fnsymbol{footnote}}
\theoremstyle{plain}
\newtheorem{thm}{Theorem}[section]
\newtheorem{lem}[thm]{Lemma}
\newtheorem{cor}[thm]{Corollary}
\newtheorem{obs}[thm]{Observation}
\newtheorem{prop}[thm]{Proposition}
\newtheorem*{claim}{Claim}
\crefname{obs}{Observation}{Observations}
\newtheorem*{lem*}{Lemma}
\theoremstyle{definition}
\newtheorem{conj}[thm]{Conjecture}

\newtheorem*{conj*}{Conjecture}
\begin{document}
\title{\vspace*{-12mm}\bf\boldmath\fontsize{18pt}{20pt}\selectfont Iterated Treewidth}

\author{%
Freddie Illingworth\,\footnotemark[2] 
\qquad Nikolai Karol\,\footnotemark[9]
\qquad Chun-Hung Liu\,\footnotemark[3]
\\ 
Piotr Micek\,\footnotemark[4]
\qquad Bojan Mohar\,\footnotemark[5]
\qquad Sergey Norin\,\footnotemark[7] 
\\ 
Raphael Steiner\,\footnotemark[8]
\qquad David~R.~Wood\,\footnotemark[9]
}

\maketitle

{\renewcommand{\baselinestretch}{1}

\footnotetext[2]{Department of Mathematics, University College London, United Kingdom (\textsf{\href{mailto:f.illingworth@ucl.ac.uk}{f.illingworth@ucl.ac.uk}}). Research supported by a Robert Bartnik Visiting Fellowship from the School of Mathematics at Monash University.}

\footnotetext[3]{Department of Mathematics, Texas A\&M University, USA (\textsf{\href{mailto:chliu@tamu.edu}{chliu@tamu.edu}}). Partially supported by NSF under CAREER award DMS-2144042.}

\footnotetext[4]{Department of Theoretical Computer Science, Faculty of Mathematics and Computer Science, Jagiellonian University, Kraków, Poland (\textsf{\href{mailto:piotr.micek@uj.edu.pl}{piotr.micek@uj.edu.pl}}). Research supported by the National Science Center of Poland under grant UMO-2023/05/Y/ST6/00079 within the WEAVE-UNISONO program.}

\footnotetext[5]{Department of Mathematics, Simon Fraser University, Burnaby, BC, Canada (\textsf{\href{mailto:mohar@sfu.ca}{mohar@sfu.ca}}) and FMF, University of Ljubljana, Slovenia. Research supported by NSERC Discovery Grant R832714 (Canada), by the ERC Synergy grant (European Union, ERC, KARST, project number 101071836), and by the Research Core Grant P1-0297 of ARIS (Slovenia).}

\footnotetext[7]{Department of Mathematics and Statistics, McGill University, Montr\'eal, Canada (\textsf{\href{mailto:sergey.norin@mcgill.ca}{sergey.norin\allowbreak@mcgill.ca}}).  Research supported by NSERC.}

\footnotetext[8]{Department of Mathematics, ETH Zürich, Switzerland (\textsf{\href{mailto:raphaelmario.steiner@math.ethz.ch}{raphaelmario.steiner@math.ethz.ch}}).}

\footnotetext[9]{School of Mathematics, Monash University, Melbourne, Australia 
(\textsf{\href{mailto:nikolai.karol@monash.edu}{\{nikolai.karol},\href{mailto:david.wood@monash.edu}{david.wood}\}\allowbreak@monash\allowbreak.edu}). Research of Wood is supported by the Australian Research Council and by NSERC. }
}

\vspace{-3ex}
\begin{abstract}
We introduce and study a recursive variant of treewidth called `iterated treewidth'. A graph has iterated treewidth at most $k$ if it is a complete graph on at most $k$ vertices, or has a tree-decomposition in which every bag induces a subgraph of iterated treewidth at most $k-1$. In a variant in which complete graphs have value $0$, the graphs of value at most $1$ are exactly the chordal graphs, so iterated treewidth measures how far a graph is from being chordal. We also consider iterated pathwidth, and iterated parameters based on layerings and BFS layerings. We bound these parameters for many graph classes, including graphs with given chromatic number, graphs with given maximum degree, graphs with given treewidth, graphs excluding a minor, and random graphs. We also determine, for most pairs of these parameters, whether they are tied or separated.
\end{abstract}

\renewcommand{\thefootnote}{\arabic{footnote}}

\newpage
{\setlength{\parskip}{0pt}\renewcommand{\baselinestretch}{1}\small\tableofcontents}
\newpage

\section{Introduction}
\label{Intro}

Treewidth and pathwidth are the standard measures of how similar a given graph is to a tree or a path. They are fundamental concepts in structural and algorithmic graph theory (see \citep{HW17,Bodlaender98,Reed97} for surveys). For a non-empty tree $T$, a \defn{$T$-decomposition} of a graph\footnote{We consider simple undirected graphs $G$ with vertex-set $V(G)$ and edge-set $E(G)$. For an integer $n\geq 1$, let $[n]:=\{1,\dots,n\}$. For each vertex $v\in V(G)$, let $N_G(v):=\{w\in V(G):vw\in E(G)\}$ and $N_G[v]:=N_G(v)\cup\{v\}$. The \defn{degree} of $v$ is $|N_G(v)|$. Let \defn{$\Delta(G)$} be the maximum degree of $G$. A \defn{clique} in $G$ is a set of pairwise adjacent vertices. Let \defn{$\omega(G)$} be the number of vertices in a largest clique in  $G$.} $G$ is a collection $(B_x:x \in V(T))$ such that:
\begin{itemize}
    \item $B_x\subseteq V(G)$ for each $x\in V(T)$ (each $B_x$ is called a \defn{bag}),
    \item for each edge ${vw \in E(G)}$, there is a node ${x \in V(T)}$ with ${v,w \in B_x}$, and
    \item for each vertex ${v \in V(G)}$, the set $\{ x \in V(T) : v \in B_x \}$ induces a non-empty (connected) subtree of $T$.
\end{itemize}
The \defn{width} of such a $T$-decomposition is ${\max\{ |B_x| : x \in V(T) \}-1}$. A \defn{tree-decomposition} is a $T$-decomposition for some tree $T$. The \defn{treewidth} of a graph $G$, denoted \defn{$\tw(G)$}, is the minimum width of a tree-decomposition of $G$. 
A \defn{path-decomposition} is a $P$-decomposition for some path $P$. The \defn{pathwidth} of a graph $G$, denoted \defn{$\pw(G)$}, is the minimum width of a path-decomposition of $G$. 

The most studied property of a tree-decomposition is its width. However, much recent work has considered other properties of the bags~\citep{Adler06}, including their chromatic number~\citep{Seymour16,HK17,BFMMSTT19,HRWY21}, their independence number~\citep{DMS21,DMS24a,DMS24b,DFGKM24,DKKMMSW24,MR22,AACHSV24}, their diameter \citep{CDN16,Lokshtanov10,BS24,DG07}, their treewidth~\citep{LNW,HW26}, and their pathwidth~\citep{LNW,HHHW}. This paper studies iterated variants of the last two properties, in which the treewidth (or pathwidth) of each bag is itself measured by the same iterated parameter.

\subsection{Iterated Treewidth and Pathwidth}
\label{MainDefinitions}

This subsection defines the four main parameters of the paper ($\ITW$, $\IPW$, $\itw$ and $\ipw$), characterises them in terms of recursive systems of tree-decompositions, and summarises our results about them. 

The \defn{iterated treewidth} of a graph $G$, denoted by \defn{$\ITW(G)$}, is defined as follows. If $G$ is a complete graph, then $\ITW(G):=|V(G)|$. For a non-complete graph $G$, let
\[\ITW(G):= 1 + \min_{(B_x:x\in V(T))} \; \max_{x\in V(T)} \ITW(G[B_x]),\]
where the minimum is taken over all tree-decompositions $(B_x:x\in V(T))$ of $G$. 

The \defn{iterated pathwidth} of a graph $G$, denoted by \defn{$\IPW(G)$},  is defined as follows. If $G$ is a complete graph, then $\IPW(G):=|V(G)|$. For a non-complete graph $G$, let
\[\IPW(G):= 1 + \min_{(B_x:x\in V(P))} \; \max_{x\in V(P)} \IPW(G[B_x]),\]
where the minimum is taken over all path-decompositions $(B_x:x\in V(P))$ of $G$. 

In these definitions, complete graphs are treated separately. The reason is that, in every tree-decomposition of a complete graph, some bag contains all the vertices of the graph (by the Helly property of subtrees of a tree). For a non-complete graph $G$, a tree-decomposition with a bag equal to $V(G)$ gives only the trivial bound $\ITW(G)\leq 1+\ITW(G)$. Hence the minimum may be taken over the tree-decompositions of $G$ in which every bag is a proper subset of $V(G)$. At least one such tree-decomposition exists, since if $u$ and $w$ are non-adjacent vertices of $G$, then $(V(G)\setminus\{u\},V(G)\setminus\{w\})$ is a path-decomposition of $G$. Thus $\ITW$ and $\IPW$ are well-defined by induction on $|V(G)|$.

We also consider the following variants of these definitions, in which the parameter equals $0$ for complete graphs. The same argument shows that these variants are well-defined. If $G$ is a complete graph, then let $\mathdefn{\itw(G)}:=0$. For a non-complete graph $G$, let
\[\mathdefn{\itw(G)} := 1 + \min_{(B_x:x\in V(T))} \; \max_{x\in V(T)} \itw(G[B_x]),\]
where the minimum is taken over all tree-decompositions $(B_x:x\in V(T))$ of $G$. \linebreak 
Similarly, if $G$ is a complete graph, then let $\mathdefn{\ipw(G)}:=0$. For a non-complete graph $G$, let
\[\mathdefn{\ipw(G)} := 1 + \min_{(B_x:x\in V(P))} \; \max_{x\in V(P)} \ipw(G[B_x]),\]
where the minimum is taken over all path-decompositions $(B_x:x\in V(P))$ of $G$. 

By definition, $\itw(G)\leq 1$ if and only if $G$ has a tree-decomposition in which each bag is a clique of $G$, which holds if and only if $G$ is chordal (see \cite[Proposition 12.3.6]{Diestel5}). So $\itw(G)$ can be viewed as a measure of how far $G$ is from being chordal. Similarly, $\ipw(G)\leq 1$ if and only if $G$ has a path-decomposition in which each bag is a clique of $G$, which holds if and only if $G$ is an interval graph. So $\ipw(G)$ can be viewed as a measure of how far $G$ is from being an interval graph.

Unfolding the above definitions leads to the notion of a `recursive system of tree-decompositions', which we now define.
Let $T$ be a tree rooted at a node $r$. The \defn{depth} of each node $x$ in $T$ is $\dist_T(x,r)$. For each node $y$ of $T$ at depth $d\geq 1$ the \defn{parent} of $y$ is the unique neighbour $x$ of $y$ at depth $d-1$, in which case $y$ is a \defn{child} of $x$. Let $G$ be a graph. Associate with each node $x$ of $T$ a set $V_x\subseteq V(G)$ and a tree-decomposition $\TT_x$ of $G[V_x]$, where $V_r=V(G)$. Each bag of each $\TT_x$ is classified as \defn{refined} or \defn{unrefined}, such that for each refined bag $B$ of $\TT_x$ there is a child $y$ of $x$ in $T$ with $V_y=B$. The \defn{depth} of a bag $B$ of $\TT_x$ is $1$ plus the depth of $x$ in $T$. The tree $T$, together with $((V_x,\TT_x):x\in V(T))$, is called a \defn{recursive system of tree-decompositions} of $G$. Its \defn{depth} is the maximum depth of a bag of $\TT_x$, taken over all $x\in V(T)$. A \defn{recursive system of path-decompositions} is a recursive system of tree-decompositions in which each $\TT_x$ is a path-decomposition.

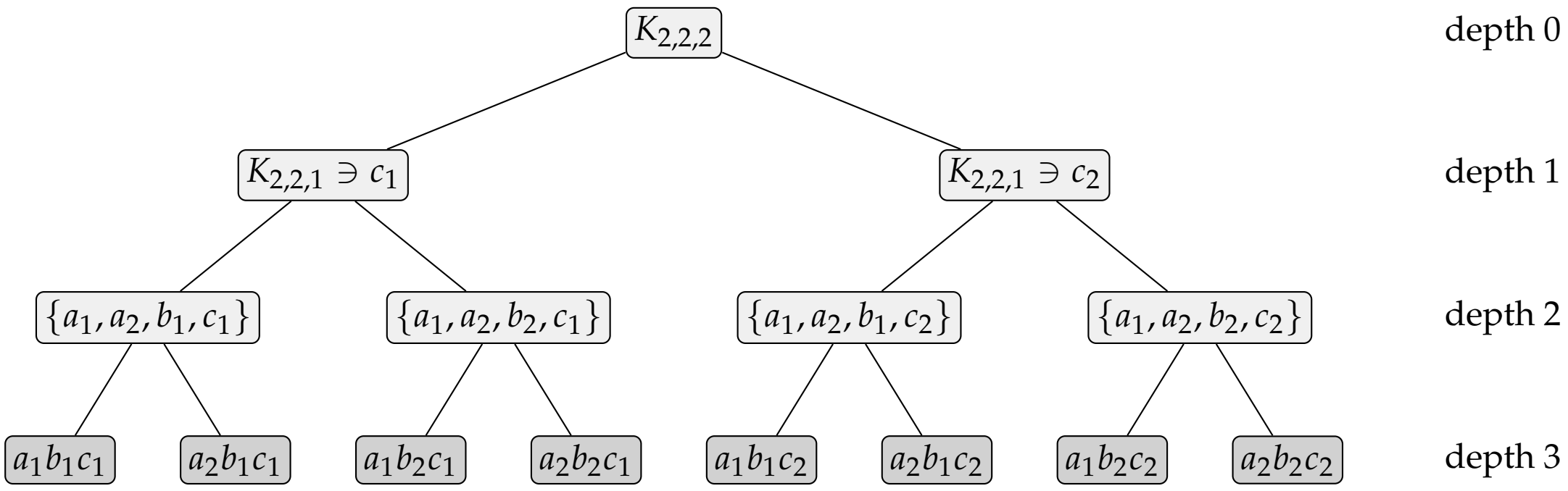
\begin{figure}[ht]
\centering
\begin{tikzpicture}[
  every node/.style={font=\footnotesize},
  bag/.style={draw,rounded corners=2pt,inner sep=2pt,fill=black!6},
  leaf/.style={draw,rounded corners=2pt,inner sep=2pt,fill=black!18},
  level 1/.style={sibling distance=64mm},
  level 2/.style={sibling distance=32mm},
  level 3/.style={sibling distance=16mm},
  level distance=13mm]
\node[bag] {$K_{2,2,2}$}
  child {node[bag] {$K_{2,2,1}\ni c_1$}
    child {node[bag] {$\{a_1,a_2,b_1,c_1\}$}
      child {node[leaf] {$a_1b_1c_1$}}
      child {node[leaf] {$a_2b_1c_1$}}}
    child {node[bag] {$\{a_1,a_2,b_2,c_1\}$}
      child {node[leaf] {$a_1b_2c_1$}}
      child {node[leaf] {$a_2b_2c_1$}}}}
  child {node[bag] {$K_{2,2,1}\ni c_2$}
    child {node[bag] {$\{a_1,a_2,b_1,c_2\}$}
      child {node[leaf] {$a_1b_1c_2$}}
      child {node[leaf] {$a_2b_1c_2$}}}
    child {node[bag] {$\{a_1,a_2,b_2,c_2\}$}
      child {node[leaf] {$a_1b_2c_2$}}
      child {node[leaf] {$a_2b_2c_2$}}}};
\foreach \d/\y in {0/0,1/-1.3,2/-2.6,3/-3.9} \node[anchor=west] at (6.9,\y) {depth $\d$};
\end{tikzpicture}
\caption{A recursive system of path-decompositions of the octahedron $K_{2,2,2}$. Each node is refined into its two children, and the leaves are the eight facial triangles at depth~$3$. Hence $\ipw(K_{2,2,2})\leq 3$ and $\IPW(K_{2,2,2})\leq 6$.}
\label{fig:octahedron}
\end{figure}

By induction on $|V(G)|$, the parameters defined above can be characterised in terms of recursive systems of tree-decompositions. In particular, the following hold for every graph $G$ and integer $k\geq 1$:
\begin{itemize}
    \item $\itw(G)\leq k$ if and only if $G$ is complete or $G$ has a recursive system of tree-decompositions of depth at most $k$ in which each unrefined bag is a clique,
    \item $\ipw(G)\leq k$ if and only if $G$ is complete or $G$ has a recursive system of path-decompositions of depth at most $k$ in which each unrefined bag is a clique,
    \item $\ITW(G)\leq k$ if and only if $G$ is a complete graph with at most $k$ vertices or $G$ has a recursive system of tree-decompositions in which, for each $d\geq 1$, each unrefined bag at depth $d$ is a clique of size at most $k-d$, and
    \item $\IPW(G)\leq k$ if and only if $G$ is a complete graph with at most $k$ vertices or $G$ has a recursive system of path-decompositions in which, for each $d\geq 1$, each unrefined bag at depth $d$ is a clique of size at most $k-d$.
\end{itemize}
We use these characterisations throughout the paper without further mention. We now give a detailed example of a recursive system of path-decompositions. Let $G:=K_{2,2,2}$ be the octahedron, with parts $\{a_1,a_2\}$, $\{b_1,b_2\}$ and $\{c_1,c_2\}$ (see \cref{fig:octahedron}). Then $(V(G)\setminus\{c_2\}$, $V(G)\setminus\{c_1\})$ is a path-decomposition of $G$, in which each bag induces $K_{2,2,1}$. In the bag $V(G)\setminus\{c_2\}$, the path-decomposition $(\{a_1,a_2,b_1,c_1\}$, $\{a_1,a_2,b_2,c_1\})$ has two bags, each inducing $K_{2,1,1}$. In the bag $\{a_1,a_2,b_1,c_1\}$, the path-decomposition $(\{a_1,b_1,c_1\}$, $\{a_2,b_1,c_1\})$ has two bags, each inducing a triangle. Doing the same in every bag gives a recursive system of path-decompositions of $G$ in which the unrefined bags are exactly the eight facial triangles of the octahedron, each at depth $3$. In terms of the parameters, $\ipw(K_3)=0$ and $\IPW(K_3)=3$ by definition. Hence $\ipw(K_{2,1,1})\leq 1$ and $\IPW(K_{2,1,1})\leq 4$. Hence $\ipw(K_{2,2,1})\leq 2$ and $\IPW(K_{2,2,1})\leq 5$. Hence $\itw(G)\leq\ipw(G)\leq 3$ and $\ITW(G)\leq\IPW(G)\leq 6$. These four bounds hold with equality by \cref{CompleteMultipartite,TWH-CompleteMultipartite}.

The four parameters defined above are related as follows.

\begin{lem}
\label{ITWS-ITW-IPWS-IPW}
For every graph $G$, 
\begin{align*}
\itw(G) & \leq \ITW(G) \leq\itw(G)+\omega(G) \\
 \leq \quad & \qquad \leq    \\
 \ipw(G) & \leq   \IPW(G) \leq\ipw(G)+\omega(G).
\end{align*}
\end{lem}

\begin{proof}
The inequalities $\itw(G) \leq \ipw(G)$ and 
$\ITW(G) \leq \IPW(G)$ hold since a path-decomposition is a special type of tree-decomposition. 
The inequalities $\itw(G)  \leq \ITW(G)$ and $\ipw(G)  \leq   \IPW(G)$ follow from the definitions by induction on $|V(G)|$.
We now prove that $\ITW(G) \leq\itw(G)+\omega(G)$. If $G$ is complete, then $\ITW(G)=|V(G)|=\omega(G)$ and $\itw(G)=0$, as desired. Now assume that $G$ is not complete, and let $k:=\itw(G)$.
By the above characterisation, $G$ has a recursive system of tree-decompositions $\XX$ with depth at most $k$ in which each unrefined bag $B$ is a clique. Thus $|B|\leq\omega(G)$. If $B$ has depth $d$, then $d\leq k$, and so $|B|\leq\omega(G)\leq (k+\omega(G))-d$. Hence $\XX$ witnesses that $\ITW(G)\leq k+\omega(G)$. The proof that $\IPW(G) \leq\ipw(G)+\omega(G)$ is analogous.
\end{proof}


\Cref{tab:main} summarises our bounds on $\itw$, $\ITW$, $\ipw$ and $\IPW$ for various graph classes. The tree and path versions are tied, since $\ipw(G)\leq 2\itw(G)$ and $\IPW(G)\leq 2\ITW(G)$ for every graph $G$ (\cref{PW-TW}), so we focus on iterated treewidth. The starting point is chromatic number. Every graph $G$ satisfies $\itw(G)\leq\chi(G)$ and $\ITW(G)\leq\IPW(G)\leq 2\chi(G)$, and complete multipartite graphs show that these bounds are tight (\cref{TWS-ChromaticNumber,TWH-PWH-ChromaticNumber,CompleteMultipartite,TWH-CompleteMultipartite}). Iterated treewidth can be much smaller than chromatic number: complete graphs have $\itw=0$, and there are even triangle-free graphs with unbounded chromatic number and bounded $\itw$ and $\ITW$. But for graphs without structure, the two parameters agree up to a constant factor. This holds for the random graph $G(n,p)$, and for $n$-vertex triangle-free graphs, where the maximum of $\itw$ is $\Theta(\sqrt{n/\log n})$ (\cref{thm:Gnp,thm:triangle-free}).

The picture changes for structured graph classes, where iterated treewidth is far smaller than what colouring alone gives. Our main result in this direction is that every $K_t$-minor-free graph $G$ satisfies $\itw(G)\leq 2t-6$ and $\ITW(G)\leq 2t-4$ for $t\geq 4$ (\cref{KtMinorFree}). By comparison, the best known bound on the chromatic number of such graphs is $O(t)$ with a large hidden constant. Our proof does not use colouring. Instead, it is based on a simple lemma: every $K_t$-minor-free graph has a tree-decomposition in which every bag becomes $K_{t-1}$-minor-free after deleting one vertex (\cref{FindDecomp}). For planar graphs, this approach and boxicity give the exact maxima $\itw=\ipw=3$ and $\ITW=6$, attained by the octahedron $K_{2,2,2}$. Similar improvements over the colouring bounds hold for graphs of bounded treewidth, where $\itw(G)\leq\frac12(\tw(G)+3)$, and for graphs of maximum degree $\Delta\geq 3$, where $\itw(G)\leq\Delta-1$ improves the bound $\Delta$ given by Brooks' Theorem (\cref{BoundsTrewidthPathwidth,itw-MaxDegree}).

\begin{table}[!ht]
\centering
\caption{Maximum of $\itw(G)$, $\ITW(G)$, $\ipw(G)$ and $\IPW(G)$ over all graphs $G$ in a given class. A  `$\leq x$' entry is an upper bound that is not known to be tight. Every other entry is the exact maximum or the set of its possible values.}
\begin{tabular}{l|cccc}
\hline
graph class & $\itw(G)$ & $\ITW(G)$ & $\ipw(G)$ & $\IPW(G)$ \\
\hline
$n$-vertex graphs 
& $\floor{\frac{n}{2}}$ & $n$ & $\floor{\frac{n}{2}}$ & $n$\\
chromatic number $\chi$ 
& $\chi$ & $2\chi$ & $\leq\frac32 \chi$ & $2\chi$\\
maximum degree $\Delta\geq 3$ & $\leq\Delta-1$ & $\Delta+2$ & $\leq\floor{\frac32\Delta}$ & $\leq 2\Delta$\\
trees & $1$ & $3$ & $2$ & $4$\\
treewidth $k$ & $\leq\floor{\frac{1}{2}(k+3)}$ & $k+2$& $\leq 
2\floor{\frac{1}{2}(k+3)}$ & $\leq 2k+4$\\
pathwidth $k$ & $\leq\floor{\frac12(k+3)}$ & $k+2$ & $\leq\floor{\frac12(k+3)}$ & $k+2$\\
planar & $3$ & $6$ & $3$ & $\in\{6,7\}$\\
$K_t$-minor-free ($t \geq 4$) & $\leq 2t-6$ & $\leq 2t-4$ & $\leq 4t-12$ & $\leq 4t-8$ \\
odd-$K_t$-minor-free ($t\geq 4$) & $\leq 4t-8$ & $\leq 5t-9$ & $\leq 8t-16$ & $\leq 10t-18$ \\
\hline
\end{tabular}
\label{tab:main}
\end{table}

\subsection{Iterated Layerings}
\label{Layerings}

This subsection introduces a second family of iterated parameters, in which tree-decompositions are replaced by layerings and BFS layerings. We relate these parameters to those in \cref{MainDefinitions} and then summarise our results about them.

A \defn{layering} of a graph $G$ is a partition $\mathcal{L}=(V_0,V_1,\dots)$ of $V(G)$ such that for every edge $vw\in E(G)$, if $v\in V_i$ and $w\in V_j$, then $|i-j|\leq 1$. For example, if $r$ is a vertex in a connected graph $G$, and $V_i:=\{v\in V(G):\dist_G(r,v)=i\}$ for each $i\geq 0$, then $(V_0,V_1,\dots)$ is a layering of $G$, called the \defn{BFS layering of $G$ rooted at $r$}. Taking a BFS layering is a standard proof technique in graph theory (see \citep{LT79,Baker94,Eppstein-Algo00,DMW17,DJMMUW20} for example). Often one then takes a BFS layering of the subgraph induced by one or more consecutive layers, and iterates (see \citep{KP-DM08,DMW05,BCMPR26,HP25a,Meintrup,PRS94,Wulff-Nilsen14} for example). This idea leads to the following definitions of $\LAY{\ell}$ and $\BFS{\ell}$ for each integer $\ell\geq 1$.

If $G$ is a complete graph, then define $\mathdefn{\LAY{\ell}(G)} :=|V(G)|$.
If $G$ is disconnected and $G_1,\dots,G_k$ are the components of $G$, then define $\mathdefn{\LAY{\ell}(G)} :=\max_{i\in[k]}\LAY{\ell}(G_i)$.
If $G$ is connected and not complete, then define
\begin{align*}
\mathdefn{\LAY{\ell}(G)} := 1+ \min\Big\{ & \min_{r\in V(G)} \LAY{\ell}(G-r),\\
& \min_{\mathcal{L}=(V_0,V_1,\dots)} \max_{i\geq 0} \LAY{\ell}(G[V_i\cup V_{i+1} \cup\dots \cup V_{i+\ell-1}]) \Big\},
\end{align*}
where the inner minimum in the second line is taken over all layerings $\mathcal{L}$ of $G$.

If $G$ is a complete graph, then define $\mathdefn{\BFS{\ell}(G)} \coloneqq |V(G)|$.
If $G$ is disconnected and $G_1,\dots,G_k$ are the components of $G$, then define $\mathdefn{\BFS{\ell}(G)} \coloneqq \max_{i\in[k]}\BFS{\ell}(G_i)$.
If $G$ is connected and not complete, then define
\[\mathdefn{\BFS{\ell}(G)} := 1+ \min_{r\in V(G)} \min\big\{ \BFS{\ell}(G-r),\; \max_{i\geq 0} \BFS{\ell}(G[V_i\cup V_{i+1} \cup\dots \cup V_{i+\ell-1}]) \big\},\]
where $(V_0,V_1,\dots)$ is the BFS layering of $G$ rooted at $r$.

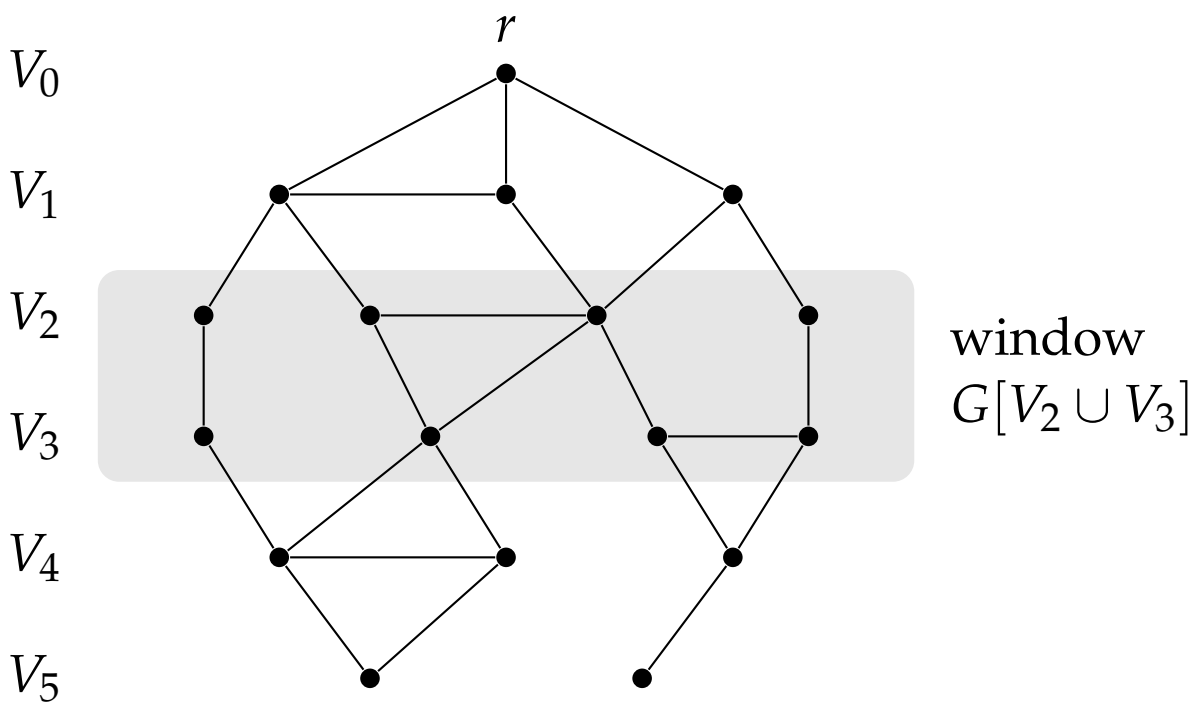
\begin{figure}[ht]
\centering
\begin{tikzpicture}[v/.style={circle,fill,inner sep=1.3pt},every node/.style={font=\small}]
\fill[black!10,rounded corners=4pt] (-0.2,-1.3) rectangle (5.2,-2.7);
\foreach \i in {0,...,5} \node[anchor=east] at (-0.3,-0.8*\i) {$V_{\i}$};
\node[v,label=above:$r$] (r) at (2.5,0) {};
\node[v] (a1) at (1,-0.8) {}; \node[v] (a2) at (2.5,-0.8) {}; \node[v] (a3) at (4,-0.8) {};
\node[v] (b1) at (0.5,-1.6) {}; \node[v] (b2) at (1.6,-1.6) {}; \node[v] (b3) at (3.1,-1.6) {}; \node[v] (b4) at (4.5,-1.6) {};
\node[v] (c1) at (0.5,-2.4) {}; \node[v] (c2) at (2,-2.4) {}; \node[v] (c3) at (3.5,-2.4) {}; \node[v] (c4) at (4.5,-2.4) {};
\node[v] (d1) at (1,-3.2) {}; \node[v] (d2) at (2.5,-3.2) {}; \node[v] (d3) at (4,-3.2) {};
\node[v] (e1) at (1.6,-4) {}; \node[v] (e2) at (3.4,-4) {};
\draw (r)--(a1) (r)--(a2) (r)--(a3) (a1)--(a2)
 (a1)--(b1) (a1)--(b2) (a2)--(b3) (a3)--(b3) (a3)--(b4) (b2)--(b3)
 (b1)--(c1) (b2)--(c2) (b3)--(c2) (b3)--(c3) (b4)--(c4) (c3)--(c4)
 (c1)--(d1) (c2)--(d1) (c2)--(d2) (c3)--(d3) (c4)--(d3) (d1)--(d2)
 (d1)--(e1) (d2)--(e1) (d3)--(e2);
\node[anchor=west,align=left] at (5.3,-2) {window\\ $G[V_2\cup V_3]$};
\end{tikzpicture}
\caption{A BFS layering rooted at $r$, with the window $G[V_2\cup V_3]$ for $\ell=2$ shaded.}
\label{fig:layering}
\end{figure}

We call the subgraph $G[V_i\cup V_{i+1} \cup\dots \cup V_{i+\ell-1}]$ a \defn{window}. As in \cref{MainDefinitions}, a layering in which some window equals $G$ gives only the trivial bound $\LAY{\ell}(G)\leq 1+\LAY{\ell}(G)$, and likewise for $\BFS{\ell}$. Hence the minimum may be taken over the layerings in which every window is a proper subgraph of $G$, together with the graphs $G-r$. Thus these parameters are well-defined by induction on $|V(G)|$. The terms $\LAY{\ell}(G-r)$ and $\BFS{\ell}(G-r)$ in these definitions may be a surprise, but they are critical for graphs with small diameter. \Cref{fig:layering} illustrates a window. For example, without the deletion option, the class of stars would have unbounded $\LAY{2}$ and $\BFS{2}$, and for $\ell\geq 3$ these parameters would not even be defined for stars with at least two leaves.

Intuitively, at each step these definitions offer two options, each of which costs $1$. The first option is to delete a chosen vertex. The second option is to choose a layering (or a BFS layering), compute the parameter for every window of $\ell$ consecutive layers, and take the maximum.

By analogy with $\itw$ and $\ipw$, define $\lay{\ell}(G)$ and $\bfs{\ell}(G)$ in the same way as $\LAY{\ell}(G)$ and $\BFS{\ell}(G)$ respectively, except that if $G$ is complete, then $\mathdefn{\lay{\ell}(G)}:=0$ and $\mathdefn{\bfs{\ell}(G)}:=0$.

The following observation is used repeatedly.

\begin{obs}
\label{DeleteOne}
For every graph $G$, vertex $r\in V(G)$ and integer $\ell\geq 1$, if $f$ is one of $\lay{\ell}$, $\LAY{\ell}$, $\bfs{\ell}$ and $\BFS{\ell}$, then $f(G)\leq 1+f(G-r)$.
\end{obs}

\begin{proof}
Let $C$ be the component of $G$ containing $r$. If $C$ is not complete, then $f(C)\leq 1+f(C-r)$ by definition. If $C$ is complete, then so is $C-r$, and $f(C)\leq 1+f(C-r)$ since $f(C)=f(C-r)=0$ (for $\lay{\ell}$ and $\bfs{\ell}$) or $f(C)=|V(C)|=1+f(C-r)$ (for $\LAY{\ell}$ and $\BFS{\ell}$), where $f$ of the empty graph is $0$. Every component of $C-r$ is a component of $G-r$, as is every component of $G$ other than $C$. Since $f$ of a graph is the maximum of $f$ over its components, $f(G)\leq\max\{1+f(C-r),f(G-r)\}\leq 1+f(G-r)$.
\end{proof}

The next lemma connects $\lay{2}$ and $\bfs{2}$ to the parameters defined in \cref{MainDefinitions}.

\begin{lem}
\label{tws-pws-lay-bfs}
 For every graph $G$,
\begin{align*}
\itw(G) \leq \ipw(G) & \leq \lay{2}(G)+1 \leq \bfs{2}(G)+1 \quad\text{and}\\
\ITW(G) \leq \IPW(G) & \leq \LAY{2}(G)+1 \leq \BFS{2}(G)+1.
\end{align*}
\end{lem}

\begin{proof}
By \cref{ITWS-ITW-IPWS-IPW} and \cref{lay-LAY} below, it suffices to show that  
$\ipw(G)\leq \lay{2}(G)+1$ and $\IPW(G)\leq \LAY{2}(G)+1$.  
We prove 
$\ipw(G)\leq \lay{2}(G)+1$ by induction on $|V(G)|$. 
The proof that $\IPW(G)\leq \LAY{2}(G)+1$ is analogous. 
In the base case, if $G$ is a complete graph, then $\lay{2}(G)=\ipw(G)=0$, as desired. 
Now assume that $G$ is not complete.

First suppose that $G$ is disconnected with components $G_1,\dots,G_k$.
Then $\lay{2}(G)$ is the maximum of $\lay{2}(G_i)$ over $i\in[k]$. 
For each $i$, we now define a path-decomposition $(B^i_1,\dots,B^i_{n_i})$ of the component $G_i$ such that $\ipw(G_i[B^i_j])\leq\lay{2}(G)$ for each $j$. If $G_i$ is complete, then let $n_i:=1$ and $B^i_1:=V(G_i)$, so $\ipw(G_i[B^i_1])=0$. Otherwise, by induction, 
$\ipw(G_i) \leq \lay{2}(G_i)+1$, which is at most $\lay{2}(G)+1$. So $G_i$ has a path-decomposition 
$(B^i_1,\dots,B^i_{n_i})$ such that $\ipw(G_i[B^i_j])\leq\lay{2}(G)$ for each $j$.
Concatenating these path-decompositions gives a path-decomposition of $G$ in which each bag $B^i_j$ satisfies $\ipw(G[B^i_j])\leq\lay{2}(G)$. 
Hence $\ipw(G)\leq\lay{2}(G)+1$, as desired.

Now assume that $G$ is connected. By the definition of $\lay{2}$, one of the following two cases applies.
First suppose that $\lay{2}(G)=1+\lay{2}(G-r)$ for some vertex $r\in V(G)$.
By induction, $\ipw(G-r)\leq \lay{2}(G-r)+1$. 
By \cref{DeleteVertex}, $\ipw(G)\leq \ipw(G-r)+1 \leq \lay{2}(G-r)+2 = \lay{2}(G)+1$, as desired. 

Otherwise,
$\lay{2}(G)=1+ \max_{i\geq 0} \lay{2}(W_i)$ for some layering $(V_0,V_1,\dots)$ of $G$, where $W_i:=G[V_i\cup V_{i+1}]$. As explained after the definition of $\lay{2}$, we may assume that $|V(W_i)|<|V(G)|$ for each $i\geq 0$.
By induction, 
$\ipw(W_i) \leq \lay{2}(W_i)+1$ for each $i\geq 0$.
Since every edge of $G$ joins vertices in the same layer or in consecutive layers, $(V_0\cup V_1,V_1\cup V_2,\dots)$ is a path-decomposition of $G$.
Since $G$ is not complete, $\ipw(G) \leq 1 + \max_i \ipw(W_i) \leq 2+ \max_i \lay{2}(W_i) = \lay{2}(G)+1$, as desired. 
\end{proof}

The additive $1$ in \cref{tws-pws-lay-bfs} is needed, since $\ipw$ and $\IPW$ charge $1$ for a disjoint union of at least two complete graphs, whereas $\lay{2}$ and $\LAY{2}$ do not. For example, $\ipw(2K_1)=1$ and $\IPW(2K_1)=2$, whereas $\lay{2}(2K_1)=0$ and $\LAY{2}(2K_1)=1$. The additive $1$ is also needed for connected graphs. To see this, let $S$ be the $1$-subdivision of $K_{1,3}$ (obtained by subdividing each edge once) with centre $c$. Then $S-c$ is a disjoint union of three edges, so $\lay{2}(S)\leq 1+\lay{2}(S-c)=1$, whereas $\ipw(S)=2$, as shown in the proof of \cref{PW-TW-Tight}.

The following lemma is the analogue of
\cref{ITWS-ITW-IPWS-IPW} for the layering-based parameters.

\begin{lem}
For every graph $G$ and integer $\ell\geq 1$, 
\label{lay-LAY}
\label{bfs-BFS}
\label{lay-bfs}
\label{LAY-BFS}
\begin{align*}
    \lay{\ell}(G) & \leq \LAY{\ell}(G) \leq \lay{\ell}(G)+\omega(G)\\
    \leq \quad & \qquad \leq \\
    \bfs{\ell}(G) & \leq \BFS{\ell}(G)\leq \bfs{\ell}(G)+\omega(G).
\end{align*}
\end{lem}

\begin{proof}
The inequalities $\lay{\ell}(G) \leq\bfs{\ell}(G)$ and $\LAY{\ell}(G) \leq\BFS{\ell}(G)$ hold since a BFS layering is a specific type of layering.
The inequalities $\lay{\ell}(G) \leq \LAY{\ell}(G) $ and $\bfs{\ell}(G) \leq \BFS{\ell}(G)$ follow from the definitions by induction on $|V(G)|$.

We now prove that $\BFS{\ell}(G)\leq \bfs{\ell}(G) + \omega(G)$ by induction on $|V(G)|$. 
In the base case, if $G$ is a complete graph $K_n$, then the result holds since 
$\bfs{\ell}(G)=0$ and $\BFS{\ell}(G)=n$ and $\omega(G)=n$.
Now assume that $G$ is not complete.

Suppose that $G$ is disconnected. Let $G_1,\dots,G_k$ be the components of $G$. 
Thus 
$\bfs{\ell}(G) = \max\{ \bfs{\ell}(G_1),\dots,\bfs{\ell}(G_k)\}$
and
$\BFS{\ell}(G) = \max\{ \BFS{\ell}(G_1),\dots,\BFS{\ell}(G_k)\}$.
By induction, $\BFS{\ell}(G_i)\leq \bfs{\ell}(G_i)+\omega(G_i)
\leq \bfs{\ell}(G_i)+\omega(G)$ for each $i\in[k]$.
Thus
$\BFS{\ell}(G) \leq \max\{ \bfs{\ell}(G_1),\dots,\bfs{\ell}(G_k)\} + \omega(G) = \bfs{\ell}(G)+\omega(G)$, as desired. 

Now assume that $G$ is connected. By the definition of $\bfs{\ell}$, one of the following two cases applies.
First suppose that
$\bfs{\ell}(G)=1+\bfs{\ell}(G-r)$ for some $r\in V(G)$.
By induction, 
$\BFS{\ell}(G-r) \leq \bfs{\ell}(G-r) + \omega(G-r) \leq \bfs{\ell}(G) - 1 + \omega(G)$.
By definition, 
$\BFS{\ell}(G) \leq 1 + \BFS{\ell}(G-r)
\leq 1+ \bfs{\ell}(G)-1+\omega(G) 
= \bfs{\ell}(G)+\omega(G)$, as desired.

Otherwise, for some $r\in V(G)$,
\[\bfs{\ell}(G)=1+ \max_{i\geq 0} \bfs{\ell}(W_i) ,\] 
where $V_i:=\{v\in V(G):\dist_G(r,v)=i\}$ and 
$W_i:= G[V_i\cup V_{i+1} \cup\dots \cup V_{i+\ell-1}]$.
As explained after the definition of $\bfs{\ell}$, we may assume that $|V(W_i)|<|V(G)|$ for each $i\geq 0$.
By induction, for each $i\geq 0$, 
$\BFS{\ell}(W_i) \leq
\bfs{\ell}(W_i) + \omega(W_i)
\leq
(\bfs{\ell}(G)-1) + \omega(G)$. 
By definition, 
$\BFS{\ell}(G) \leq 1 + 
 \max_{i\geq 0} \BFS{\ell}(W_i)$. 
Thus
$\BFS{\ell}(G) \leq 1 + (\bfs{\ell}(G)-1) + \omega(G) = \bfs{\ell}(G)+\omega(G)$, as desired. 

The proof that $\LAY{\ell}(G) \leq \lay{\ell}(G)+\omega(G)$ is analogous to the above. 
\end{proof}

\Cref{tab:layered} summarises our bounds on $\lay{\ell}$, $\LAY{\ell}$, $\bfs{\ell}$ and $\BFS{\ell}$ for various graph classes. These parameters form a hierarchy indexed by $\ell$, since every graph $G$ satisfies $\LAY{\ell}(G)\leq\LAY{\ell+1}(G)$ (\cref{LAY-123}), and the behaviour changes sharply between $\ell=1$ and $\ell=2$. For $\ell=1$, the parameters are essentially colouring parameters: $\LAY{1}(G)\leq\chi(G)\leq 2^{\LAY{1}(G)}$ and $\lay{1}(G)\leq\ceil{\log_2\chi(G)}$ (\cref{LAY-chi,chi-LAY,lay-chi}). In particular, dense graphs such as complete bipartite graphs have bounded $\LAY{1}$ and $\BFS{1}$. From $\ell=2$ onwards, the parameters capture sparsity: graphs with bounded $\LAY{2}$ have bounded average degree (\cref{BFS-AvgDeg}), $\ipw(G)\leq\lay{2}(G)+1$ (\cref{tws-pws-lay-bfs}), and subdivisions of complete graphs show that each increase of $\ell$ gives a strictly stronger parameter (\cref{SubdivBounded,ApplyRamsey}). Since the $1$-subdivision of $K_n$ is bipartite, bounded chromatic number does not bound any of these parameters for $\ell\geq 2$.

So which sparse graph classes have bounded layering parameters for $\ell\geq 2$? We now show that for every fixed $\ell$, $\BFS{\ell}$ is bounded by a polynomial function of treewidth (\cref{BFS-Treewidth2}), and more generally, on $K_t$-minor-free graphs for any $t$ (\cref{BFS-Hadwiger}). Several extensions of these results are also presented. 

\begin{table}[!ht]
\centering
\caption{Maximum of $\lay{1}(G)$, $\LAY{1}(G)$, $\bfs{1}(G)$ and $\BFS{1}(G)$, and of $\lay{\ell}(G)$, $\LAY{\ell}(G)$, $\bfs{\ell}(G)$ and $\BFS{\ell}(G)$ for $\ell\geq 2$, over all graphs $G$ in a given class. Here $\leq$ and $O(\cdot)$ denote upper bounds, $\infty$ means unbounded, and ? means unknown.}
{\small\setlength{\tabcolsep}{5.5pt}
\begin{tabular}{l|cccc|cccc}
\hline
graph class & $\lay{1}$ & $\LAY{1}$ & $\bfs{1}$ & $\BFS{1}$ & $\lay{\ell}$ & $\LAY{\ell}$ & $\bfs{\ell}$ & $\BFS{\ell}$\\
\hline
$n$-vertex graphs & $\Theta(\log n)$ & $n$ & $\Omega(\log n)$ & $n$ & $\Theta(n)$ & $n$ & $\Theta(n)$ & $n$\\
chromatic number $\chi$ & $\leq\ceil{\log_2\chi}$ & $\chi$ & ? & ? & $\infty$ & $\infty$ & $\infty$ & $\infty$\\
trees & $1$ & $2$ & $1$ & $2$ & $\leq\ell$ & $\leq\ell+1$ & $\leq\ell$ & $\leq\ell+1$\\
treewidth $k$ & $\leq\ceil{\log_2(k+1)}$ & $k+1$ & $\leq k+1$ & $k+1$ & \multicolumn{4}{c}{$\leq 2\binom{k+\ell}{\ell}$}\\
pathwidth $k$ & $\leq\ceil{\log_2(k+1)}$ & $k+1$ & $\leq k+1$ & $k+1$ & \multicolumn{4}{c}{$\leq (\ell+1)k+1$}\\
planar & $\leq 2$ & $4$ & $\leq 4$ & $4$ & \multicolumn{4}{c}{$\leq 2\binom{4\ell-1}{\ell}+1$}\\
$K_t$-minor-free & $O(\log t)$ & $t-1$ & $\leq t-1$ & $t-1$ & \multicolumn{4}{c}{$O(\ell t^{\ell+1})$}\\
odd-$K_t$-minor-free & $O(\log t)$ & $O(t)$ & ? & ? & $\infty$ & $\infty$ & $\infty$ & $\infty$\\
\hline
\end{tabular}}
\label{tab:layered}
\end{table}

\section{Subgraphs and Monotonicity}

This section studies how the parameters defined in \cref{MainDefinitions,Layerings} behave when passing to a subgraph or an induced subgraph. These basic facts are used throughout the rest of the paper, for example to transfer a lower bound from a subgraph to the whole graph, and to remove dominant vertices (vertices adjacent to all other vertices). We first consider the deletion of a single vertex.

\begin{lem}
\label{DeleteVertex}
For every graph $G$ and vertex $v\in V(G)$,
\begin{align*}
\itw(G)  \leq \itw(G-v)+1 \text{ and } & \ipw(G) \leq \ipw(G-v)+1 \\
\ITW(G)  \leq \ITW(G-v)+1 \text{ and } & \IPW(G) \leq \IPW(G-v)+1 .
\end{align*}
\end{lem}

\begin{proof}
If $G$ is complete, then $G-v$ is complete, and all four inequalities follow directly from the definitions. Now suppose that $G$ is not complete but $G-v$ is complete. Then $N_G[v]$ is a clique of $G$, and $(V(G)\setminus\{v\},N_G[v])$ is a path-decomposition of $G$ in which each bag is a clique. Since $G$ is not complete, $v$ has a non-neighbour, so $|N_G[v]|\leq|V(G)|-1$. Thus $\itw(G)\leq\ipw(G)\leq 1=\ipw(G-v)+1$ and $\ITW(G)\leq\IPW(G)\leq 1+(|V(G)|-1)=\IPW(G-v)+1$.

Now assume that $G-v$ is not complete. Let $k:=\ipw(G-v)$. Consider a recursive system of path-decompositions of $G-v$ of depth at most $k$ in which each unrefined bag is a clique. Add $v$ to every bag at every depth. Since $v$ is in every bag, we obtain a recursive system of path-decompositions of $G$. Let $B$ be an unrefined bag of the original system. Then $B$ is a clique of $G-v$, so $G[B\cup\{v\}]$ has the path-decomposition $(B,(B\cap N_G(v))\cup\{v\})$, and both of these bags are cliques of $G$. Refining each bag $B\cup\{v\}$ by this path-decomposition increases the depth by at most $1$. So $\ipw(G)\leq k+1$. The same argument applied to a recursive system of tree-decompositions shows that $\itw(G)\leq\itw(G-v)+1$. For $\ITW$ and $\IPW$, the argument is the same, except for the following detail. Let $B$ be an unrefined bag at depth $d$ with $|B|\leq k-d$, where now $k:=\ITW(G-v)$ or $k:=\IPW(G-v)$. If $B\subseteq N_G(v)$, then $B\cup\{v\}$ is a clique of size at most $(k+1)-d$, and it is left unrefined. Otherwise, $|(B\cap N_G(v))\cup\{v\}|\leq|B|\leq (k+1)-(d+1)$, so both bags of the above path-decomposition, which are at depth $d+1$, have the required size.
\end{proof}

In the other direction, we now show that $\ITW$ and $\IPW$ are monotone\footnote{A \defn{graph parameter} $f$ assigns a real number $f(G)$ to every graph $G$ such that $f(G_1)=f(G_2)$ for all isomorphic graphs $G_1$ and $G_2$. A graph parameter $f$ is \defn{monotone} if $f(H)\leq f(G)$ for every graph $G$ and every subgraph $H$ of $G$. A graph parameter $f$ is \defn{hereditary} if $f(H)\leq f(G)$ for every graph $G$ and every induced subgraph $H$ of $G$. Two graph parameters $f_1$ and $f_2$ are \defn{tied} if there is a function $g$ such that $f_1(G)\leq g(f_2(G))$ and $f_2(G) \leq g(f_1(G))$ for every graph $G$. Otherwise, $f_1$ and $f_2$ are \defn{separated}.}.

\begin{lem}
\label{TWH-PWH-Monotone}
For every graph $G$ and every subgraph $H$ of $G$,
\[\ITW(H) \leq \ITW(G) \text{ and } \IPW(H) \leq \IPW(G).\]
\end{lem}

\begin{proof}
Let $k:=\ITW(G)$.
We prove that $\ITW(H) \leq k$. If $G$ is complete, then $\ITW(H)\leq|V(H)|\leq|V(G)|=k$, where the first inequality follows by applying \cref{DeleteVertex} repeatedly. Now assume that $G$ is not complete.
Consider a recursive system of tree-decompositions of $G$ such that each unrefined bag at depth $d$ is a clique of size at most $k-d$. Delete every vertex not in $V(H)$ from every bag at every depth. Since every edge of $H$ is an edge of $G$, the result is a recursive system of tree-decompositions of $H$, except that the unrefined bags are not necessarily cliques of $H$.
Let $B$ be an unrefined bag at depth $d$ in this system. Then $|B|\leq k-d$.
By \cref{DeleteVertex} again, $\ITW(H[B])\leq |B|\leq k-d$. So $H[B]$ is a complete graph with at most $k-d$ vertices, or $H[B]$ has a recursive system of tree-decompositions such that each unrefined bag at depth $d'$ is a clique of size at most $(k-d)-d'$. Refining each such bag $B$ by the corresponding system gives a recursive system of tree-decompositions of $H$ such that each unrefined bag at depth $d+d'$ is a clique of size at most $(k-d)-d'=k-(d+d')$. Hence $\ITW(H)\leq k$, as desired. The proof that
$\IPW(H) \leq \IPW(G)$ is analogous.
\end{proof}

The parameters $\itw$ and $\ipw$ are not monotone. For example, $\itw(K_3)=\ipw(K_3)=0$, whereas the $3$-vertex path $P_3$, which is a subgraph of $K_3$, is not complete, implying that $\itw(P_3)\geq 1$ and $\ipw(P_3)\geq 1$. On the other hand, we now show that $\itw$ and $\ipw$ are hereditary, since every induced subgraph is obtained by repeatedly deleting a vertex.

\begin{lem}
\label{TWS-PWS-Hereditary}
For every graph $G$ and vertex $v\in V(G)$,
\[\itw(G-v) \leq \itw(G) \text{ and } \ipw(G-v) \leq \ipw(G).\]
\end{lem}

\begin{proof}
If $G$ is complete, then $G-v$ is complete, and $\itw(G-v)=0=\itw(G)$. Now assume that $G$ is not complete. Consider a recursive system of tree-decompositions of $G$ of depth at most $\itw(G)$ in which each unrefined bag is a clique. Remove $v$ from every bag at every depth. Since every clique of $G$ not containing $v$ is a clique of $G-v$, we obtain a recursive system of tree-decompositions of $G-v$ with the same depth in which each unrefined bag is a clique. So $\itw(G-v) \leq \itw(G)$. Similarly, $\ipw(G-v) \leq \ipw(G)$.
\end{proof}

In several of the results that follow, it is important to understand the behaviour of our parameters in the presence of a dominant vertex. Here a vertex $v$ in a graph $G$ is \defn{dominant} if $N_G[v]=V(G)$. The next lemma shows that equality can hold
in \cref{TWS-PWS-Hereditary}.

\begin{lem}
\label{TWS-PWS-DomVertex}
For every graph $G$ and dominant vertex $v\in V(G)$,
\[\itw(G-v) = \itw(G) \text{ and } \ipw(G-v) = \ipw(G).\]
\end{lem}

\begin{proof}
By \cref{TWS-PWS-Hereditary}, it suffices to show that $\itw(G)\leq \itw(G-v)$ and $\ipw(G)\leq \ipw(G-v)$. We prove the first inequality. The second is analogous. If $G-v$ is complete, then $G$ is complete, since $v$ is dominant, and $\itw(G)=0=\itw(G-v)$. Now assume that $G-v$ is not complete. Consider a recursive system of tree-decompositions of $G-v$ of depth at most $\itw(G-v)$ in which each unrefined bag is a clique of $G-v$. Add $v$ to every bag at every depth. Since $v$ is dominant, we obtain a recursive system of tree-decompositions of $G$ with the same depth in which each unrefined bag is a clique of $G$. So $\itw(G)\leq \itw(G-v)$.
\end{proof}

The next lemma shows that equality can hold in \cref{DeleteVertex} for $\ITW$ and $\IPW$.

\begin{lem}
\label{TWH-DominantVertex}
    If $v$ is a dominant vertex in a graph $G$, then
    \[ \ITW(G)=\ITW(G-v)+1 \quad\text{and}\quad \IPW(G)=\IPW(G-v)+1.\]
\end{lem}

\begin{proof}
We prove the result for $\ITW(G)$. The proof for $\IPW(G)$ is analogous.
The upper bound $\ITW(G)\leq\ITW(G-v)+1$ holds by \cref{DeleteVertex}.
We prove the lower bound
$\ITW(G) \geq \ITW(G-v)+1$ by induction on $|V(G)|$.
If $G$ is complete, then $G-v$ is complete, implying that $\ITW(G)=|V(G)|=|V(G-v)|+1=\ITW(G-v)+1$, as desired. Now assume that $G$ is not complete.

Consider a tree-decomposition $(B_x:x\in V(T))$ of $G$ that witnesses $\ITW(G)$ and has $|V(T)|$ minimum. So $\ITW(G[B_x])\leq\ITW(G)-1$ for each $x\in V(T)$.
If $B_x\subseteq B_y$ for some edge $xy\in E(T)$, then contracting $xy$ into $y$ and keeping the bag $B_y$ gives a tree-decomposition of $G$ that also witnesses $\ITW(G)$, which contradicts the minimality of $|V(T)|$. So $B_x\setminus B_y\neq\emptyset$ and $B_y\setminus B_x\neq\emptyset$ for each edge $xy\in E(T)$.

Suppose that some bag does not contain $v$. Since $T$ is connected, $v\in B_x$ and $v\notin B_y$ for some edge $xy\in E(T)$. Let $w\in B_y\setminus B_x$. The nodes whose bags contain $v$ form a subtree of $T$ that contains $x$ but not $y$, and the nodes whose bags contain $w$ form a subtree of $T$ that contains $y$ but not $x$. So no bag contains both $v$ and $w$. Since $v$ is dominant, $vw\in E(G)$, which contradicts the definition of tree-decomposition. Hence $v$ is in every bag.

No bag equals $V(G)$, since $\ITW(G[B_x])\leq\ITW(G)-1<\ITW(G)$ for each $x\in V(T)$. So $|B_x|<|V(G)|$ and $v$ is dominant in $G[B_x]$ for each $x\in V(T)$. By induction, $\ITW(G[B_x]) \geq \ITW(G[B_x]-v)+1$ for each $x\in V(T)$. Since $v$ is dominant and $G$ is not complete, $G-v$ is not complete. Since $(B_x\setminus\{v\}:x\in V(T))$ is a tree-decomposition of $G-v$, it follows that
\[\ITW(G-v)\leq 1+\max_{x\in V(T)}\ITW(G[B_x]-v) \leq \max_{x\in V(T)}\ITW(G[B_x]) \leq \ITW(G)-1,\]
as desired.
\end{proof}

By \cref{ITWS-ITW-IPWS-IPW} and repeated application of \cref{DeleteVertex}, $\itw(G)\leq \ipw(G) \leq |V(G)|$ for every graph $G$. We now improve this bound by a factor of $2$.

\begin{lem}
\label{nHalf}
For every $n$-vertex graph $G$,
\[\itw(G)\leq \ipw(G) \leq \tfrac{n}{2}.\]
\end{lem}

\begin{proof}
By \cref{ITWS-ITW-IPWS-IPW}, it suffices to show that $\ipw(G) \leq \frac{n}{2}$. We proceed by induction on $n$. If $G$ is complete, then $\ipw(G)=0$, as desired. If $G$ has a dominant vertex $v$, then $\ipw(G)=\ipw(G-v)\leq\frac{n-1}{2}$ by \cref{TWS-PWS-DomVertex} and by induction. Now assume that $G$ has no dominant vertex (and so $G$ is not complete). Let $\overline{G}$ be the complement of $G$.

First suppose that $\overline{G}$ contains a path $u_1u_2u_3u_4$ (not necessarily induced). Let $R := V(G) \setminus \set{u_1, u_2, u_3, u_4}$. Since $u_1u_2,u_2u_3,u_3u_4\notin E(G)$, the sequence $(R \cup \set{u_1, u_3}, R \cup \set{u_1, u_4}, R \cup \set{u_2, u_4})$ is a path-decomposition of $G$. Each bag has $n-2$ vertices, so by induction, the subgraph of $G$ induced by each bag has $\ipw$ at most $\frac{n-2}{2}$. Thus $\ipw(G) \leq 1+\frac{n-2}{2}=\frac{n}{2}$. Now assume that $\overline{G}$ contains no 4-vertex path.

Next suppose that $\overline{G}$ has a triangle $\{u,v,w\}$, which is an independent set in $G$. By induction,
$\ipw(G-v-w)\leq\frac{n-2}{2}$ and
$\ipw(G-u-w)\leq\frac{n-2}{2}$ and
$\ipw(G-u-v)\leq\frac{n-2}{2}$.
Since $( V(G)\setminus \{v,w\}, V(G)\setminus\{u,w\},V(G)\setminus\{u,v\})$ is a path-decomposition of $G$, it follows that
$\ipw(G)\leq \frac{n-2}{2}+1=\frac{n}{2}$, as desired.
Now assume that $\overline{G}$ is triangle-free.

Every connected triangle-free graph with no 4-vertex path is a star (where we consider $K_1$ and $K_2$ to be stars).
So $\overline{G}$ is a disjoint union of stars. Since $G$ has no dominant vertex, $\overline{G}$ has no isolated vertex. So each component of $\overline{G}$ is $K_2$ or a star with at least two leaves.

Suppose that $\overline{G}$ has a $K_2$ component with vertex-set $\{v,w\}$. So $vw\notin E(G)$. Since $\deg_{\overline{G}}(v)=1$, the vertex $v$ is dominant in $G-w$, so $\ipw(G-w)=\ipw(G-v-w)$ by \cref{TWS-PWS-DomVertex}. By induction, $\ipw(G-v-w)\leq\frac{n-2}{2}$. So $\ipw(G-w)\leq\frac{n-2}{2}$. Similarly, $\ipw(G-v)\leq\frac{n-2}{2}$. Since $( V(G)\setminus \{w\}, V(G)\setminus\{v\})$ is a path-decomposition of $G$, it follows that $\ipw(G)\leq \frac{n-2}{2}+1=\frac{n}{2}$, as desired.
Now assume that $\overline{G}$ has no $K_2$ component.

Thus $\overline{G}$ has a star component with at least two leaves. Let $u$ be the centre of this star, and let $u_1$ and $u_2$ be two of its leaves. Let $R := V(G) \setminus \set{u, u_1, u_2}$. Since $u_1$ is adjacent in $G$ to every vertex except $u$, the vertex $u_1$ is dominant in $G - u$. So $\ipw(G - u) = \ipw(G - u - u_1) \leq \frac{n-2}{2}$ by \cref{TWS-PWS-DomVertex} and by induction. Also, $\ipw(G-u_1-u_2)\leq\frac{n-2}{2}$ by induction. Since $uu_1,uu_2\notin E(G)$, the sequence $(R \cup \set{u_1, u_2}, R \cup \set{u})$ is a path-decomposition of $G$, whose bags are $V(G-u)$ and $V(G-u_1-u_2)$. Hence $\ipw(G) \leq 1+\frac{n-2}{2}=\frac{n}{2}$.
\end{proof}

We will see in \cref{CompleteMultipartite} below that the bound in \cref{nHalf} is best possible.

Although $\itw$ and $\ipw$ are not monotone, the following lemma bounds $\itw$ and $\ipw$ of a subgraph in terms of $\itw$ and $\ipw$ of the whole graph.

\begin{lem}
\label{TWS-PWS-SubgraphBound}
For every graph $G$ and subgraph $H$ of $G$,
\[\itw(H) \leq \itw(G) + \tfrac{\omega(G)}{2} \text{ and }
\ipw(H) \leq \ipw(G) + \tfrac{\omega(G)}{2}.\]
\end{lem}

\begin{proof}
We prove the upper bound on $\itw(H)$. If $G$ is complete, then $|V(H)|\leq|V(G)|=\omega(G)$, and $\itw(H)\leq\frac{\omega(G)}{2}$ by \cref{nHalf}. Now assume that $G$ is not complete.
Consider a recursive system of tree-decompositions of $G$ of depth at most $\itw(G)$ in which each unrefined bag is a clique.
Restrict each bag at every depth to $V(H)$.
Since every edge of $H$ is an edge of $G$, we obtain a recursive system of tree-decompositions of $H$ of depth at most $\itw(G)$, except that the unrefined bags are not necessarily cliques of $H$. Each such unrefined bag $B$ is contained in a clique of $G$, so $|B|\leq\omega(G)$. By \cref{nHalf}, $\itw(H[B])\leq \frac{\omega(G)}{2}$. So refining each such bag $B$ by a recursive system witnessing $\itw(H[B])$ gives a recursive system of tree-decompositions of $H$ of depth at most $\itw(G) + \frac{\omega(G)}{2}$ in which each unrefined bag is a clique. Thus
$\itw(H) \leq \itw(G) + \frac{\omega(G)}{2}$.
The proof of the upper bound on $\ipw(H)$ is analogous.
\end{proof}

We now show that $\LAY{\ell}$ is monotone for $\ell\geq 2$ (\cref{LAY-monotone}). We first need the following upper bound, which is the analogue of the bound $\ITW(G)\leq|V(G)|$ that follows from \cref{DeleteVertex}.

\begin{lem}
\label{LAY-vertices}
For every graph $G$ and integer $\ell\geq 1$,
\[\LAY{\ell}(G)\leq |V(G)|.\]
\end{lem}

\begin{proof}
We proceed by induction on $|V(G)|$. If $G$ is complete, then $\LAY{\ell}(G)=|V(G)|$ by definition. If $G$ is disconnected, then the result follows by applying induction to each component of $G$. Now assume that $G$ is connected and not complete. Let $r\in V(G)$. By induction, $\LAY{\ell}(G-r)\leq|V(G)|-1$. By definition, $\LAY{\ell}(G)\leq 1+ \LAY{\ell}(G-r)\leq |V(G)|$, as desired. The same proof shows that $\BFS{\ell}(G)\leq|V(G)|$.
\end{proof}

\begin{lem}
\label{LAY-monotone}
For every graph $G$, every subgraph $H$ of $G$, and every integer $\ell\geq 2$,
\[\LAY{\ell}(H)\leq\LAY{\ell}(G).\]
\end{lem}

\begin{proof}
We proceed by induction on $|V(G)|$. If $G$ is complete, then by
\cref{LAY-vertices}, $\LAY{\ell}(H) \leq |V(H)| \leq |V(G)| = \LAY{\ell}(G)$.
Now assume that $G$ is not complete.

Next suppose that $G$ is disconnected with components $G_1,\dots,G_k$.
Then $\LAY{\ell}(G)=\max\{\LAY{\ell}(G_1),\dots,\LAY{\ell}(G_k)\}$.
Each component $H'$ of $H$ is a subgraph of some $G_i$, and $|V(G_i)|<|V(G)|$.
By induction,
$\LAY{\ell}(H') \leq \LAY{\ell}(G_i) \leq \LAY{\ell}(G)$.
Since $\LAY{\ell}(H)$ is the maximum of $\LAY{\ell}(H')$ over the components $H'$ of $H$, it follows that $\LAY{\ell}(H)\leq\LAY{\ell}(G)$, as desired. Now assume that $G$ is connected.

Next suppose that $\LAY{\ell}(G)=1+\LAY{\ell}(G-r)$ for some $r\in V(G)$.
If $r\notin V(H)$, then $H$ is a subgraph of $G-r$, and by induction, $\LAY{\ell}(H)\leq\LAY{\ell}(G-r)<\LAY{\ell}(G)$. Otherwise, $H-r$ is a subgraph of $G-r$, so by induction, $\LAY{\ell}(H-r) \leq \LAY{\ell}(G-r) = \LAY{\ell}(G)-1$,
implying that $\LAY{\ell}(H)\leq \LAY{\ell}(G)$ by \cref{DeleteOne}.

Finally, assume that for some layering $(V_0,V_1,\dots)$ of $G$,
$\LAY{\ell}(G)=1+\max_{i\geq 0}\LAY{\ell}(W_i)$, where $W_i:=G[V_i\cup\dots\cup V_{i+\ell-1}]$.
Since $\LAY{\ell}(W_i)<\LAY{\ell}(G)$, no $W_i$ equals $G$, so $|V(W_i)|<|V(G)|$ for each $i\geq 0$.
Since every edge of $H$ is an edge of $G$, the sequence $(V_0\cap V(H),V_1\cap V(H),\dots)$ is a layering of $H$.
Let $H_i:=H[(V_i\cup\dots\cup V_{i+\ell-1})\cap V(H)]$ for each $i\geq 0$. Then $H_i$ is a subgraph of $W_i$.
By induction, $\LAY{\ell}(H_i)\leq\LAY{\ell}(W_i)\leq \LAY{\ell}(G)-1$ for each $i\geq 0$.
We claim that $\LAY{\ell}(H)\leq 1 + \max_{i\geq 0} \LAY{\ell}(H_i)$, which implies that $\LAY{\ell}(H)\leq\LAY{\ell}(G)$, as desired. If $H$ is connected and not complete, then the claim holds by definition. If $H$ is complete, then any two vertices of $H$ are adjacent, so $V(H)\subseteq V_j\cup V_{j+1}$ for some $j\geq 0$. Since $\ell\geq 2$, it follows that $H=H_j$, and the claim holds. Now suppose that $H$ is disconnected, and let $H'$ be a component of $H$. Then $(V_0\cap V(H'),V_1\cap V(H'),\dots)$ is a layering of $H'$. Since there is no edge of $H$ between $V(H')$ and $V(H)\setminus V(H')$, each window $H'[(V_i\cup\dots\cup V_{i+\ell-1})\cap V(H')]$ of this layering is a union of components of $H_i$, and thus has $\LAY{\ell}$ at most $\LAY{\ell}(H_i)$. Applying the previous two cases to $H'$, it follows that $\LAY{\ell}(H')\leq 1+\max_{i\geq 0}\LAY{\ell}(H_i)$. Since this holds for every component $H'$ of $H$, the claim follows.
\end{proof}

The assumption $\ell\geq 2$ in \cref{LAY-monotone} is needed. To see this, let $G$ be the graph obtained from $K_4$ with vertex-set $\{a,b,c,d\}$ by adding a vertex $e$ adjacent to $a$. Then $(\{a,b\},\{c,d,e\})$ is a layering of $G$, where $G[\{a,b\}]\cong K_2$ and $G[\{c,d,e\}]\cong K_2\cup K_1$. Since $G$ is connected and not complete, $\LAY{1}(G)\leq 1+2=3<4=\LAY{1}(K_4)$, although $K_4$ is a subgraph of $G$.

\begin{lem}
\label{LAY-123}
    For every graph $G$,
    \[\LAY{1}(G) \leq \LAY{2}(G) \leq\dotsb.\]
\end{lem}

\begin{proof}
We show that $\LAY{\ell}(G) \leq \LAY{\ell+1}(G)$ for every graph $G$ and integer $\ell\geq 1$.
We proceed by induction on $|V(G)|$. If $G$ is complete, then  $\LAY{\ell}(G) = |V(G)|= \LAY{\ell+1}(G)$. Now assume that $G$ is not complete.

Next suppose that $G$ is disconnected with components $G_1,\dots,G_k$.
Then
$\LAY{\ell}(G)=\max\{\LAY{\ell}(G_1),\dots,\LAY{\ell}(G_k)\}$
and
$\LAY{\ell+1}(G)=\max\{\LAY{\ell+1}(G_1),\dots,\LAY{\ell+1}(G_k)\}$.
By induction, $\LAY{\ell}(G_i)\leq\LAY{\ell+1}(G_i)$ for each $i\in[k]$.
Thus $\LAY{\ell}(G)\leq\LAY{\ell+1}(G)$, as desired. Now assume that $G$ is connected.

Next suppose that $\LAY{\ell+1}(G)=1+\LAY{\ell+1}(G-r)$ for some $r\in V(G)$.
By induction, $\LAY{\ell}(G-r) \leq \LAY{\ell+1}(G-r)$.
Since $G$ is connected and not complete, the definition of $\LAY{\ell}$ implies that $\LAY{\ell}(G)\leq 1+\LAY{\ell}(G-r)\leq 1+\LAY{\ell+1}(G-r)= \LAY{\ell+1}(G)$.

Finally, assume that for some layering $(V_0,V_1,\dots)$ of $G$,
\[\LAY{\ell+1}(G)=1+\max_{i\geq 0}\LAY{\ell+1}(G[V_i\cup\dots\cup V_{i+\ell}]).\]
As in the proof of \cref{LAY-monotone}, $|V_i\cup\dots\cup V_{i+\ell}|<|V(G)|$ for each $i\geq 0$.
Since $\ell+1\geq 2$, by induction and by \cref{LAY-monotone},
\begin{align*}
    \LAY{\ell}(G[V_i\cup\dots\cup V_{i+\ell-1}])
& \leq
\LAY{\ell+1}(G[V_i\cup\dots\cup V_{i+\ell-1}]) \\
& \leq \LAY{\ell+1}(G[V_i\cup\dots\cup V_{i+\ell}]) \\
& \leq\LAY{\ell+1}(G)-1.
\end{align*}
Since $G$ is connected and not complete, the layering $(V_0,V_1,\dots)$ shows that $\LAY{\ell}(G)\leq 1+\max_{i\geq 0}\LAY{\ell}(G[V_i\cup\dots\cup V_{i+\ell-1}])\leq \LAY{\ell+1}(G)$, as desired.
\end{proof}

The parameter $\lay{\ell}$ is not monotone. For example, $\lay{\ell}(K_3)=0$, whereas the $3$-vertex path $P_3$, which is a subgraph of $K_3$, is connected and not complete, implying that $\lay{\ell}(P_3)\geq 1$. On the other hand, $\lay{\ell}$ is hereditary, as we now show.

\begin{lem}
\label{lay-hereditary}
For every integer $\ell\geq 1$, $\lay{\ell}$ is hereditary.
\end{lem}

\begin{proof}
Since every induced subgraph is obtained by repeatedly deleting a vertex, it suffices to show that $\lay{\ell}(G-v)\leq\lay{\ell}(G)$ for every graph $G$ and vertex $v\in V(G)$. We do so by induction on $|V(G)|$. If $G$ is complete, then $G-v$ is complete and $\lay{\ell}(G-v) = 0 = \lay{\ell}(G)$. Now assume that $G$ is not complete.

Next suppose that $G$ is disconnected with components $G_1,\dots,G_k$. For each $i\in[k]$, let $G_i-v:=G_i$ if $v\notin V(G_i)$. By induction, $\lay{\ell}(G_i-v)\leq\lay{\ell}(G_i)$ for each $i$. Since every component of $G-v$ is a component of $G_i-v$ for some $i$,
\begin{align*}
\lay{\ell}(G-v)&=\max\{\lay{\ell}(G_1-v),\dots,\lay{\ell}(G_k-v)\}\\
&\leq \max\{\lay{\ell}(G_1),\dots,\lay{\ell}(G_k)\} = \lay{\ell}(G),
\end{align*}
as desired. Now assume that $G$ is connected.

Next suppose that $\lay{\ell}(G)=1+\lay{\ell}(G-r)$ for some $r\in V(G)$.
If $r=v$, then $\lay{\ell}(G-v) = \lay{\ell}(G)-1$, as desired.
Now assume that $r\neq v$.
By \cref{DeleteOne}, $\lay{\ell}(G-v)\leq 1 + \lay{\ell}(G-v-r)$.
By induction, $\lay{\ell}(G-r-v)\leq\lay{\ell}(G-r)$.
Thus $\lay{\ell}(G-v)\leq 1 + \lay{\ell}(G-r) = \lay{\ell}(G)$.

Finally, assume that for some layering $(V_0,V_1,\dots)$ of $G$,
\[\lay{\ell}(G)=1+\max_{i\geq 0}\lay{\ell}(W_i),\]
where $W_i:=G[V_i\cup\dots\cup V_{i+\ell-1}]$. As in the proof of \cref{LAY-monotone}, $|V(W_i)|<|V(G)|$ for each $i\geq 0$.
By induction, $\lay{\ell}(W_i-v)\leq\lay{\ell}(W_i)$ for each $i\geq 0$ (where $W_i-v:=W_i$ if $v\notin V(W_i)$).
Note that $(V_0\setminus\{v\},V_1\setminus\{v\},\dots)$ is a layering of $G-v$, whose windows are the graphs $W_i-v$.
We now show that $\lay{\ell}(G-v) \leq 1+ \max_{i\geq 0} \lay{\ell}(W_i-v)$, which implies that $\lay{\ell}(G-v)\leq\lay{\ell}(G)$, as desired. If $G-v$ is complete, then $\lay{\ell}(G-v)=0$. If $G-v$ is connected and not complete, then the inequality holds by definition. Now suppose that $G-v$ is disconnected, and let $C$ be a component of $G-v$. Then $(V_0\cap V(C),V_1\cap V(C),\dots)$ is a layering of $C$, and each window $G[(V_i\cup\dots\cup V_{i+\ell-1})\cap V(C)]$ of this layering is a union of components of $W_i-v$. So $\lay{\ell}(C)\leq 1+ \max_{i\geq 0} \lay{\ell}(W_i-v)$ by the previous two cases applied to $C$. Since this holds for every component $C$ of $G-v$, the inequality follows.
\end{proof}

A proof analogous to that of \cref{LAY-123}, using \cref{lay-hereditary} instead of \cref{LAY-monotone}, shows the following.

\begin{cor}
\label{ce-lay-123}
 For every graph $G$,
   \[ \lay{1}(G) \leq \lay{2}(G) \leq \dotsb .\]
\end{cor}

Let $\ell\geq 2$. By \cref{tws-pws-lay-bfs}, \cref{ce-lay-123} and \cref{lay-bfs}, $\ipw(G)-1\leq\lay{2}(G)\leq\lay{\ell}(G)\leq\bfs{\ell}(G)$ for every graph $G$. For even $n$, the $n$-vertex cocktail party graph $K_{2,\dots,2}$ has $\ipw(K_{2,\dots,2})=\frac n2$ by \cref{CompleteMultipartite}. For odd $n$, the $n$-vertex graph obtained from the $(n-1)$-vertex cocktail party graph by adding an isolated vertex has $\lay{\ell}\geq\frac{n-1}{2}-1$, since $\lay{\ell}$ of a disconnected graph is the maximum of $\lay{\ell}$ over its components. On the other hand, $\lay{\ell}(G)\leq\bfs{\ell}(G)\leq\BFS{\ell}(G)\leq|V(G)|$ by \cref{lay-bfs,LAY-vertices}. Hence, for every $\ell\geq 2$, the maximum of $\lay{\ell}(G)$ and the maximum of $\bfs{\ell}(G)$ over all $n$-vertex graphs $G$ are both between $\floor{\frac n2}-1$ and $n$.

\section{Chromatic Number}

This section bounds the parameters introduced in \cref{MainDefinitions,Layerings} in terms of the chromatic number\footnote{A graph $G$ is \defn{$k$-colourable} if each vertex of $G$ can be assigned one of $k$ colours such that adjacent vertices are assigned distinct colours. The \defn{chromatic number} of $G$, denoted $\chi(G)$, is the minimum integer $k$ such that $G$ is $k$-colourable. }, and shows that several of these bounds are tight. \Cref{ce-sec-boxicity} gives a second upper bound on $\itw$ and $\ipw$ in terms of boxicity. This bound is tight for planar graphs. \Cref{ce-sec-random} shows that the bound $\itw\leq\chi$ is tight up to a constant factor for random graphs and for extremal triangle-free graphs. The section concludes by showing that, in contrast to the parameters bounded by a function of $\chi$, graphs with bounded $\LAY{2}$ have bounded average degree.

\subsection{Iterated Treewidth and Pathwidth}

This subsection considers the relationship between chromatic number and the parameters introduced in \cref{MainDefinitions}. First consider $\itw(G)$.

\begin{thm}
    \label{TWS-ChromaticNumber}
    For every graph $G$, \[\itw(G) \leq \chi(G).\]
\end{thm}

\begin{proof}
We proceed by induction on $\chi(G)$. If $G$ is complete, then $\itw(G)=0$ and we are done. Now assume that $G$ is not complete. If $\chi(G)=1$, then $E(G)=\emptyset$, so $G$ is chordal and $\itw(G)\leq 1$. Now assume that $\chi(G)\geq 2$. Let $X:=\{v_1, \dots, v_m\}$ be one of the colour classes in a $\chi(G)$-colouring of $G$. Since $X$ is an independent set, $N_G(v_i)\subseteq V(G)\setminus X$ for each $i\in[m]$. Thus there is a \defn{star-decomposition} of $G$ (that is, a tree-decomposition indexed by a star) in which the central bag is $V(G)\setminus X$, and for each $i\in[m]$ there is a leaf bag $N_G[v_i]$. The subgraph $G[V(G)\setminus X]$ induced by the central bag is $(\chi(G)-1)$-colourable, and thus $\itw(G[V(G)\setminus X])\leq\chi(G)-1$ by induction. In the subgraph induced by a leaf bag $N_G[v_i]$, the vertex $v_i$ is dominant, and deleting $v_i$ leaves the $(\chi(G)-1)$-colourable subgraph $G[N_G(v_i)]$. By \cref{TWS-PWS-DomVertex} and by induction, $\itw(G[N_G[v_i]])=\itw(G[N_G(v_i)])\leq\chi(G)-1$. Hence every bag of this star-decomposition induces a subgraph with $\itw$ at most $\chi(G)-1$. Since $G$ is not complete, $\itw(G)\leq\chi(G)$.
\end{proof}

We now show that the bound in \cref{TWS-ChromaticNumber} is best possible for the complete $k$-partite graph $K_{n_1,\dots,n_k}$ whenever $n_1,\dots,n_k\geq 2$.

\begin{lem}
\label{CompleteMultipartite}
The complete $k$-partite graph $K_{n_1,\dots,n_k}$ satisfies
\[\itw(K_{n_1,\dots,n_k})= \ipw(K_{n_1,\dots,n_k})= |\{ i \in [k]: n_i\geq 2\}|.\]
\end{lem}

\begin{proof}
First we prove the upper bound, $\ipw(K_{n_1,\dots,n_k}) \leq |\{ i \in [k]: n_i\geq 2\}|$. We proceed by induction on $k$. The case $k=0$ is trivial. Now assume that $k\geq 1$. If $n_i=1$ for some $i$, then the vertex in the $i$-th colour class is dominant. By \cref{TWS-PWS-DomVertex}, deleting this vertex does not change $\ipw$, and the claim follows by induction. Now assume that $n_i\geq 2$ for each $i\in[k]$. Let $G:=K_{n_1,\dots,n_k}$. Let $A:=\{v_1,\dots,v_{n_k}\}$ be the $k$-th colour class. Then \((V(G-A)\cup\{v_1\},
V(G-A)\cup\{v_2\},\dots,V(G-A)\cup\{v_{n_k}\})\) is a path-decomposition of $G$, in which the subgraph induced by each bag is isomorphic to $K_{n_1,\dots,n_{k-1},1}$. By the case above (deleting the dominant vertex) and induction, $\ipw(K_{n_1,\dots,n_{k-1},1})=\ipw(K_{n_1,\dots,n_{k-1}})\leq k-1$. Since $n_k\geq 2$, the graph $G$ is not complete, and thus $\ipw(G)\leq k$, as claimed.

We now prove the lower bound, $\itw(K_{n_1,\dots,n_k}) \geq
|\{ i \in [k]: n_i\geq 2\}|$. Let $G:= K_{n_1,\dots,n_k}$. By \cref{TWS-PWS-DomVertex}, it suffices to show that $\itw(G)\geq k$ whenever $n_1,\dots,n_k\geq 2$. We proceed by induction on $k$. If $k=1$, then $G$ is a non-complete graph with $E(G)=\emptyset$, and so $\itw(G)=1$. Now assume that $k\geq 2$. Since $G$ is not complete, by definition there is a tree-decomposition $(B_x:x\in V(T))$ of $G$ with $\itw(G[B_x])\leq \itw(G)-1$ for each $x\in V(T)$. Take such a tree-decomposition with $|V(T)|$ minimal. Then $B_x\not\subseteq B_y$ for each edge $xy\in E(T)$ (otherwise contract $xy$ into $y$ and keep $B_y$, which gives a tree-decomposition with fewer nodes). Since $\itw(G[B_x])<\itw(G)$ for each $x\in V(T)$, no bag equals $V(G)$, so $|V(T)|\geq 2$. Let $x$ be a leaf of $T$, and let $y$ be the neighbour of $x$ in $T$. Since $B_x\not\subseteq B_y$, there exists $v\in B_x\setminus B_y$. Hence $B_x$ is the only bag that contains $v$. By the edge-property of tree-decompositions, $N_{G}(v)\subseteq B_x$. Say $v$ is in the $i$-th colour class of $G$. Thus $G[N_G(v)]\cong K_{n_1,\dots,n_{i-1},n_{i+1},\dots,n_k}$ is an induced subgraph of $G[B_x]$. By \cref{TWS-PWS-Hereditary} and by induction, $\itw(G[B_x]) \geq k-1$. Thus $k-1\leq \itw(G[B_x])\leq \itw(G)-1$, and so $\itw(G)\geq k$, as desired.
\end{proof}

Since every $k$-colourable graph is a subgraph of a complete $k$-partite graph with clique number $k$, \cref{TWS-PWS-SubgraphBound,CompleteMultipartite} imply the following.

\begin{cor}
\label{PWS-ChromaticNumber}
For every graph $G$,
\[\ipw(G)\leq
\tfrac32\, \chi(G).\]
\end{cor}

It is open whether the constant $\frac32$ in \cref{PWS-ChromaticNumber} can be improved.

Now consider iterated treewidth and iterated pathwidth. By \cref{ITWS-ITW-IPWS-IPW,TWS-ChromaticNumber}, and since $\omega(G)\leq\chi(G)$, every graph $G$ satisfies $\ITW(G)\leq\itw(G)+\omega(G)\leq2\chi(G)$. In fact, the same bound holds for iterated pathwidth.

\begin{thm}
\label{TWH-PWH-ChromaticNumber}
For every graph $G$,
 \[\ITW(G)\leq \IPW(G) \leq 2\, \chi(G).\]
\end{thm}

\begin{proof}
The first inequality holds by \cref{ITWS-ITW-IPWS-IPW}. So it suffices to prove that
$\IPW(G) \leq 2 \chi(G)$, which we do by induction on $|V(G)|$. If $G$ is a complete graph, then $\IPW(G)=|V(G)| = \chi(G)\leq 2\chi(G)$, as desired.
Now assume that $G$ is not complete.
Let $X=\{x_1,\dots,x_m\}$ be a colour class in a $\chi(G)$-colouring of $G$, and let $Y:=V(G)\setminus X$.
Then $\chi(G[Y])\leq\chi(G)-1$.
By induction, $\IPW(G[Y])\leq 2(\chi(G)-1)$.
By \cref{DeleteVertex},
$\IPW(G[Y\cup\{x_i\}])\leq 2\chi(G)-1$ for each $i\in[m]$.
Since $X$ is an independent set, $(Y\cup\{x_1\},\dots,Y\cup\{x_m\})$ is a path-decomposition of $G$. Since $G$ is not complete, $\IPW(G)\leq 2\chi(G)$.
\end{proof}

\cref{TWS-ChromaticNumber,PWS-ChromaticNumber,TWH-PWH-ChromaticNumber} imply bounds for graphs on surfaces. Let $G$ be a graph with Euler genus $g\geq 1$. By Heawood's bound~\citep{Heawood1890,Ringel74}, $\chi(G)\leq\floor{\frac12(7+\sqrt{1+24g})}$. Thus $\itw(G)\leq\chi(G)$, $\ipw(G)\leq\frac32\chi(G)$ and $\ITW(G)\leq\IPW(G)\leq 2\chi(G)$ are all in $O(\sqrt g)$. These bounds are tight up to a constant factor. Indeed, the complete $k$-partite graph $K_{2,\dots,2}$ is a subgraph of $K_{2k}$, so its Euler genus is $O(k^2)$. On the other hand, $\itw(K_{2,\dots,2})=\ipw(K_{2,\dots,2})=k$ by \cref{CompleteMultipartite}, and $\ITW(K_{2,\dots,2})=\IPW(K_{2,\dots,2})=2k$ by \cref{TWH-CompleteMultipartite} below. For comparison, the boxicity bound in \cref{Boxicity} gives only $\itw(G)\leq\ipw(G)\in O(\sqrt g\log g)$ for graphs $G$ with Euler genus $g$, since such graphs have boxicity $O(\sqrt g\log g)$~\citep{Esperet16}.

We now show that the bound in \cref{TWH-PWH-ChromaticNumber} is tight for every complete $k$-partite graph with at least two vertices in each colour class.

\begin{lem}
\label{TWH-CompleteMultipartite}
The complete $k$-partite graph $K_{n_1,\dots,n_k}$ satisfies
\[\ITW(K_{n_1,\dots,n_k})= \IPW(K_{n_1,\dots,n_k})=
k+|\{ i \in [k]: n_i\geq 2\}|.\]
\end{lem}

\begin{proof}
Since $\omega(K_{n_1,\dots,n_k})=k$, the upper bound $\ITW(K_{n_1,\dots,n_k})\leq\IPW(K_{n_1,\dots,n_k})\leq k+|\{ i \in [k]: n_i\geq 2\}|$ follows from \cref{ITWS-ITW-IPWS-IPW,CompleteMultipartite}.
We now prove the lower bound,
\[\ITW(K_{n_1,\dots,n_k}) \geq k+|\{ i \in [k]: n_i\geq 2\}|,\]  by induction on $k$. Let $G:= K_{n_1,\dots,n_k}$.
If $k=1$ and $n_1=1$, then $\ITW(G)=1$. If $k=1$ and $n_1\geq 2$, then $E(G)=\emptyset$ and $|V(G)|\geq 2$, so $G$ is not complete, implying that $\ITW(G)\geq 2$. Now assume that $k\geq 2$.

First suppose that $n_i=1$ for some $i\in[k]$. Let $v$ be the vertex in the $i$-th colour class. Then $v$ is dominant, and \cref{TWH-DominantVertex} implies that
$\ITW(G)=\ITW(G-v)+1$.
Note that $G-v\cong K_{n_1,\dots,n_{i-1},n_{i+1},\dots,n_k}$. By induction,
\begin{align*}
\ITW(G)
 =\ITW(G-v)+1
& \geq k-1 +|\{ j \in \{1,\dots,i-1,i+1,\dots,k\}: n_j\geq 2\}| + 1\\
& = k +|\{ j \in [k]: n_j\geq 2\}|,
\end{align*}
as desired. Now assume that $n_i\geq 2$ for each $i\in[k]$.

Since $G$ is not complete, there is a tree-decomposition $(B_x:x\in V(T))$ of $G$ with $\ITW(G[B_x])\leq \ITW(G)-1$ for each $x\in V(T)$. Take such a tree-decomposition with $|V(T)|$ minimal. Then $B_x\not\subseteq B_y$ for each edge $xy\in E(T)$ (otherwise contract $xy$ into $y$ and keep $B_y$, which gives a tree-decomposition with fewer nodes). Since $\ITW(G[B_x])<\ITW(G)$ for each $x\in V(T)$, no bag equals $V(G)$, so $|V(T)|\geq 2$. Let $x$ be a leaf of $T$, and let $y$ be the neighbour of $x$ in $T$. Since $B_x\not\subseteq B_y$, there exists $v\in B_x\setminus B_y$. Hence $B_x$ is the only bag that contains $v$. By the edge-property of tree-decompositions, $N_{G}[v]\subseteq B_x$. Say $v$ is in the $i$-th colour class of $G$. Since $v$ is adjacent to every vertex outside the $i$-th colour class and to no vertex in the $i$-th colour class, $G[N_G[v]]$ is isomorphic to
$G':=K_{n_1,\dots,n_{i-1},1,n_{i+1},\dots,n_k}$.
By \cref{TWH-PWH-Monotone} and by the previous case applied to $G'$,
\[\ITW(G)-1 \geq \ITW(G[B_x])  \geq \ITW(G') \geq k+|\{ j \in \{1,\dots,i-1,i+1,\dots,k\}: n_j\geq 2\}|.\]
Since $n_i\geq 2$, it follows that $\ITW(G) \geq k+|\{ j \in [k]: n_j\geq 2\}|$, as desired.
\end{proof}


Complete graphs have arbitrarily large chromatic number and $\itw=\ipw=0$. Hence $\chi$ is not bounded by any function of $\itw$ or $\ipw$, so the converses of \cref{TWS-ChromaticNumber,PWS-ChromaticNumber} fail. They fail even for graphs with bounded clique number. Indeed, there are triangle-free graphs with bounded $\itw$ and unbounded $\chi$. For example, the class of Burling graphs has unbounded chromatic number~\citep{Burling65}, but \citet{KKLRU} showed that every Burling graph $G$ has a tree-decomposition in which every bag induces a disjoint union of stars. Since every disjoint union of stars is chordal and triangle-free, it follows from \cref{ITWS-ITW-IPWS-IPW} that every Burling graph $G$ satisfies $\itw(G)\leq 2$ and $\ITW(G)\leq 4$. The bound $\ITW(G)\leq 4$ shows that $\chi$ is not bounded by any function of $\ITW$, so the converse of \cref{TWH-PWH-ChromaticNumber} fails. Similarly, \citet{Burling65} showed that every Burling graph $G$ satisfies $\boxicity(G)\leq 3$, so $\itw(G)\leq\ipw(G)\leq 3$ by \cref{Boxicity} below, and $\IPW(G)\leq\ipw(G)+\omega(G)\leq 5$ by \cref{ITWS-ITW-IPWS-IPW}.

By \cref{nHalf}, every $n$-vertex graph $G$ satisfies $\itw(G)\leq\floor{n/2}$. This bound is attained by the complete multipartite graph with $\floor{n/2}$ colour classes of size $2$ and, if $n$ is odd, one colour class of size $1$, by \cref{CompleteMultipartite}. Hence the maximum of $\itw(G)$ taken over all $n$-vertex graphs $G$ equals $\floor{n/2}$. Similarly, it follows from \cref{DeleteVertex}, by induction on $|V(G)|$, that $\ITW(G)\leq|V(G)|$ for every graph $G$, and this bound holds with equality for every complete graph by definition. The bound $\ITW(G)\leq|V(G)|$ is tight even for non-complete graphs, since if $G$ is the complete $k$-partite graph $K_{2,\dots,2}$ with $k\geq 1$, then $\ITW(G)=2k=|V(G)|$ by \cref{TWH-CompleteMultipartite}.

\subsection{Boxicity}
\label{ce-sec-boxicity}

This subsection shows that $\itw$ and $\ipw$ are bounded from above by boxicity. This bound complements the upper bounds in terms of chromatic number in \cref{TWS-ChromaticNumber,PWS-ChromaticNumber}. The \defn{boxicity} of a graph $G$, denoted by \defn{$\boxicity(G)$}, is the minimum integer $d$ such that $G$ is the intersection graph of a set of axis-parallel closed boxes in $\mathbb{R}^d$. In particular, $\boxicity(G)=0$ if and only if $G$ is complete, and $\boxicity(G)\leq 1$ if and only if $G$ is an interval graph. Recall from \cref{MainDefinitions} that $\ipw(G)\leq 1$ if and only if $G$ is an interval graph. The following lemma generalises the fact that $\ipw(G)\leq 1$ for every interval graph $G$.

\begin{lem}
\label{Boxicity}
For every graph $G$,
\[\itw(G) \leq \ipw(G)\leq\boxicity(G).\]
\end{lem}

\begin{proof}
The first inequality holds by \cref{ITWS-ITW-IPWS-IPW}. We prove the second inequality by induction on $k:=\boxicity(G)$.
If $k=0$, then $G$ is complete, and so $\ipw(G)=0$. Now assume that $k\geq 1$. Then there are interval graphs $H_1,\dots,H_k$ with $V(G)=V(H_1)=\dots=V(H_k)$ such that $G=H_1\cap \dots\cap H_k$ (that is, $E(G)=E(H_1)\cap\dots\cap E(H_k)$). As noted in \cref{MainDefinitions}, every interval graph has a path-decomposition in which each bag is a clique. Let $(B_1,\dots,B_n)$ be such a path-decomposition of $H_1$. Since $E(G)\subseteq E(H_1)$, $(B_1,\dots,B_n)$ is also a path-decomposition of $G$. For each $i\in[n]$,
$G[B_i] = H_1[B_i]\cap H_2[B_i]\cap \dots\cap H_k[B_i]$. Since $H_1[B_i]$ is a complete graph, $G[B_i] = H_2[B_i]\cap \dots\cap H_k[B_i]$ (which is the complete graph on $B_i$ if $k=1$). Thus $G[B_i]$ has boxicity at most $k-1$. By induction, $\ipw(G[B_i])\leq k-1$. Hence $\ipw(G)\leq k$.
\end{proof}

The converse of \cref{Boxicity} fails, in the sense that there is no function $f$ such that $\boxicity(G)\leq f(\ipw(G))$ for every graph $G$. To see this, let $G_n$ be the graph obtained from $K_{n,n}$ by removing a perfect matching. Then $G_n$ is the comparability graph of the standard example of an $n$-dimensional poset, so $\boxicity(G_n)\geq\frac n2$ by a result of \citet{ABC11}. On the other hand, $\chi(G_n)\leq 2$, and so $\ipw(G_n)\leq 3$ by \cref{PWS-ChromaticNumber}. In fact, $\ipw(G_n)\leq 2$. To see this, let $\{a_1,\dots,a_n\}$ and $\{b_1,\dots,b_n\}$ be the two colour classes of $G_n$, where $a_ib_i\notin E(G_n)$ for each $i$. Then 
\[(\{a_1,b_1,\dots,b_n\},\dots,\{a_n,b_1,\dots,b_n\})\] 
is a path-decomposition of $G_n$, and the subgraph induced by each bag $\{a_i,b_1,\dots,b_n\}$ is the disjoint union of a star and the isolated vertex $b_i$. This graph is an interval graph.

It is known that $K_t$-minor-free graphs have bounded boxicity. The best known upper bound is $O(t^2\log t)$, due to \citet{EW18}. So \cref{Boxicity} implies that $K_t$-minor-free graphs have bounded $\itw$ and $\ipw$, but the resulting bounds are weaker than those obtained via our direct proof (\cref{KtMinorFree}) or even via chromatic number (\cref{TWH-PWH-ChromaticNumber}).





On the other hand, boxicity gives a tight bound for planar graphs.
\citet{Thomassen86} proved that $\boxicity(G)\leq 3$ for every planar graph $G$. Thus, for every planar graph $G$, \cref{Boxicity} implies
\[\itw(G) \leq \ipw(G)\leq\boxicity(G) \leq 3.\]
This bound is tight, since $K_{2,2,2}$ is planar and
$\itw(K_{2,2,2})= \ipw(K_{2,2,2})=3$ by \cref{CompleteMultipartite}. The bound $\ipw(G)\leq 3$ improves the bounds $\itw(G)\leq 4$ (obtained from the 4-Colour Theorem and \cref{TWS-ChromaticNumber}, or from tree-treewidth as in \cref{ttw-tpw}) and $\ipw(G)\leq 6$ (obtained from \cref{PWS-ChromaticNumber}).
Moreover,
if $G$ is planar, then $\omega(G)\leq 4$, and so $\IPW(G) \leq\ipw(G)+\omega(G) \leq 3 +4 = 7$ by \cref{ITWS-ITW-IPWS-IPW}. This is the best known upper bound on $\IPW(G)$ for planar graphs $G$. It is open whether $\IPW(G)\leq 6$ for every planar graph $G$. The bound $\IPW(G)\leq 6$ would be best possible, since $K_{2,2,2}$ is planar and $\IPW(K_{2,2,2})=6$ by \cref{TWH-CompleteMultipartite}.

\subsection{Random Graphs and Triangle-Free Graphs}
\label{ce-sec-random}

This subsection shows that the upper bound $\itw(G)\leq\chi(G)$ in \cref{TWS-ChromaticNumber} is tight up to a constant factor for random graphs and for extremal triangle-free graphs. We determine $\itw(G)$, up to a constant factor, for the Erd\H{o}s--R\'{e}nyi random graph $G(n, p)$ (both for constant $p$, and for $p \to 0$ with $np\to\infty$), and we determine the maximum of $\itw(G)$, up to a constant factor, over all $n$-vertex triangle-free graphs $G$. In both cases, $\itw(G)$ is within a constant factor of the chromatic number. Thus the upper bound $\itw(G)\leq\chi(G)$ in \cref{TWS-ChromaticNumber} is tight up to a constant factor for these graphs, which are far from complete multipartite. The lower bounds are proved by the same strategy as the lower bound for the rook graph $K_n\square K_n$ in \cref{RookGraphLowerBound}. Specifically, we show that every tree-decomposition has a large bag that induces a graph of the same type (a $t$-joined graph, or a large rook graph), and iterate.

First we prove a general lower bound (\cref{cor:t-joined}). A graph $G$ is \defn{$t$-joined} if, for all disjoint sets $A, B \subseteq V(G)$, each of size at least $t$, some edge of $G$ has one endpoint in $A$ and the other endpoint in $B$. Every induced subgraph of a $t$-joined graph is $t$-joined.

\begin{lem}\label{lem:t-joined-big-bag}
    If $(B_x:x\in V(T))$ is a tree-decomposition of a $t$-joined graph $G$ on $n$ vertices, then some bag $B_x$ has size at least $n - 3(t - 1)$.
\end{lem}

\begin{proof}
    For each $u\in V(G)$, let $T_u$ be the subtree of $T$ induced by $\{x\in V(T):u\in B_x\}$. For each ordered pair $(x,y)$ with $xy\in E(T)$, let $T^{xy}$ be the component of $T-xy$ that contains $y$, let $B_{T^{xy}}:=\bigcup_{z\in V(T^{xy})}B_z$, and let $U_{xy}$ be the union of the vertex-sets of the components $K$ of $G-B_x$ such that $V(K)\subseteq B_{T^{xy}}$. Each component $K$ of $G-B_x$ is connected and avoids $B_x$, so $\bigcup_{u\in V(K)}T_u$ is a connected subgraph of $T-x$, and is therefore contained in $T^{xy}$ for some neighbour $y$ of $x$. Thus $V(K)\subseteq U_{xy}$ for this neighbour $y$. Moreover, $T_u\subseteq T^{xy}$ for each $u\in U_{xy}$.

    We now orient the edges of $T$. For each edge $xy \in E(T)$, add an arc from $x$ to $y$ if $|U_{xy}|\geq t$. Let $xy\in E(T)$. For $u\in U_{xy}$ and $w\in U_{yx}$, the subtrees $T_u\subseteq T^{xy}$ and $T_w\subseteq T^{yx}$ are disjoint, so $u\neq w$ and $uw\notin E(G)$. Hence $U_{xy}$ and $U_{yx}$ are disjoint, and no edge of $G$ joins them. Since $G$ is $t$-joined, $|U_{xy}|\leq t-1$ or $|U_{yx}|\leq t-1$. So no edge of $T$ is oriented in both directions. Thus the number of arcs is at most $|E(T)|<|V(T)|$, and so some node $v\in V(T)$ has no out-arcs. Thus $|U_{vy}|\leq t-1$ for each neighbour $y$ of $v$, and so every component of $G - B_v$ has at most $t - 1$ vertices.

    Let $C_1, \dots, C_s$ be the components of $G - B_v$. So $|V(C_i)| \leq t - 1$ for each $i\in[s]$. Suppose for the sake of contradiction that $\sum_i |V(C_i)| > 3(t - 1)$. Let $s^\ast$ be the minimum integer such that $|\bigcup_{i \leq s^\ast} V(C_i)|\geq t$. Then $|\bigcup_{i \leq s^\ast} V(C_i)|\leq (t-1)+(t-1)$, and so $|\bigcup_{i > s^\ast} V(C_i)| > 3(t-1)-2(t-1)=t-1$. Since no edge of $G$ joins distinct components of $G-B_v$, this contradicts the assumption that $G$ is $t$-joined. Thus $|V(G) \setminus B_v| = \sum_i |V(C_i)| \leq 3(t - 1)$, and so $|B_v| \geq n - 3(t - 1)$.
\end{proof}

The bound $n - 3(t - 1)$ in \cref{lem:t-joined-big-bag} is best possible for $n\geq 6(t-1)$, as shown by the following example. Take disjoint vertex-sets $A, B, C, S_{AB}, S_{BC}, S_{CA}$, where $|S_{AB}| = |S_{BC}| = |S_{CA}| = t - 1$ and the other $n - 3(t - 1)$ vertices are distributed over $A$, $B$ and $C$ as equally as possible. Add all edges within $A \cup B \cup C$ (so $A \cup B \cup C$ is a clique of size $n - 3(t - 1)$), all edges within $A \cup B \cup S_{AB}$, all edges within $B \cup C \cup S_{BC}$, and all edges within $C \cup A \cup S_{CA}$. A short case check shows that the resulting graph is $t$-joined. Moreover, the star-decomposition of this graph with central bag $A \cup B \cup C$ and leaf bags $A \cup B \cup S_{AB}$, $B \cup C \cup S_{BC}$ and $C \cup A \cup S_{CA}$ has maximum bag size $n - 3(t - 1)$, since $|A|,|B|,|C|\geq t-1$ when $n\geq 6(t-1)$.

\begin{cor}\label{cor:t-joined}
    For every integer $t\geq 2$, if a graph $G$ has $n$ vertices and is $t$-joined, then $\itw(G) \geq \frac{n - \omega(G)}{3(t - 1)}$.
\end{cor}

\begin{proof}
    We proceed by induction on $n$. If $n = \omega(G)$, then $G$ is complete, and so both sides equal zero. Now assume that $G$ is not complete. Let $(B_x:x\in V(T))$ be a tree-decomposition of $G$ such that $\itw(G[B_x])\leq\itw(G)-1$ for each $x\in V(T)$. In particular, $B_x\neq V(G)$ for each $x\in V(T)$. By \cref{lem:t-joined-big-bag}, some bag $B_x$ has size at least $n - 3(t - 1)$. Let $G' := G[B_x]$. Then $G'$ is an induced subgraph of $G$ with fewer than $n$ vertices, and so $G'$ is $t$-joined.
    By induction, $\itw(G') \geq (|V(G')| - \omega(G'))/(3(t - 1)) \geq (n - 3(t - 1) - \omega(G))/(3(t - 1)) = (n - \omega(G))/(3(t - 1)) - 1$. Since $\itw(G)\geq 1+\itw(G')$, it follows that $\itw(G) \geq (n - \omega(G))/(3(t - 1))$, as desired.
\end{proof}

We now determine $\itw(G(n,p))$ up to a multiplicative factor of $3 + o(1)$. In fact, we show that, with high probability, $\itw(G(n,p))$ is within a factor of $3 + o(1)$ of the chromatic number of $G(n, p)$.

\begin{thm}\label{thm:Gnp}
    With high probability, the random graph $G(n, p)$ satisfies\textup{:}
    \begin{itemize}[noitemsep]
        \item $(\tfrac16 - o(1)) \frac{n}{\log_{1/(1-p)} n} \leq \itw(G(n, p)) \leq (\tfrac12 + o(1)) \frac{n}{\log_{1/(1-p)} n}$ for constant $p \in (0, 1)$, and
        \item $(\tfrac16 - o(1)) \frac{np}{\log(np)} \leq \itw(G(n, p)) \leq (\tfrac12 + o(1)) \frac{np}{\log(np)}$ if $p \to 0$ and $np \to \infty$.
    \end{itemize}
\end{thm}

\begin{proof}
    The upper bounds follow from $\itw(G) \leq \chi(G)$ (\cref{TWS-ChromaticNumber}) and the known asymptotic values of the chromatic number of $G(n,p)$~\citep{Bollobas88,MK90,Luczak91}.

    We now prove the lower bounds. For a fixed pair of disjoint vertex-sets $A$ and $B$, each of size $t$, the probability that there is no edge between $A$ and $B$ is $(1 - p)^{t^2}$. Thus, by the union bound,
    \begin{equation*}
        \bP(G(n, p) \text{ is not $t$-joined}) \leq \tbinom{n}{t}^2 (1 - p)^{t^2}.
    \end{equation*}
    First consider constant $p \in (0, 1)$. With high probability, $\omega(G(n, p)) = O_p(\log n) = o(n)$. Thus, by \cref{cor:t-joined}, it suffices to show that, for every $\epsilon > 0$, with high probability $G(n, p)$ is $t$-joined for $t = (2 + \epsilon) \log_{1/(1 - p)} n$. For this $t$,
    \begin{equation*}
        \tbinom{n}{t}^2 (1 - p)^{t^2} \leq \bigl(n^2 (1 - p)^t\bigr)^t = \bigl(n^2 n^{-2-\epsilon}\bigr)^t = n^{-\epsilon t} = o(1),
    \end{equation*}
    as desired. Second, consider $p = p(n)$ where $p \to 0$ and $np \to \infty$. With high probability, $\omega(G(n, p)) \leq \omega(G(n, \tfrac12)) = O(\log n) = o(n)$. Thus, by \cref{cor:t-joined}, it suffices to show that, for every $\epsilon > 0$, with high probability $G(n, p)$ is $t$-joined for $t = (2 + \epsilon) \log(np)/p$. For this $t$,
    \begin{equation*}
        \tbinom{n}{t}^2 (1 - p)^{t^2} \leq \bigl((en/t)^2 e^{-pt}\bigr)^t = \Bigl(\Bigl(\tfrac{e}{2 + \epsilon} \tfrac{np}{\log(np)}\Bigr)^2 (np)^{-(2 + \epsilon)}\Bigr)^t \leq (np)^{-\epsilon t} = o(1),
    \end{equation*}
    as desired.
\end{proof}

We now determine, up to a constant factor, the maximum of $\itw(G)$ over all $n$-vertex triangle-free graphs $G$. Again, this maximum has the same growth rate as the maximum chromatic number of an $n$-vertex triangle-free graph.

\begin{thm}\label{thm:triangle-free}
    As $n \to \infty$,
    \[
    \max\set{\itw(G) \colon G \textup{ is $n$-vertex and triangle-free}} = \Theta\bigl((n/\log n)^{1/2}\bigr).
    \]
\end{thm}

\begin{proof}
    \citet{DI22} showed that every $n$-vertex triangle-free graph has chromatic number at most $(2 + o(1))\sqrt{n/\log n}$. Thus, by \cref{TWS-ChromaticNumber}, every $n$-vertex triangle-free graph $G$ satisfies $\itw(G)\leq (2 + o(1)) \sqrt{n/\log n}$, which is the required upper bound. For the lower bound, \citet{LL12} showed that there is a universal constant $c > 0$ such that, for every sufficiently large integer $t$, there is a $t$-joined triangle-free graph on $\floor{ct^2/\log t}$ vertices. Let $n = \floor{ct^2/\log t}$, and note that $t = O(\sqrt{n\log n})$. Let $G$ be an $n$-vertex triangle-free $t$-joined graph. Since $\omega(G)\leq 2$, \cref{cor:t-joined} implies that $\itw(G) = \Omega(\sqrt{n/\log n})$. For other values of $n$, let $n'$ be the largest integer with $n'\leq n$ of the form $\floor{ct^2/\log t}$, and let $G$ be obtained from an $n'$-vertex triangle-free $t$-joined graph $G'$ by adding $n-n'$ isolated vertices. Since $n'=(1-o(1))n$ and $G'$ is an induced subgraph of $G$, \cref{TWS-PWS-Hereditary} implies that $\itw(G)\geq\itw(G')=\Omega(\sqrt{n/\log n})$, as desired.
\end{proof}


\subsection{Layering Parameters}

This subsection considers the relationship between chromatic number and the layering-based parameters introduced in \cref{Layerings}, with $\ell=1$. In contrast to \cref{TWS-ChromaticNumber}, $\lay{1}$ is bounded by a logarithmic function of $\chi$, and $\LAY{1}$ is tied to $\chi$ in both directions.
The next lemma is well known.

\begin{lem}
\label{bfs1bipartite}
Every bipartite graph $G$ satisfies $\bfs{1}(G)\leq 1$ and $\BFS{1}(G)\leq 2$.
\end{lem}

\begin{proof}
Since $\bfs{1}$ and $\BFS{1}$ of a graph are the maxima over its components, and since $K_1$ and $K_2$ satisfy the claim, we may assume that $G$ is connected and not complete. Let $r\in V(G)$, and let $(V_0,V_1,\dots)$ be the BFS layering of $G$ rooted at $r$. Since $G$ is bipartite, each $V_i$ is an independent set (an edge with both ends in $V_i$ would give an odd closed walk through $r$). Hence $\bfs{1}(G[V_i])=0$ and $\BFS{1}(G[V_i])\leq 1$ for each $i\geq 0$. Thus $\bfs{1}(G)\leq 1$ and $\BFS{1}(G)\leq 2$.
\end{proof}

The next two lemmas show that $\LAY{1}$ and $\chi$ are tied, in the sense that each is bounded by a function of the other.

\begin{lem}
\label{LAY-chi}
For every graph $G$,
\[\LAY{1}(G) \leq \chi(G).\]
\end{lem}

\begin{proof}
We proceed by induction on $|V(G)|$. If $G$ is complete, then $\LAY{1}(G)=|V(G)|=\chi(G)$.
If $G$ is disconnected with components $G_1,\dots,G_k$, then $\LAY{1}(G_i)\leq\chi(G_i)$ for each $i$ by induction, implying that
$\LAY{1}(G)=\max_i \LAY{1}(G_i)\leq\max_i \chi(G_i) = \chi(G)$, as desired.
Now assume that $G$ is connected and not complete. Then $\chi(G)\geq 2$. Let $V_0$ be a colour class in a $\chi(G)$-colouring of $G$, and let $V_1:=V(G)\setminus V_0$. Since $G$ is connected and not complete, $V_0$ and $V_1$ are non-empty. Every partition of $V(G)$ into two parts is a layering, so $(V_0,V_1)$ is a layering of $G$. Moreover, $\chi(G[V_i])\leq\chi(G)-1$ for each $i\in\{0,1\}$. By induction,
$\LAY{1}(G[V_i]) \leq \chi(G)-1$ for each $i\in\{0,1\}$. Thus $\LAY{1}(G) \leq 1 + \max_i \LAY{1}(G[V_i]) \leq \chi(G)$, as desired.
\end{proof}

\begin{lem}
\label{chi-LAY}
For every graph $G$,
\[\chi(G)\leq 2^{\LAY{1}(G)}.\]
\end{lem}

\begin{proof}
We proceed by induction on $|V(G)|$.
If $G$ is a complete graph $K_n$, then $\chi(G) =n \leq 2^n = 2^{\LAY{1}(G)}$.
If $G$ is disconnected with components $G_1,\dots,G_k$, then $\LAY{1}(G)=\max_i\LAY{1}(G_i)$, and by induction,
\[\chi(G)=\max_i \chi(G_i) \leq\max_i 2^{\LAY{1}(G_i)} = 2^{\LAY{1}(G)},\]
as desired. Now assume that $G$ is connected and not complete.
If $\LAY{1}(G)=1+\LAY{1}(G-r)$ for some vertex $r\in V(G)$, then
$\chi(G-r)\leq 2^{\LAY{1}(G-r)}$ by induction, implying that
\[\chi(G)\leq 1+ \chi(G-r) \leq 1 + 2^{\LAY{1}(G-r)} = 1 + 2^{\LAY{1}(G)-1} \leq 2^{\LAY{1}(G)},\]
as desired. Otherwise,
$\LAY{1}(G)=1+ \max_{i\geq 0} \LAY{1}(W_i)$ for some layering $(V_0,V_1,\dots)$ of $G$,
where $W_i:= G[V_i]$.
We may assume that $|V(W_i)|<|V(G)|$ for each $i\geq 0$.
By induction,
$\chi(W_i)\leq 2^{\LAY{1}(W_i)} \leq 2^{\LAY{1}(G)-1}$ for each $i\geq 0$.
Let $C_1$ and $C_2$ be disjoint sets with $|C_1|=|C_2|=2^{\LAY{1}(G)-1}$.
For each even $i$, fix a proper colouring of $W_i$ using colour set $C_1$.
For each odd $i$, fix a proper colouring of $W_i$ using colour set $C_2$.
Since every edge of $G$ joins two vertices in the same layer or in consecutive layers, the union of these colourings is a proper colouring of $G$ with $|C_1|+|C_2|=2^{\LAY{1}(G)}$ colours, as desired.
\end{proof}

The upper bound on $\LAY{1}$ in \cref{LAY-chi} can be substantially improved for $\lay{1}$.

\begin{lem}
\label{lay-chi}
For every non-empty graph $G$,
\[\lay{1}(G) \leq \ceil{\log_2\chi(G)}.\]
\end{lem}

\begin{proof}
It suffices to show that for every integer $k\geq 0$, every $2^k$-colourable graph $G$ satisfies $\lay{1}(G)\leq k$.
We proceed by induction on $|V(G)|$.
If $G$ is complete, then $\lay{1}(G)=0 \leq k$.
If $G$ is disconnected with components $G_1,\dots,G_c$, then $\lay{1}(G_i)\leq k$ for each $i$ by induction, implying that
$\lay{1}(G)=\max_i \lay{1}(G_i)\leq k$, as desired.
Now assume that $G$ is connected and not complete.
Then $2\leq\chi(G)\leq 2^k$, and so $k\geq 1$. Partition the colour classes of a $\chi(G)$-colouring of $G$ into two non-empty groups, each with at most $2^{k-1}$ colour classes. Let $V_0$ be the union of the colour classes in the first group, and let $V_1:=V(G)\setminus V_0$. Then $V_0$ and $V_1$ are non-empty, and $(V_0,V_1)$ is a layering of $G$ such that $G[V_i]$ is $2^{k-1}$-colourable for each $i\in\{0,1\}$. By induction,
$\lay{1}(G[V_i]) \leq k-1$ for each $i\in\{0,1\}$. Thus $\lay{1}(G) \leq 1 + \max_i \lay{1}(G[V_i]) \leq k$, as desired.
\end{proof}

We now show that every class of graphs with bounded $\lay{1}$ is linearly $\chi$-bounded\footnote{A graph class $\GG$ is \defn{$\chi$-bounded} if, for some function $f$, every graph $G\in\GG$ satisfies $\chi(G)\leq f( \omega(G))$. A graph class $\GG$ is \defn{linearly $\chi$-bounded} if, for some constant $c$, every graph $G\in\GG$ satisfies $\chi(G)\leq c\, \omega(G)$. }.

\begin{lem}
\label{ce-chi-lay-omega}
For every graph $G$,
\[\chi(G)\leq 2^{\lay{1}(G)} \,\omega(G).\]
\end{lem}

\begin{proof}
We proceed by induction on $|V(G)|$.
If $G$ is a complete graph $K_n$, then $\chi(G) =n =2^0 n  = 2^{\lay{1}(G)}\,\omega(G)$.
If $G$ is disconnected with components $G_1,\dots,G_k$, then $\lay{1}(G)=\max_i\lay{1}(G_i)$, and by induction,
\[\chi(G)=\max_i \chi(G_i) \leq\max_i 2^{\lay{1}(G_i)}\,\omega(G_i) \leq 2^{\lay{1}(G)}\,\omega(G),\]
as desired. Now assume that $G$ is connected and not complete.
If $\lay{1}(G)=1+\lay{1}(G-r)$ for some vertex $r\in V(G)$, then by induction,
$\chi(G-r)\leq 2^{\lay{1}(G-r)}\,\omega(G-r) \leq 2^{\lay{1}(G-r)}\,\omega(G)$, implying that
\[\chi(G)\leq 1+ \chi(G-r) \leq 1 + 2^{\lay{1}(G-r)}\omega(G) = 1 + 2^{\lay{1}(G)-1}\,\omega(G) \leq 2^{\lay{1}(G)}\,\omega(G),\]
as desired. Otherwise,
$\lay{1}(G)=1+ \max_{i\geq 0} \lay{1}(W_i)$ for some layering $(V_0,V_1,\dots)$ of $G$, where $W_i:=G[V_i]$.
We may assume that $|V(W_i)|<|V(G)|$ for each $i\geq 0$. By induction,
$\chi(W_i)\leq 2^{\lay{1}(W_i)}\,\omega(W_i) \leq 2^{\lay{1}(G)-1} \omega(G)$ for each $i\geq 0$.
Let $C_1$ and $C_2$ be disjoint sets with $|C_1|=|C_2|=2^{\lay{1}(G)-1} \omega(G)$.
For each even $i$, fix a proper colouring of $W_i$ using colour set $C_1$.
For each odd $i$, fix a proper colouring of $W_i$ using colour set $C_2$.
Since every edge of $G$ joins two vertices in the same layer or in consecutive layers, the union of these colourings is a proper colouring of $G$ with $|C_1|+|C_2|=2^{\lay{1}(G)} \omega(G)$ colours, as desired.
\end{proof}

Applying \cref{ce-chi-lay-omega} with $\omega(G)\leq 2$, and \cref{lay-chi}, it follows that every triangle-free graph $G$ satisfies $\log_2\chi(G)-1\leq\lay{1}(G)\leq\ceil{\log_2\chi(G)}$. The $n$-vertex triangle-free graphs $G$ in the proof of \cref{thm:triangle-free} satisfy $\itw(G)=\Omega(\sqrt{n/\log n})$, and thus have chromatic number $\Omega(\sqrt{n/\log n})$ by \cref{TWS-ChromaticNumber}. Hence these graphs satisfy $\lay{1}(G)=\Omega(\log n)$. Since every $n$-vertex graph $G$ satisfies $\lay{1}(G)\leq\ceil{\log_2 n}$ by \cref{lay-chi}, the maximum of $\lay{1}(G)$ over $n$-vertex graphs $G$ is $\Theta(\log n)$. By the 4-Colour Theorem~\citep{AH89,RSST97}, \cref{lay-chi} also implies that $\lay{1}(G)\leq 2$ for every planar graph $G$.

\subsection{Density}

This subsection shows that, unlike the parameters considered so far in this section, $\LAY{2}$ and $\lay{2}$ control the number of edges of a graph.
\Cref{TWH-PWH-ChromaticNumber,LAY-chi,bfs1bipartite} show that graphs with bounded $\ITW$, $\IPW$, $\LAY{1}$ or $\BFS{1}$ can be dense (that is, $|E(G)|\in\Omega(|V(G)|^2)$). For example, every complete bipartite graph $G$ satisfies $\ITW(G)\leq\IPW(G)\leq 4$, $\LAY{1}(G)\leq 2$ and $\BFS{1}(G)\leq 2$. In contrast, graphs with bounded $\LAY{2}$ have bounded average degree, as we now show.

\begin{lem}
\label{BFS-AvgDeg}
For every graph $G$,
\[|E(G)|\leq 2^{\LAY{2}(G)}|V(G)|.\]
\end{lem}

\begin{proof}
We proceed by induction on $|V(G)|$.
If $G$ is a complete graph $K_n$, then $|E(G)|=\binom{n}{2} \leq 2^n n = 2^{\LAY{2}(G)}|V(G)|$.
If $G$ is disconnected with components $G_1,\dots,G_k$, then
$\LAY{2}(G)=\max_i\LAY{2}(G_i)$, and by induction,
\[|E(G)|=\sum_i|E(G_i)| \leq \sum_i 2^{\LAY{2}(G_i)}|V(G_i)| \leq 2^{\LAY{2}(G)} \sum_i |V(G_i)| = 2^{\LAY{2}(G)} |V(G)|,\] as desired.
Now assume that $G$ is connected and not complete.
If $\LAY{2}(G)=1+\LAY{2}(G-r)$ for some vertex $r\in V(G)$, then by induction, and since $\deg_G(r)<|V(G)|$,
\begin{align*}
    |E(G)|=\deg_G(r) + |E(G-r)|
    & \leq
    \deg_G(r) + 2^{\LAY{2}(G-r)}|V(G-r)|\\
    & <
(1 + 2^{\LAY{2}(G)-1})|V(G)| \\
& \leq
2^{\LAY{2}(G)}|V(G)|,
\end{align*}
as desired.
Otherwise, $\LAY{2}(G)=1+ \max_{i\geq 0} \LAY{2}(W_i)$ for some layering $(V_0,V_1,\dots)$ of $G$, where $W_i:=G[V_i\cup V_{i+1}]$.
We may assume that $|V(W_i)|<|V(G)|$ for each $i\geq 0$.
By induction,
\[|E(W_i)| \leq 2^{\LAY{2}(W_i)} |V(W_i)|
\leq 2^{\LAY{2}(G)-1} |V(W_i)|\]
for each $i\geq 0$.
Since every edge of $G$ is in at least one of $W_0,W_1,\dots$, and each vertex of $G$ is in at most two of $W_0,W_1,\dots$,
\[|E(G)| \leq \sum_{i\geq 0} |E(W_i)|
\leq 2^{\LAY{2}(G)-1} \sum_{i\geq 0}  |V(W_i)|
\leq 2^{\LAY{2}(G)} |V(G)|,
\]
as desired.
\end{proof}

It is open whether the exponential dependence on $\LAY{2}(G)$ in \cref{BFS-AvgDeg} is necessary. The next lemma is an analogue of \cref{BFS-AvgDeg} for $\lay{2}$, in which the bound also depends on the clique number, which is necessary since $\lay{2}(K_n)=0$. The proof is nearly identical to that of \cref{BFS-AvgDeg}, so we omit it. 

\begin{lem}
\label{bfs-edges}
For every graph $G$,
\[|E(G)| \leq 2^{\lay{2}(G)}\,\omega(G)\,|V(G)|.\]
\end{lem}


\section{Maximum Degree}

This section bounds $\ITW(G)$ and $\itw(G)$, and then $\IPW(G)$ and $\ipw(G)$, in terms of the maximum degree $\Delta(G)$. Combining Brooks' Theorem~\citep{Brooks41} with \cref{TWS-ChromaticNumber} already gives $\itw(G)\leq\Delta(G)$ when $\Delta(G)\geq 3$, and the results here improve this bound. The following useful result is independently due to \citet{BollMan-VertexPartitions-BLMS79} and \citet{Borodin-PhD79} (also see \citep[Theorem~2']{BKT00}).

\begin{thm}
\label{Borodin}
Let $G$ be a graph with maximum degree at most $\Delta$, where $\Delta\geq 3$, such that no component of $G$ is isomorphic to $K_{\Delta+1}$. Let $k_1,\dots,k_s$ be positive integers such that $s\geq 2$ and $k_1+\dots+k_s=\Delta$. Then there is a partition $\{V_1,\dots,V_s\}$ of $V(G)$ such that $G[V_i]$ is $(k_i-1)$-degenerate and $\Delta(G[V_i])\leq k_i$, for each $i\in[s]$.
\end{thm}

%

\begin{thm}
\label{ITW-MaxDegree}
    For every graph $G$, \[\ITW(G)\leq\Delta(G)+2.\]
\end{thm}

\begin{proof}
We proceed by induction on $\Delta(G)$. If $\Delta(G)\leq 2$, then every component of $G$ is a path or a cycle, so $\tw(G)\leq\Delta(G)$, and $\ITW(G)\leq\tw(G)+2\leq\Delta(G)+2$ by \cref{BoundsTrewidthPathwidth}. Now assume that $\Delta(G)\geq 3$. If $G$ is complete, then $\ITW(G)=|V(G)|=\Delta(G)+1$. Now assume that $G$ is not complete.
Let $G'$ be the union of the components of $G$ that are not isomorphic to $K_{\Delta(G)+1}$.
By \cref{Borodin} applied to $G'$ with $\Delta:=\Delta(G)$, $k_1=1$ and $k_2=\Delta(G)-1$, there is a partition $\{I,B\}$ of $V(G')$ such that $I$ is an independent set in $G'$ and $\Delta(G'[B])\leq\Delta(G)-1$. Construct a star-decomposition of $G$ with central bag $B$, with one leaf bag $N_G[v]$ for each $v\in I$, and with one leaf bag $C$ for each component of $G$ that is isomorphic to $K_{\Delta(G)+1}$ and has vertex-set $C$. Since $G[B]=G'[B]$, by induction, $\ITW(G[B])\leq \Delta(G[B])+2\leq\Delta(G)+1$. For each $v\in I$,
we have $\ITW(G[N_G[v]]) \leq |N_G[v]| \leq \Delta(G)+1$.
For each component of $G$ that is isomorphic to $K_{\Delta(G)+1}$ and has vertex-set $C$, we have $\ITW(G[C])=\Delta(G)+1$. Hence every bag of this star-decomposition induces a subgraph with $\ITW$ at most $\Delta(G)+1$. Since $G$ is not complete, $\ITW(G)\leq \Delta(G)+2$.
\end{proof}

The bound in \cref{ITW-MaxDegree} is tight whenever $G$ has a component isomorphic to $K_{\Delta(G)+1}$ and at least one vertex not in this component. Indeed, such a graph $G$ is not complete, and every tree-decomposition of $G$ has a bag that contains the vertex-set of this component, so this bag induces a subgraph with $\ITW$ at least $\Delta(G)+1$ by \cref{TWH-PWH-Monotone}. Hence $\ITW(G)\geq\Delta(G)+2$.

Now consider $\itw(G)$ for graphs $G$ with given maximum degree.
Let $G$ be a graph with $\Delta(G)\geq 3$. Then Brooks' Theorem and \cref{TWS-ChromaticNumber} imply that $\itw(G)\leq \Delta(G)$. To see this, note that each component $C$ of $G$ that is not isomorphic to $K_{\Delta(G)+1}$ is $\Delta(G)$-colourable by Brooks' Theorem, so $\itw(C)\leq\Delta(G)$ by \cref{TWS-ChromaticNumber}. Each component of $G$ that is isomorphic to $K_{\Delta(G)+1}$ has $\itw$ equal to $0$. Combining tree-decompositions of the components of $G$ (where each complete component is a single bag) gives $\itw(G)\leq\Delta(G)$. This bound is improved by the next two results.

\begin{thm}
\label{itw-MaxDegree3}
    $\itw(G)\leq 2$ for every graph $G$ with maximum degree at most $3$.
\end{thm}

\begin{proof}
   If $G$ is complete, then $\itw(G)=0$. Now assume that $G$ is not complete. Let $G'$ be the union of the components of $G$ that are not isomorphic to $K_4$.
   By \cref{Borodin} applied to $G'$ with $\Delta:=3$, $k_1=1$ and $k_2=2$, there is a partition $\{I,B\}$ of $V(G')$ such that $I$ is an independent set in $G'$ and $G'[B]$ is $1$-degenerate. Since every $1$-degenerate graph is a forest, $G'[B]$ is a forest.
   Construct a star-decomposition of $G$ with central bag $B$, with one leaf bag $N_G[v]$ for each $v\in I$, and with
   one leaf bag $C$ for each component of $G$ that is isomorphic to $K_4$ and has vertex-set $C$.
   Every bag of this star-decomposition induces a chordal graph, since every forest is chordal, every graph on at most four vertices with a dominant vertex is chordal, and $K_4$ is chordal.
   Hence every bag induces a subgraph with $\itw$ at most $1$.
   Since $G$ is not complete, $\itw(G)\leq 2$.
\end{proof}

The bound in \cref{itw-MaxDegree3} is best possible for every non-chordal graph with maximum degree at most $3$, since every non-chordal graph $G$ satisfies $\itw(G)\geq 2$.

\begin{thm}
\label{itw-MaxDegree}
    $\itw(G)\leq \Delta(G)-1$ for every graph $G$ with maximum degree $\Delta(G)\geq 3$.
\end{thm}

\begin{proof}
We proceed by induction on $\Delta(G)$. \cref{itw-MaxDegree3} handles the base case $\Delta(G)=3$. Now assume that $\Delta(G)\geq 4$. If $G$ is complete, then $\itw(G)=0$. Now assume that $G$ is not complete.
\citet{HHHW} showed that every graph $G$ has a tree-decomposition $(B_x:x\in V(T))$ such that, for each $x\in V(T)$ and for all distinct $v,w\in B_x$, there is a $vw$-path $P$ in $G$ with $V(P)\cap B_x=\{v,w\}$. Since $G$ is not complete, to prove that $\itw(G)\leq \Delta(G)-1$ it suffices to show that $\itw(G[B_x])\leq\Delta(G)-2$ for each $x\in V(T)$. If $3\leq\Delta(G[B_x])\leq\Delta(G)-1$, then $\itw(G[B_x])\leq\Delta(G[B_x])-1\leq\Delta(G)-2$ by induction. If $\Delta(G[B_x])\leq 2$, then $\itw(G[B_x])\leq 2\leq\Delta(G)-2$ by \cref{itw-MaxDegree3}. Now assume that
$\Delta(G[B_x])=\Delta(G)$. Let $v$ be a vertex of maximum degree in $G[B_x]$. Then $v$ has $\Delta(G)$ neighbours in $G$, and all of them are in $B_x$. Suppose that some vertex $w\in B_x\setminus\{v\}$ is not adjacent to $v$. Let $P$ be a $vw$-path in $G$ with $V(P)\cap B_x=\{v,w\}$. Since $v$ and $w$ are not adjacent, $|V(P)|\geq 3$, and so the neighbour of $v$ in $P$ is not in $B_x$. This contradicts the fact that every neighbour of $v$ is in $B_x$. Hence $v$ is dominant in $G[B_x]$, and $|B_x|=\Delta(G)+1$. By \cref{TWS-PWS-DomVertex,nHalf},
\[\itw(G[B_x])=\itw(G[B_x\setminus\{v\}])\leq \tfrac12 |B_x\setminus \{v\}| = \tfrac12\Delta(G)\leq\Delta(G)-2,\]
where the final inequality holds since $\Delta(G)\geq 4$, as desired.
\end{proof}

We conjecture the following bound, which would be tight for $K_{2,\dots,2}$ for even $\Delta$, since the complete $k$-partite graph $K_{2,\dots,2}$ has maximum degree $\Delta=2k-2$ and satisfies $\itw(K_{2,\dots,2})=k=\frac{\Delta}{2}+1$ by \cref{CompleteMultipartite}.

\begin{conj}
\label{MaxDegreeConj}
    $\itw(G)\leq \floor{\frac{\Delta}{2}}+1$ for every graph $G$ with maximum degree at most $\Delta$.
\end{conj}

Note that \cref{itw-MaxDegree} implies the $\Delta=4$ case of \cref{MaxDegreeConj}, and \cref{itw-MaxDegree3} implies the $\Delta=3$ case. The first open case of \cref{MaxDegreeConj} is $\Delta=5$.

Finally, consider the iterated pathwidth parameters. Since $\chi(G)\leq\Delta(G)+1$, \cref{TWH-PWH-ChromaticNumber} implies that $\IPW(G)\leq 2\Delta(G)+2$ for every graph $G$. Now let $G$ be a graph with $\Delta(G)\geq 3$. As in the argument above for $\itw$, each component $C$ of $G$ that is not isomorphic to $K_{\Delta(G)+1}$ satisfies $\chi(C)\leq\Delta(G)$ by Brooks' Theorem, and thus $\ipw(C)\leq\floor{\frac32\Delta(G)}$ by \cref{PWS-ChromaticNumber} and $\IPW(C)\leq 2\Delta(G)$ by \cref{TWH-PWH-ChromaticNumber}. Each complete component has $\ipw$ equal to $0$, and has at most $\Delta(G)+1\leq 2\Delta(G)-1$ vertices. Concatenating path-decompositions of the components of $G$ (where each complete component is a single bag) gives $\ipw(G)\leq\floor{\frac32\Delta(G)}$ and $\IPW(G)\leq 2\Delta(G)$. These are the bounds for maximum degree in \cref{tab:main}.

\section{Joins and Products}
\label{JoinsProducts}

This section studies how $\itw$ and $\ipw$ behave under three graph operations, namely joins, strong products and cartesian products. The results for joins are used in \cref{PW-TW-Tight} to show that the factor $2$ in \cref{PW-TW} is best possible, and the results for cartesian products determine $\itw$ of the rook graph up to a constant factor.

\subsection{Joins}
\label{Joins}

This subsection shows that $\itw$ and $\ipw$ are additive under joins. The \defn{join} $G+H$ of graphs $G$ and $H$ is obtained from the disjoint union of $G$ and $H$ by adding every edge between $V(G)$ and $V(H)$.

\begin{lem}
\label{Join}
For all graphs $G$ and $H$,
\[\ipw(G+H)=\ipw(G)+\ipw(H) \text{ and } \itw(G+H)=\itw(G)+\itw(H).\]
\end{lem}

\begin{proof}
We prove the second equality. The proof of the first equality is the same, with path-decompositions in place of tree-decompositions. Throughout, the empty graph is considered to be complete, $G+H:=G$ if $H$ is empty, and $G+H:=H$ if $G$ is empty.

We first show that $\itw(G+H)\leq\itw(G)+\itw(H)$ by induction on $|V(G)|$. If $G$ is complete, then $G+H$ is obtained from $H$ by adding $|V(G)|$ dominant vertices, so $\itw(G+H)=\itw(H)=\itw(G)+\itw(H)$ by \cref{TWS-PWS-DomVertex}. Now assume that $G$ is not complete. Then $G+H$ is not complete, and by definition $G$ has a tree-decomposition $(B_x:x\in V(T))$ such that $\itw(G[B_x])\leq\itw(G)-1$ for each $x\in V(T)$. In particular, $B_x\neq V(G)$, and thus $|B_x|<|V(G)|$, for each $x\in V(T)$. Moreover, $(B_x\cup V(H):x\in V(T))$ is a tree-decomposition of $G+H$, and $(G+H)[B_x\cup V(H)]=G[B_x]+H$ for each $x\in V(T)$. Hence, by the definition of $\itw$ and by induction,
\begin{align*}
\itw(G+H)&\leq 1+\max_{x\in V(T)}\itw(G[B_x]+H)\\
&\leq 1+\max_{x\in V(T)}\itw(G[B_x])+\itw(H)\leq\itw(G)+\itw(H).
\end{align*}

We now show that $\itw(G+H)\geq\itw(G)+\itw(H)$ by induction on $|V(G)|+|V(H)|$. If $G$ and $H$ are both complete, then $G+H$ is complete, and both sides are $0$. If $G$ is complete and $H$ is not, then $H$ is an induced subgraph of $G+H$, so $\itw(G+H)\geq\itw(H)=\itw(G)+\itw(H)$ by \cref{TWS-PWS-Hereditary}. The case in which $H$ is complete and $G$ is not is symmetric.

Now assume that neither $G$ nor $H$ is complete. Then $G+H$ is not complete, so by definition there is a tree-decomposition $(B_x:x\in V(T))$ of $G+H$ such that $\itw((G+H)[B_x])\leq\itw(G+H)-1$ for each $x\in V(T)$. In particular, $B_x\neq V(G+H)$ for each $x\in V(T)$. For each vertex $v$ of $G+H$, let $T_v:=\{x\in V(T):v\in B_x\}$, which induces a subtree of $T$.

We first show that some bag contains $V(G)$ or some bag contains $V(H)$. Suppose that no bag contains $V(H)$. By the Helly property for subtrees of a tree, there are vertices $h_1,h_2\in V(H)$ such that $T_{h_1}$ and $T_{h_2}$ are disjoint. Each vertex $g\in V(G)$ is adjacent to $h_1$ and $h_2$, so $T_g$ intersects both $T_{h_1}$ and $T_{h_2}$. Since $T_g$ is connected, $T_g$ contains the path $Q$ in $T$ between $T_{h_1}$ and $T_{h_2}$. Thus every bag $B_x$ with $x\in V(Q)$ contains $V(G)$.

Since the two remaining cases are symmetric, we may assume that some bag contains $V(H)$. Then $T_H:=\bigcap_{h\in V(H)}T_h$ is a non-empty subtree of $T$. For each $x\in V(T)$, let $G_x:=G[B_x\cap V(G)]$. For each $x\in V(T_H)$, we have $(G+H)[B_x]=G_x+H$.

We now show that $(B_x\cap V(G):x\in V(T_H))$ is a tree-decomposition of $G$. Let $x\in V(T)\setminus V(T_H)$. Let $y$ be the node of $T_H$ closest to $x$ in $T$, and let $z$ be the neighbour of $y$ on the $yx$-path in $T$. Since $z\notin V(T_H)$, there is a vertex $h\in V(H)$ with $h\in B_y\setminus B_z$. So $T_h$ is contained in the component of $T-yz$ that contains $y$. Each vertex $g\in B_x\cap V(G)$ is adjacent to $h$, so $T_g$ contains $x$ and intersects $T_h$. Since $T_g$ is connected, $y\in T_g$, that is, $g\in B_y$. Thus $B_x\cap V(G)\subseteq B_y$. Hence every vertex and every edge of $G$ is in some bag $B_x$ with $x\in V(T_H)$. Moreover, for each $g\in V(G)$, the set $T_g\cap V(T_H)$ induces a subtree of $T$, since it is the intersection of two subtrees. So $(B_x\cap V(G):x\in V(T_H))$ is a tree-decomposition of $G$, as claimed.

Since $G$ is not complete, the definition of $\itw(G)$ applied to this tree-decomposition implies that there is a node $x\in V(T_H)$ such that $\itw(G_x)\geq\itw(G)-1$. Since $V(H)\subseteq B_x\neq V(G+H)$, we have $|V(G_x)|<|V(G)|$. By the choice of $(B_x:x\in V(T))$ and by induction,
\[\itw(G+H)\geq 1+\itw(G_x+H)\geq 1+\itw(G_x)+\itw(H)\geq\itw(G)+\itw(H). \qedhere\]
\end{proof}

\subsection{Products}
\label{Products}

This subsection bounds $\itw$ (and related parameters) of cartesian and strong products in terms of the parameters of the factors. A key example is the rook graph, for which we show that $\itw$ grows logarithmically. The \defn{cartesian product} of graphs $G_{1}$ and $G_{2}$ is the graph $G_{1} \square G_{2}$ with vertex-set $V(G_{1} \square G_{2}) := \{(a, v) : a \in V(G_{1}), v \in V(G_{2})\}$, in which distinct vertices $(a, v)$ and $(b, u)$ are adjacent if and only if either $ab \in E(G_{1})$ and $v = u$, or $a = b$ and $uv \in E(G_{2})$. The \defn{strong product} of graphs $G_{1}$ and $G_{2}$ is the graph $G_{1} \boxtimes G_{2}$ with vertex-set $V(G_{1} \boxtimes G_{2}) := \{(a, v) : a \in V(G_{1}), v \in V(G_{2})\}$, in which distinct vertices $(a, v)$ and $(b, u)$ are adjacent if and only if $ab \in E(G_{1})$ and $v = u$, or $a = b$ and $uv \in E(G_{2})$, or $ab \in E(G_{1})$ and $uv \in E(G_{2})$.

\begin{lem}
\label{ProductClique}
For every graph $G$ and integer $n\geq 1$,
\[\itw(G\boxtimes K_n) = \itw(G).\]
\end{lem}

\begin{proof}
If $G$ is complete, then $G\boxtimes K_n$ is complete, so both sides equal $0$. Now assume that $G$ is not complete. Consider a recursive system of tree-decompositions of $G$ that witnesses $\itw(G)$. Replace every instance of each vertex $v$ of $G$ by the set of vertices $\{v\}\times V(K_n)$ of $G\boxtimes K_n$. Since $K_m\boxtimes K_n\cong K_{mn}$ for every integer $m\geq 1$, each unrefined bag (which is a clique) becomes a clique. Thus we obtain a recursive system of tree-decompositions of $G\boxtimes K_n$ with the same depth, in which each unrefined bag is a clique. Hence
$\itw(G\boxtimes K_n) \leq \itw(G)$. Conversely, since $G$ is an induced subgraph of $G\boxtimes K_n$, \cref{TWS-PWS-Hereditary} implies that
$\itw(G)\leq\itw(G\boxtimes K_n)$.
\end{proof}

\cref{ProductClique} generalises as follows.

\begin{lem}
\label{ce-StrongProduct}
For all graphs $G$ and $H$,
\[\itw(G\boxtimes H) \leq \itw(G) + \itw(H).\]
\end{lem}

\begin{proof}
If $G$ is complete, then $G\boxtimes H\cong H\boxtimes K_p$ where $p:=|V(G)|$, so $\itw(G\boxtimes H)=\itw(H)=\itw(G)+\itw(H)$ by \cref{ProductClique}. Now assume that $G$ is not complete. For each vertex $v\in V(G)$, let $H_v$ be the copy of $H$ in $G\boxtimes H$ that corresponds to $v$ (that is, $H_v:=(G\boxtimes H)[\{v\}\times V(H)]$). Consider a recursive system of tree-decompositions of $G$ with depth $\itw(G)$ in which each unrefined bag is a clique. Replace every instance of each vertex $v\in V(G)$ by $V(H_v)$. This defines a recursive system of tree-decompositions of $G\boxtimes H$ with depth $\itw(G)$, except that each unrefined bag now induces a graph of the form $G_0\boxtimes H\cong H\boxtimes K_p$, where $G_0$ is a complete subgraph of $G$ and $p:=|V(G_0)|$. By \cref{ProductClique}, $\itw(H\boxtimes K_p)=\itw(H)$. So each such unrefined bag can be refined further by a recursive system of depth at most $\itw(H)$ in which each unrefined bag is a clique. Hence $\itw(G\boxtimes H)\leq \itw(G) + \itw(H)$.
\end{proof}

%

For integers $m,n\geq 1$, the cartesian product $K_m\square K_n$ is called the \defn{rook graph} (also called a Hamming graph). Its vertices are the cells of an $m\times n$ chessboard, and two cells are adjacent if and only if they are distinct and lie in the same row or in the same column (that is, a rook can move from one to the other). We now bound $\itw$ and $\ipw$ of rook graphs, starting with upper bounds.

\begin{lem}
\label{CartesianCliqueCliqueRecursion}
For all integers $n,m\geq 1$, the rook graphs $K_n\square K_{2m}$ and $K_n\square K_m$ satisfy
\[\ipw(K_n\square K_{2m}) \leq
2 + \ipw(K_n\square K_m).\]
\end{lem}

\begin{proof}
Let $V(K_n)=[n]$. Partition $V(K_{2m})$ into two sets $A$ and $B$, each of size $m$. Let $G:=K_n\square K_{2m}$. Consider the path-decomposition $(X_1,\dots,X_n)$ of $G$, where $X_i:= (\{i,i+1,\dots,n\}\times A) \cup(\{1,2,\dots,i\}\times B)$. For each $i\in[n]$, the graph $G[X_i]$ has the path-decomposition $(\{i,i+1,\dots,n\}\times A, \{i\}\times (A\cup B),\{1,2,\dots,i\}\times B)$. In this path-decomposition, the first and last bags each induce a subgraph that is isomorphic to an induced subgraph of $K_n\square K_m$, and the middle bag induces a complete graph. By \cref{TWS-PWS-Hereditary}, $\ipw(G[X_i])\leq 1+\ipw(K_n\square K_m)$ for each $i\in[n]$. Thus $\ipw(G)\leq 2+\ipw(K_n\square K_m)$.
\end{proof}

\begin{cor}
\label{CartesianCliqueClique}
For all integers $n,m\geq 1$, the rook graph $K_n\square K_m$ satisfies
\[
\itw(K_n\square K_{m}) \leq
\ipw(K_n\square K_{m}) \leq
2\ceil{\log_2 \min\{m,n\}}.\]
\end{cor}

\begin{proof}
Since $K_n\square K_m\cong K_m\square K_n$, we may assume that $m\leq n$. Let $k:=\ceil{\log_2 m}$. We first show that $\ipw(K_n\square K_{2^j})\leq 2j$ for every integer $j\geq 0$, by induction on $j$. If $j=0$, then $K_n\square K_1\cong K_n$ is complete, so $\ipw(K_n\square K_1)=0$. If $j\geq 1$, then \cref{CartesianCliqueCliqueRecursion} and induction give $\ipw(K_n\square K_{2^j})\leq 2+\ipw(K_n\square K_{2^{j-1}})\leq 2j$. Since $m\leq 2^k$, the rook graph $K_n\square K_m$ is an induced subgraph of $K_n\square K_{2^k}$. By \cref{ITWS-ITW-IPWS-IPW,TWS-PWS-Hereditary}, $\itw(K_n\square K_m)\leq\ipw(K_n\square K_m)\leq\ipw(K_n\square K_{2^k})\leq 2k$.
\end{proof}

%

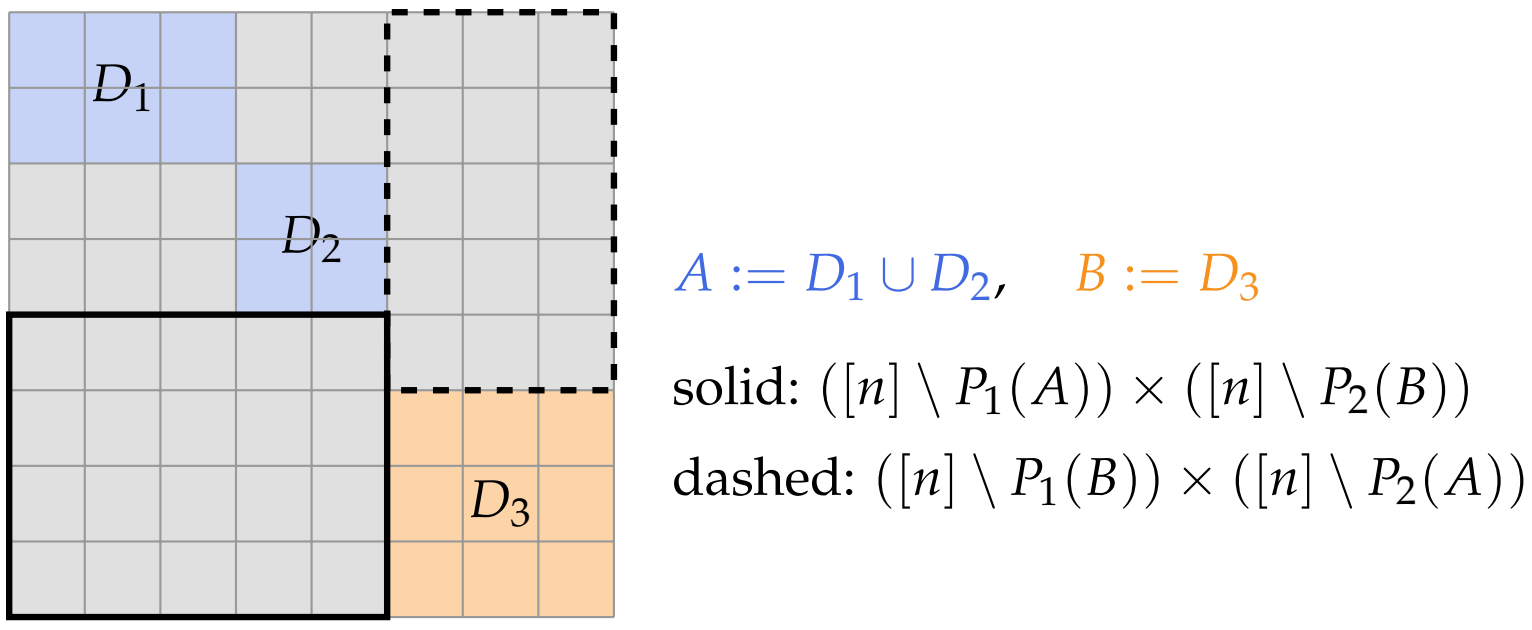
\begin{figure}[ht]
\centering
\begin{tikzpicture}[x=5mm,y=5mm,every node/.style={font=\small}]
\fill[black!12] (0,0) rectangle (8,8);
\fill[RoyalBlue!30] (0,6) rectangle (3,8); \node at (1.5,7) {$D_1$};
\fill[RoyalBlue!30] (3,4) rectangle (5,6); \node at (4,5) {$D_2$};
\fill[BurntOrange!35] (5,0) rectangle (8,3); \node at (6.5,1.5) {$D_3$};
\draw[step=5mm,black!40] (0,0) grid (8,8);
\draw[very thick] (0,0) rectangle (5,4);
\draw[very thick,dashed] (5,3) rectangle (8,8);
\node[anchor=west,align=left] at (8.5,4.5) {\textcolor{RoyalBlue}{$A:=D_1\cup D_2$}, \quad \textcolor{BurntOrange}{$B:=D_3$}};
\node[anchor=west,align=left] at (8.5,3) {solid: $([n]\setminus P_1(A))\times([n]\setminus P_2(B))$};
\node[anchor=west,align=left] at (8.5,1.8) {dashed: $([n]\setminus P_1(B))\times([n]\setminus P_2(A))$};
\end{tikzpicture}
\caption{The proof of \cref{RookGraph}. The bag $W_v$ (grey) contains every vertex of $K_n\square K_n$ outside the blocks $P_1(D_i)\times P_2(D_i)$ of the components $D_i$ of $G-W_v$, which are split into the parts $A$ (blue) and $B$ (orange). Both outlined rectangles lie in $W_v$, and one of them contains $R\times C$ with $|R|,|C|\geq\ceil{n/4}$.}
\label{fig:rookproof}
\end{figure}



We now prove a lower bound on $\itw$ of rook graphs that matches \cref{CartesianCliqueClique} up to a constant factor. The proof uses brambles, which we now define. Two subgraphs $A$ and $B$ of a graph $G$ \defn{touch} if $V(A)\cap V(B)\neq\emptyset$ or there is an edge of $G$ with one endpoint in $A$ and the other endpoint in $B$. A \defn{bramble} in a graph $G$ is a set of pairwise touching connected subgraphs of $G$. A set $S\subseteq V(G)$ \defn{hits} a bramble $\beta$ if $S\cap V(X)\neq\emptyset$ for each $X\in \beta$. The \defn{order} of a bramble $\beta$ in a graph $G$ is the minimum size of a set of vertices that hits $\beta$. The \defn{bramble number $\bn(G)$} is the maximum order of a bramble in $G$. By the Helly property of subtrees of a tree, for every tree-decomposition $\TT$ of $G$ and for every bramble $\beta$ in $G$, some bag of $\TT$ hits $\beta$. Hence $\bn(G)\leq \tw(G)+1$. The Treewidth Duality Theorem of \citet{ST93} states that $\bn(G)=\tw(G)+1$ for every graph $G$. We only need the fact that some bag of every tree-decomposition hits every bramble.

\begin{lem}
\label{RookGraph}
Every tree-decomposition of the rook graph $K_{n}\square K_{n}$ has a bag that contains $R\times C$ for some sets $R,C\subseteq[n]$ with $|R|,|C|\geq\ceil{n/4}$. In particular, this bag induces a subgraph that contains the rook graph $K_{\ceil{n/4}}\square K_{\ceil{n/4}}$ as an induced subgraph.
\end{lem}

\begin{proof}
Let $G:=K_n\square K_n$ with $V(G)=[n]^2$.
For a subgraph $H$ of $G$ and for $p\in\{1,2\}$, let $P_p(H)$ be the set of $p$-th coordinates of the vertices of $H$ (that is, the vertex-set of the projection of $H$ to the $p$-th coordinate), and let $\lVert{H}\rVert:=|P_1(H)|+|P_2(H)|$. Two vertices of $G$ that agree in one coordinate are equal or adjacent. Hence, if two subgraphs $H$ and $J$ of $G$ do not touch, then $P_p(H) \cap P_p(J)=\emptyset$ for each $p\in\{1,2\}$.

Let $\beta$ be the set of all connected subgraphs $H$ of $G$ with $\lVert{H}\rVert>n$. The key observation is that $\beta$ is a bramble in $G$. Suppose, for the sake of contradiction, that there are two connected subgraphs $H$ and $J$ of $G$ that do not touch, with $\lVert{H}\rVert>n$ and $\lVert{J}\rVert>n$. Then $P_p(H) \cap P_p(J)=\emptyset$ for each $p\in\{1,2\}$, and so $\lVert{H}\rVert+\lVert{J}\rVert\leq n+n= 2n$. Thus $\lVert{H}\rVert\leq n$ or $\lVert{J}\rVert\leq n$, which contradicts the definition of $\beta$.

Now consider any tree-decomposition $(W_x:x\in V(T))$ of $G$. See \cref{fig:rookproof}. Some bag $W_v$ hits $\beta$. So every component $D$ of $G-W_v$ satisfies $\lVert{D}\rVert\leq n$, since $D$ is connected and disjoint from $W_v$. If $W_v=V(G)$, then the claim holds with $R=C=[n]$. Otherwise, let $D_1,\dots,D_k$ be the components of $G-W_v$, where $k\geq 1$. Since distinct components do not touch, for each $p\in\{1,2\}$ the sets $P_p(D_1),\dots,P_p(D_k)$ are pairwise disjoint subsets of $[n]$. Consequently, $\sum_{i=1}^k \lVert{D_i}\rVert\leq 2n$, and $\lVert{D_{i_1}\cup\dots\cup D_{i_r}}\rVert=\sum_{a=1}^r\lVert{D_{i_a}}\rVert$ for all distinct $i_1,\dots,i_r\in[k]$.

Let $q\in [k]$ be maximum such that $\sum_{i=1}^{q}\lVert{D_i}\rVert\leq \frac{3}{2}n$. This is well-defined since $\lVert{D_1}\rVert\leq n \leq \frac{3}{2}n$. Define $A:=D_1\cup\cdots\cup D_{q}$ and $B:=D_{q+1}\cup \cdots \cup D_k$ (where $B$ may be empty). Then $\lVert{A}\rVert=\sum_{i=1}^{q}\lVert{D_i}\rVert\leq \frac{3}{2}n$ by the choice of $q$. By the maximality of $q$, either $q=k$ (in which case $\lVert{B}\rVert=0\leq \frac{3}{2}n$), or $q\leq k-1$ and $\sum_{i=1}^{q+1}\lVert{D_i}\rVert>\frac{3}{2}n$. In the latter case, since $\lVert{D_{q+1}}\rVert\leq n$,
\[\lVert{B}\rVert=\sum_{i=1}^{k}\lVert{D_i}\rVert-\sum_{i=1}^{q}\lVert{D_i}\rVert
\leq 2n+\lVert{D_{q+1}}\rVert-\sum_{i=1}^{q+1}\lVert{D_i}\rVert<2n+n-\frac{3}{2}n=\frac{3}{2}n.\]
Hence $\lVert{A}\rVert, \lVert{B}\rVert\leq \frac{3}{2}n$ in both cases.

Every vertex $(a,b)\in V(G)\setminus W_v$ lies in $A$ or in $B$. If $(a,b)$ lies in $A$, then $a\in P_1(A)$ and $b\in P_2(A)$. If $(a,b)$ lies in $B$, then $a\in P_1(B)$ and $b\in P_2(B)$. This implies the following inclusions:
\[
W_v\supseteq ([n]\setminus P_1(A))\times ([n]\setminus P_2(B))
\quad \text{  and } \quad
W_v\supseteq ([n]\setminus P_1(B))\times ([n]\setminus P_2(A)).
\]
It follows that $W_v$ contains $R\times C$ for some $R,C\subseteq[n]$ with $|R|,|C|\geq\ceil{n/4}$, unless both ($|P_1(A)|>\frac{3}{4}n$ or $|P_2(B)|>\frac{3}{4}n$) and ($|P_1(B)|>\frac{3}{4}n$ or $|P_2(A)|>\frac{3}{4}n$).
Since $P_1(A)\cap P_1(B)=\emptyset$ and $P_2(A)\cap P_2(B)=\emptyset$, at most one of $P_1(A)$ and $P_1(B)$ has more than $\frac34 n$ elements, and likewise for $P_2(A)$ and $P_2(B)$. Hence, in the exceptional case, $|P_1(A)|, |P_2(A)|>\frac{3}{4}n$ or $|P_1(B)|, |P_2(B)|>\frac{3}{4}n$. Each of these cases contradicts $\lVert{A}\rVert, \lVert{B}\rVert\leq\frac{3}{2}n$. This concludes the proof.
\end{proof}

\begin{figure}[ht]
\centering
\begin{tikzpicture}[x=6mm,y=6mm,every node/.style={font=\scriptsize}]
\foreach \pan/\nm in {0/Z,1/L_1,2/L_2,3/L_3}{
  \begin{scope}[xshift=\pan*3.6cm]
  \foreach \i in {1,2,3}{\foreach \j in {1,2,3}{
    \pgfmathtruncatemacro{\inbag}{ (\pan==0 && \i!=\j) || (\pan>0 && (\i==\pan || \j==\pan)) ? 1 : 0 }
    \ifnum\inbag=1 \fill[black!25] (\j-1,3-\i) rectangle (\j,4-\i); \fi
  }}
  \draw[step=6mm] (0,0) grid (3,3);
  \node at (1.5,-0.5) {$\nm$};
  \end{scope}}
\foreach \i in {1,2,3} \node at (-0.4,3.5-\i) {$S_{\i}$};
\end{tikzpicture}
\caption{A tree-decomposition of $K_n\square K_n$ indexed by $K_{1,3}$, with rows and columns split into $S_1,S_2,S_3$. Each bag consists of shaded blocks and contains no $K_s\square K_s$ with $s>\ceil{n/3}$.}
\label{fig:rook}
\end{figure}
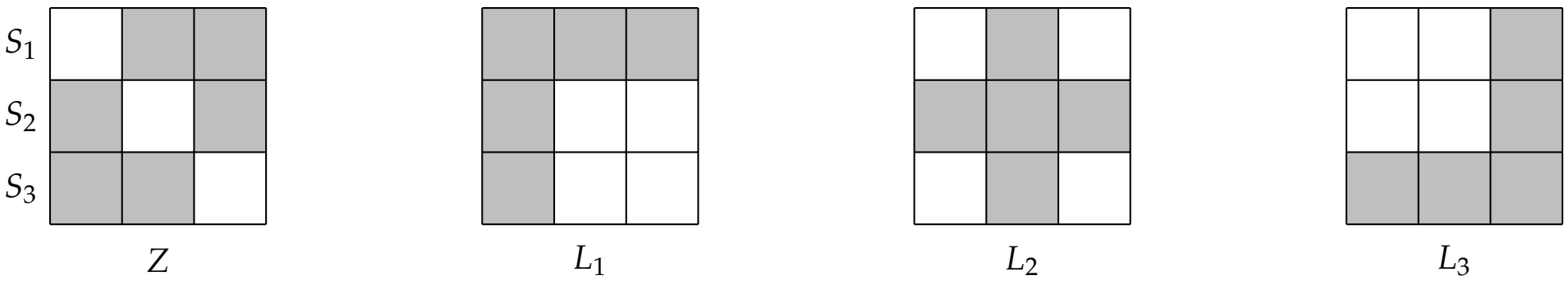

For large $n$, the constant $\frac14$ in \cref{RookGraph} cannot be replaced by any constant greater than $\frac13$. To see this, partition $[n]$ into intervals $S_1,S_2,S_3$, each of size $\floor{n/3}$ or $\ceil{n/3}$. Consider the tree-decomposition of the rook graph $K_n\square K_n$ indexed by the star $K_{1,3}$, with central bag $Z:=[n]^2\setminus\bigcup_{i\in[3]}(S_i\times S_i)$ and leaf bags $L_i:=(S_i\times[n])\cup([n]\times S_i)$ for $i\in[3]$. \Cref{fig:rook} illustrates this tree-decomposition. We now verify that this is a tree-decomposition. Consider a vertex $(a,b)$ with $a\in S_i$ and $b\in S_j$. If $i\neq j$, then $(a,b)$ lies in $Z$, $L_i$ and $L_j$, and the corresponding nodes induce a subtree of $K_{1,3}$. If $i=j$, then $(a,b)$ lies only in $L_i$. Each edge $(a,b)(a,b')$ with $a\in S_i$ lies in $L_i$, and each edge $(a,b)(a',b)$ with $b\in S_j$ lies in $L_j$. Now suppose that some bag contains $R\times C$, where $R,C\subseteq[n]$. If $R\times C\subseteq Z$, then $R\cap S_i=\emptyset$ or $C\cap S_i=\emptyset$ for each $i\in[3]$. Thus one of $R$ and $C$ is disjoint from at least two of $S_1,S_2,S_3$, and therefore has size at most $\ceil{n/3}$. If $R\times C\subseteq L_i$ for some $i\in[3]$, then $R\subseteq S_i$ or $C\subseteq S_i$, so $|R|\leq\ceil{n/3}$ or $|C|\leq\ceil{n/3}$. Hence no bag contains $R\times C$ with $|R|,|C|>\ceil{n/3}$. We do not know whether $\frac13$ is the optimal constant in \cref{RookGraph}.

Iterating \cref{RookGraph} gives the following lower bound, which is within a factor $4$ of the upper bound in \cref{CartesianCliqueClique} (asymptotically, as $\min\{m,n\}\to\infty$).

\begin{cor}
\label{RookGraphLowerBound}
For all integers $m,n\geq 1$, the rook graph $K_m\square K_n$ satisfies $\itw(K_m\square K_n) \geq \log_4 \min\{m,n\}=\frac{1}{2}\log_2 \min\{m,n\}$.
\end{cor}

\begin{proof}
Let $s:=\min\{m,n\}$. Since the rook graph $K_s\square K_s$ is an induced subgraph of $K_m\square K_n$, by \cref{TWS-PWS-Hereditary} it suffices to show that $\itw(K_s\square K_s)\geq\log_4 s$. We do so by induction on $s$. If $s=1$, then both sides equal $0$. Now assume that $s\geq 2$. Then $K_s\square K_s$ is not complete. So by definition there is a tree-decomposition of $K_s\square K_s$ in which every bag $B$ satisfies $\itw((K_s\square K_s)[B])\leq\itw(K_s\square K_s)-1$. By \cref{RookGraph}, some bag $B$ of this tree-decomposition contains $R\times C$ with $|R|,|C|\geq\ceil{s/4}$, so $K_{\ceil{s/4}}\square K_{\ceil{s/4}}$ is an induced subgraph of $(K_s\square K_s)[B]$. Since $\ceil{s/4}<s$, by \cref{TWS-PWS-Hereditary} and by induction,
\[\itw(K_s\square K_s)\geq 1+\itw(K_{\ceil{s/4}}\square K_{\ceil{s/4}})\geq 1+\log_4\ceil{s/4}\geq 1+\log_4(s/4)=\log_4 s. \qedhere\]
\end{proof}

%

The bound on rook graphs in \cref{CartesianCliqueClique} implies the following bound for general cartesian products.

\begin{lem}
\label{CartesianProduct}
For all graphs $G$ and $H$, each with at least one vertex,
\[\itw(G\square H) \leq \itw(G) + \itw(H) + 2\ceil{\log_2 \min\{\omega(G),\omega(H)\}}\]
and
\[\ipw(G\square H) \leq \ipw(G) + \ipw(H) + 2\ceil{\log_2 \min\{\omega(G),\omega(H)\}}.\]
\end{lem}

\begin{proof}
We prove the bound for $\itw$. For $X\subseteq V(G)$, note that $(G\square H)[X\times V(H)]=G[X]\square H$.

\begin{claim}
For all graphs $G$ and $H$, we have $\itw(G\square H)\leq\itw(G)+\max_K\itw(K\square H)$, where the maximum is over all complete subgraphs $K$ of $G$.
\end{claim}

\begin{proof}
We proceed by induction on $|V(G)|$. If $G$ is complete, then the claim holds with $K=G$. Now assume that $G$ is not complete. Then by definition $G$ has a tree-decomposition $(B_x:x\in V(T))$ with $\itw(G[B_x])\leq\itw(G)-1$ for each $x\in V(T)$. We now show that $(B_x\times V(H):x\in V(T))$ is a tree-decomposition of $G\square H$. Each edge $(v,h)(v',h)$ with $vv'\in E(G)$ lies in every bag $B_x\times V(H)$ for which $v,v'\in B_x$. Each edge of $G\square H$ with both endpoints in $\{v\}\times V(H)$ lies in every bag $B_x\times V(H)$ for which $v\in B_x$. Finally, for each vertex $(v,h)$, the set of nodes $x$ with $(v,h)\in B_x\times V(H)$ equals $\{x\in V(T):v\in B_x\}$, which induces a subtree of $T$. Each bag $B_x\times V(H)$ induces $G[B_x]\square H$, and $|B_x|<|V(G)|$ since $\itw(G[B_x])<\itw(G)$. Each complete subgraph of $G[B_x]$ is a complete subgraph of $G$. So by the definition of $\itw$ and by induction (the inequality is trivial if $G\square H$ is complete),
\begin{align*}
\itw(G\square H)&\leq 1+\max_{x\in V(T)}\itw(G[B_x]\square H)\\
&\leq 1+\max_{x\in V(T)}\bigl(\itw(G[B_x])+\max_K\itw(K\square H)\bigr)\\
&\leq 1+\bigl(\itw(G)-1\bigr)+\max_K\itw(K\square H)\\
&=\itw(G)+\max_K\itw(K\square H). \qedhere
\end{align*}
\end{proof}

Let $K\cong K_p$ be a complete subgraph of $G$, so $p\leq\omega(G)$. Since $K\square H\cong H\square K$, applying the claim with the roles of the two factors exchanged gives
\[\itw(K\square H)\leq\itw(H)+\max_{K'}\itw(K'\square K),\]
where the maximum is over all complete subgraphs $K'\cong K_q$ of $H$, so $q\leq\omega(H)$. By \cref{CartesianCliqueClique}, each such rook graph $K'\square K\cong K_q\square K_p$ satisfies
\[\itw(K_q\square K_p)\leq 2\ceil{\log_2\min\{p,q\}}\leq 2\ceil{\log_2\min\{\omega(G),\omega(H)\}}.\]
Combining these two inequalities with the claim gives the bound for $\itw$.

The proof of the bound for $\ipw$ is the same, using path-decompositions throughout (a path-decomposition $(B_1,\dots,B_n)$ of $G$ lifts to the path-decomposition $(B_1\times V(H),\dots,B_n\times V(H))$ of $G\square H$) and using the bound for $\ipw$ in \cref{CartesianCliqueClique}.
\end{proof}

\section{Tied and Separated Parameters}

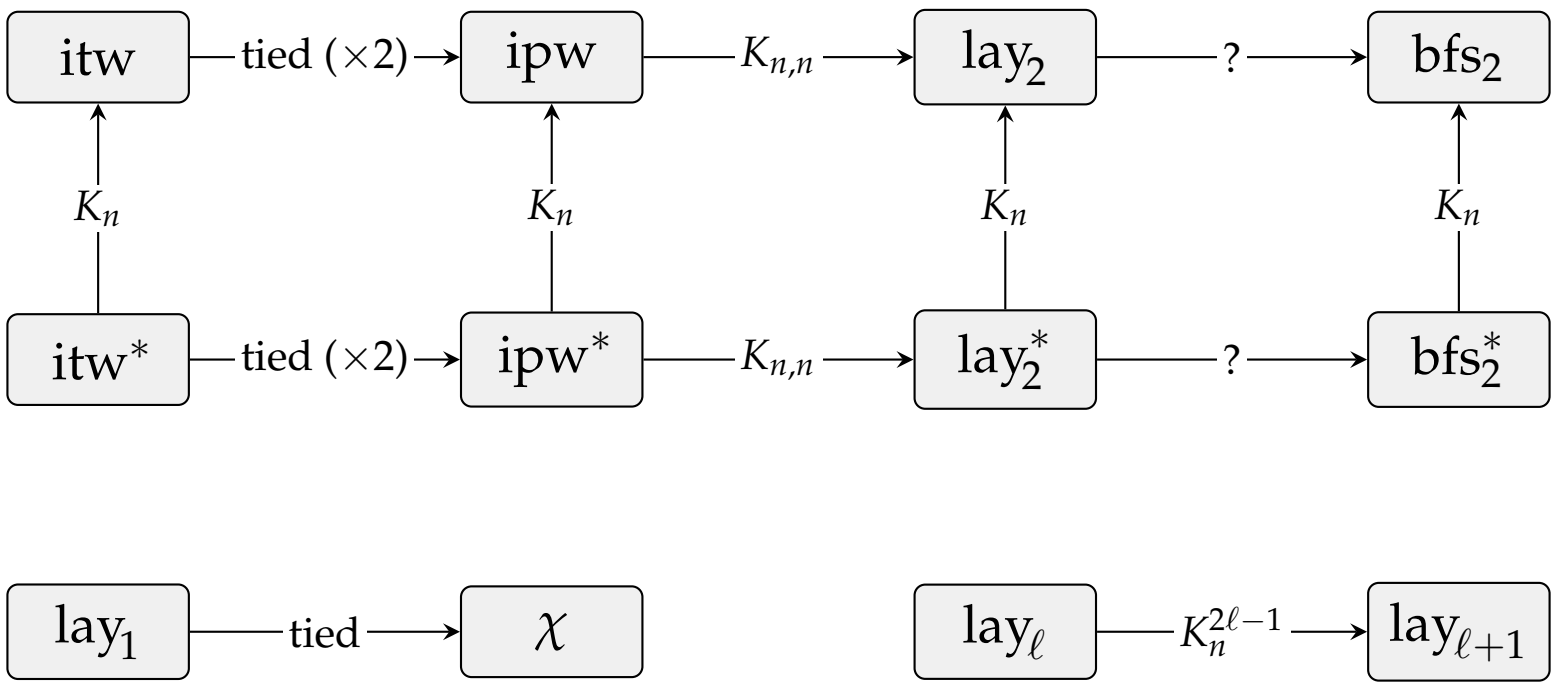
\begin{figure}[ht]
\centering
\begin{tikzpicture}[every node/.style={font=\small},>=stealth,
  p/.style={draw,rounded corners=2pt,minimum width=12mm,minimum height=6mm,fill=black!6},
  lab/.style={font=\scriptsize,fill=white,inner sep=1pt}]
\node[p] (a) at (0,0) {$\itw$};
\node[p] (b) at (3,0) {$\ipw$};
\node[p] (c) at (6,0) {$\lay{2}$};
\node[p] (d) at (9,0) {$\bfs{2}$};
\node[p] (A) at (0,2) {$\ITW$};
\node[p] (B) at (3,2) {$\IPW$};
\node[p] (C) at (6,2) {$\LAY{2}$};
\node[p] (D) at (9,2) {$\BFS{2}$};
\draw[->] (a) -- node[lab]{tied ($\times2$)} (b);
\draw[->] (b) -- node[lab]{$K_{n,n}$} (c);
\draw[->] (c) -- node[lab]{?} (d);
\draw[->] (A) -- node[lab]{tied ($\times2$)} (B);
\draw[->] (B) -- node[lab]{$K_{n,n}$} (C);
\draw[->] (C) -- node[lab]{?} (D);
\foreach \x/\X in {a/A,b/B,c/C,d/D} \draw[->] (\x) -- node[lab]{$K_n$} (\X);
\node[p] (L1) at (0,-1.8) {$\LAY{1}$};
\node[p] (chi) at (3,-1.8) {$\chi$};
\draw[->] (L1) -- node[lab]{tied} (chi);
\node[p] (Ll) at (6,-1.8) {$\LAY{\ell}$};
\node[p] (Ll1) at (9,-1.8) {$\LAY{\ell+1}$};
\draw[->] (Ll) -- node[lab]{$K_n^{2\ell-1}$} (Ll1);
\end{tikzpicture}
\caption{Relationships between the parameters. An arrow $f\to g$ means that $f\leq g+1$. Its label is a family on which $f$ is bounded and $g$ is unbounded, or `tied' (`$\times2$' if moreover $g\leq 2f$), or `?' if this is open.}
\label{fig:tied}
\end{figure}

This section determines, as far as we can, which pairs of our parameters are tied and which are separated, using the bounds proved in the previous sections. \Cref{fig:tied} summarises the results. Each arrow $f\to g$ means that $f(G)\leq g(G)+1$ for every graph $G$. In fact, $f(G)\leq g(G)$ for every graph $G$, except for the arrows $\ipw\to\lay{2}$ and $\IPW\to\LAY{2}$, by \cref{tws-pws-lay-bfs}. Each arrow $f\to g$ is labelled with a graph family on which $f$ is bounded and $g$ is unbounded (showing that $f$ and $g$ are separated), or with `tied' if $g$ is also bounded by a function of $f$, or with `?' if it is open whether $f$ and $g$ are tied. Each parameter in the row $\itw,\ipw,\lay{2},\bfs{2}$ is at most the corresponding parameter in the row $\ITW,\IPW,\LAY{2},\BFS{2}$, and each parameter in the latter row is at most the corresponding parameter in the former row plus $\omega$ (\cref{ITWS-ITW-IPWS-IPW,lay-LAY}). Moreover, each parameter in the latter row is at least $\omega$, since $\IPW(G)\geq\ITW(G)\geq\ITW(K_{\omega(G)})=\omega(G)$ and $\BFS{2}(G)\geq\LAY{2}(G)\geq\LAY{2}(K_{\omega(G)})=\omega(G)$ (\cref{ITWS-ITW-IPWS-IPW,TWH-PWH-Monotone,LAY-monotone,lay-LAY}). Therefore, to separate a parameter in the former row from the corresponding parameter in the latter row, it suffices to find a family on which the former parameter is bounded and the clique number is unbounded, such as the family of complete graphs. The interesting questions are thus between parameters in the same row. The arrows in \cref{fig:tied} follow from \cref{ITWS-ITW-IPWS-IPW,tws-pws-lay-bfs,lay-LAY,PW-TW,LAY-123,LAY-chi,chi-LAY}, together with the following separations. First, $\ipw(K_{n,n})=2$ for $n\geq 2$ by \cref{CompleteMultipartite}, whereas $\lay{2}(K_{2^k,2^k})\geq k$ by \cref{ce-lay2-Knn} below. Second, the subdivisions $K_n^s$ (where each edge of $K_n$ is subdivided $s$ times) separate $\LAY{\ell}$ and $\LAY{\ell+1}$ (\cref{SubdivBounded,ApplyRamsey}).

We first compare $\itw(G)$ and $\ipw(G)$. Some graphs have pathwidth much larger than their treewidth. For example, complete binary trees of height $h$ have treewidth $1$ and pathwidth $\Theta(h)$. On the other hand, the next lemma shows that $\ipw(G)$ is always at most $2\itw(G)$, and similarly $\IPW(G)$ is always at most $2\ITW(G)$.

\begin{lem}
\label{PW-TW}
   For every graph $G$,
   \[\ipw(G) \leq 2\itw(G) \text{ and } \IPW(G) \leq 2\ITW(G).\]
\end{lem}

\begin{proof}
   We prove the first inequality by induction on $\itw(G)$. If $G$ is a complete graph, then $\itw(G)=\ipw(G)=0$, as desired. Now assume that $G$ is not complete and $\itw(G)=k\geq 1$, and that the claim holds for every graph $H$ with $\itw(H)\leq k-1$. By definition, there is a tree-decomposition $(B_x:x\in V(T))$ of $G$ such that $\itw(G[B_x])\leq k-1$ for each $x\in V(T)$. Root $T$ at any node $r$. Let $z_1,\dots,z_n$ be the nodes of $T$ with no children, in the order given by a depth-first search ordering of $T$. For each $i\in[n]$, let $P_i$ be the $z_ir$-path in $T$, and let $C_i:=\bigcup\{B_x:x\in V(P_i)\}$. Then $(C_1,\dots,C_n)$ is a path-decomposition of $G$. For each $i\in [n]$, the sequence $(B_x:x\in V(P_i))$ is a path-decomposition of $G[C_i]$ in which $\itw(G[B_x])\leq k-1$ for each bag $B_x$. By induction, $\ipw(G[B_x])\leq 2(k-1)$ for each such bag $B_x$. Thus $\ipw(G[C_i])\leq 2k-1$ for each $i\in[n]$, and therefore $\ipw(G)\leq 2k$. The proof of the second inequality is analogous, with one extra case. If $G[C_i]$ is complete, then some bag $B_x$ with $x\in V(P_i)$ contains $C_i$, so $\IPW(G[C_i])=|C_i|\leq\ITW(G[B_x])\leq k-1$ by \cref{TWH-PWH-Monotone}.
\end{proof}

The next result shows that the factor $2$ in the first inequality of \cref{PW-TW} is best possible.

\begin{prop}
\label{PW-TW-Tight}
For every integer $k\geq 1$, there is a graph $J_k$ with $\itw(J_k)=k$ and $\ipw(J_k)=2k$.
\end{prop}

\begin{proof}
Let $S$ be the $1$-subdivision of $K_{1,3}$, with centre $c$, neighbours $a_1,a_2,a_3$ of $c$, and leaves $b_1,b_2,b_3$, where $b_i$ is adjacent to $a_i$ for each $i\in[3]$. Since $S$ is a tree, $S$ is chordal. Since $S$ is also not complete, $\itw(S)=1$. In the path-decomposition $(\{c,a_1,b_1\},\allowbreak\{c,a_2,b_2\},\allowbreak\{c,a_3,b_3\})$ of $S$, each bag induces a path, which is an interval graph. So $\ipw(S)\leq 2$. Suppose, for the sake of contradiction, that $\ipw(S)\leq 1$. Then $S$ has a path-decomposition $(B_1,\dots,B_m)$ in which each bag is a clique of $S$. For each vertex $v$ of $S$, let $I_v:=\{i:v\in B_i\}$, which is an interval. Since $b_1,b_2,b_3$ are pairwise non-adjacent, no bag contains two of them, so $I_{b_1},I_{b_2},I_{b_3}$ are pairwise disjoint. By relabelling, we may assume that $I_{b_1}$ is to the left of $I_{b_2}$, which is to the left of $I_{b_3}$. Since the path $P:=b_1a_1ca_3b_3$ is connected, $\bigcup_{v\in V(P)}I_v$ is an interval. This interval intersects $I_{b_1}$ and $I_{b_3}$, and thus contains some $i\in I_{b_2}$. So $B_i$ contains $b_2$ and a vertex of $P$. But $b_2$ is adjacent to no vertex of $P$, which contradicts the assumption that $B_i$ is a clique. Hence $\ipw(S)=2$.

Let $J_k:=S+S+\dots+S$ be the join of $k$ copies of $S$. By \cref{Join}, $\itw(J_k)=k\,\itw(S)=k$ and $\ipw(J_k)=k\,\ipw(S)=2k$.
\end{proof}

The next lemma separates $\IPW$ and $\lay{2}$, since $\IPW(K_{n,n})=4$ for $n\geq 2$ by \cref{TWH-CompleteMultipartite}. It also separates $\ipw$ and $\lay{2}$, since $\ipw(K_{n,n})=2$ for $n\geq 2$ by \cref{CompleteMultipartite}.

\begin{lem}
\label{ce-lay2-Knn}
For every integer $k\geq 0$,
\[\lay{2}(K_{2^k,2^k})\geq k.\]
\end{lem}

\begin{proof}
    We proceed by induction on $k$.
    If $k=0$, then $\lay{2}(K_{1,1})=\lay{2}(K_2)=0$.
    Now assume that $k\geq 1$. Let $G:=K_{2^k,2^k}$.
    Then $G$ is connected and not complete. So, by the definition of $\lay{2}$, there are two cases.

    First suppose that $\lay{2}(G) = 1+\lay{2}(G-r)$ for some vertex $r$.
    Then $K_{2^{k-1},2^{k-1}}$ is an induced subgraph of $G-r$. Since $\lay{2}$ is hereditary (\cref{lay-hereditary}), by induction, $\lay{2}(G-r)\geq \lay{2}(K_{2^{k-1},2^{k-1}}) \geq k-1$.
    Thus $\lay{2}(G)\geq k$, as desired.

    Now assume that, for some layering $(V_0,V_1,\dots)$ of $G$,
    \[\lay{2}(G)=1+\max_{i\geq 0}\lay{2}(G[V_i\cup V_{i+1}]).\]
    Let $\{A,B\}$ be the bipartition of $G$. We consider three cases.

    Case 1. $A\subseteq  V_i$ for some $i$. Since each vertex of $B$ is adjacent to a vertex of $A$, we have $B\subseteq V_{i-1}\cup V_i\cup V_{i+1}$. Thus $K_{2^{k-1},2^{k-1}}$ is an induced subgraph of $G[V_{i-1}\cup V_{i}]$ or of $G[V_{i}\cup V_{i+1}]$.
    By \cref{lay-hereditary} and by induction,
    $\lay{2}(G)\geq 1 + \lay{2}(K_{2^{k-1},2^{k-1}}) \geq k$, as desired.

    Case 2. $A\cap V_i\neq\emptyset$ and $A\cap V_j\neq\emptyset$ for some $i,j$ with $j\geq i+2$.
    Since each vertex of $B$ is adjacent to a vertex in $V_i$ and a vertex in $V_j$, we have $j=i+2$ and $B\subseteq V_{i+1}$. Since each vertex of $A$ is adjacent to a vertex of $B$, we have $A\subseteq V_i\cup V_{i+1}\cup V_{i+2}$.
    Therefore $K_{2^{k-1},2^{k-1}}$ is an induced subgraph of $G[V_i\cup V_{i+1}]$ or of $G[V_{i+1}\cup V_{i+2}]$.
    By \cref{lay-hereditary} and by induction,
    $\lay{2}(G)\geq 1 + \lay{2}(K_{2^{k-1},2^{k-1}}) \geq k$, as desired.

    Case 3. Neither Case 1 nor Case 2 applies. Then $A\subseteq V_i\cup V_{i+1}$ for some $i$, where $A\cap V_i\neq\emptyset$ and $A\cap V_{i+1}\neq\emptyset$. Since each vertex of $B$ is adjacent to a vertex in $V_i$ and a vertex in $V_{i+1}$, we have $B\subseteq V_i\cup V_{i+1}$. Thus $V(G)=V_i\cup V_{i+1}$, which contradicts the fact that $\lay{2}(G)\geq 1+\lay{2}(G[V_i\cup V_{i+1}])$.
\end{proof}


To separate our layering-based parameters, we use subdivisions of complete graphs. For integers $n\geq 1$ and $s\geq 0$, let \defn{$K_n^s$} be the graph obtained from $K_n$ by subdividing each edge exactly $s$ times. The vertices of $K_n^s$ that are vertices of $K_n$ are called \defn{original} vertices, and the other vertices are called \defn{subdivision} vertices. The following results show that, for fixed $\ell$ and $s$, $\LAY{\ell}(K_n^s)$ is bounded (as $n\to\infty$) if and only if $s\geq 2\ell-1$. For example, $\LAY{2}(K_n^3)$ is bounded but $\LAY{2}(K_n^2)$ is unbounded. These results separate $\LAY{\ell}$ and $\LAY{\ell+1}$, since they imply that if
$s\in\{2\ell-1,2\ell\}$, then
 $\LAY{\ell}(K_n^{s})$ is bounded
 but
 $\LAY{\ell+1}(K_n^{s})$ is unbounded.

\begin{lem}
\label{SubdivBounded}
For all integers $\ell\geq 1$, $n\geq 1$ and $s\geq 2\ell-1$,
\[\LAY{\ell}(K_n^s)\leq \BFS{\ell}(K_n^s)\leq \ell+2.\]
\end{lem}

\begin{proof}
By \cref{LAY-BFS}, it suffices to prove the second inequality. Let $G:=K_n^s$. If $n\leq 2$, then $G$ is a path, so $\BFS{\ell}(G)\leq\ell+1$ by \cref{Trees}. Now assume that $n\geq 3$. Then $G$ is connected and not complete.
Let $r$ be an original vertex of $G$.
Then $r$ has eccentricity $s+1+\ceil{s/2}$ in $G$.
Let $V_i:=\{v\in V(G):\dist_G(v,r)=i\}$ for each $i\in\{0,1,\dots,s+1+\ceil{s/2}\}$.
Observe that
$G[V_0\cup \dots\cup V_{s+\ceil{s/2}}]$
and
$G[V_{s+2} \cup \dots\cup V_{s+1+\ceil{s/2}}]$
are forests.
Every set of $\ceil{s/2}$ consecutive layers is contained in one of these two sets of layers, so the union of any $\ceil{s/2}$ consecutive layers induces a forest.
Since $s\geq 2\ell-1$, we have $\ell\leq\ceil{s/2}$, and therefore the union of any $\ell$ consecutive layers induces a forest.
By \cref{Trees}, every tree has $\BFS{\ell}$ at most $\ell+1$, and hence so does every forest, since $\BFS{\ell}$ of a disconnected graph is the maximum of $\BFS{\ell}$ over its components.
So $\BFS{\ell}(G)\leq \ell+2$ by the definition of $\BFS{\ell}$ applied with root $r$.
\end{proof}

\begin{lem}
\label{ApplyRamsey}
For all integers $\ell\geq 1$ and $s$ with $0\leq s\leq 2\ell-2$,
\[\LAY{\ell}(K_n^s)\to\infty\text{ as }n\to\infty.\]
\end{lem}

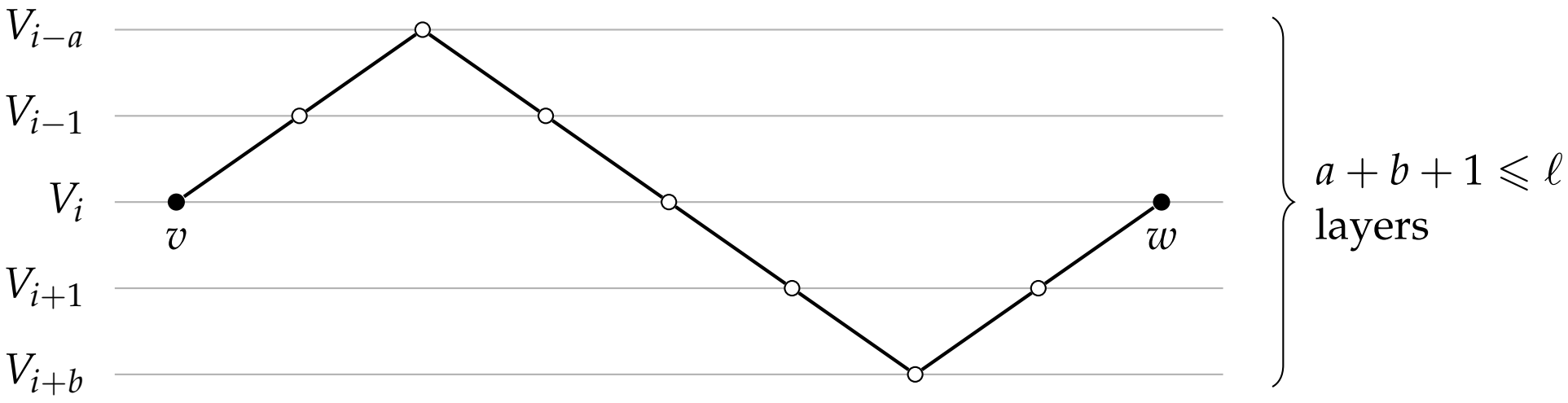
\begin{figure}[ht]
\centering
\begin{tikzpicture}[v/.style={circle,fill,inner sep=1.4pt},w/.style={circle,draw,fill=white,inner sep=1.2pt},every node/.style={font=\small}]
\foreach \y/\l in {0/{i-a},-0.7/{i-1},-1.4/{i},-2.1/{i+1},-2.8/{i+b}} {\draw[black!30] (-0.5,\y)--(8.5,\y); \node[anchor=east] at (-0.6,\y) {$V_{\l}$};}
\node[v,label=below:$v$] (v) at (0,-1.4) {};
\node[v,label=below:$w$] (w) at (8,-1.4) {};
\node[w] (p1) at (1,-0.7) {}; \node[w] (p2) at (2,0) {}; \node[w] (p3) at (3,-0.7) {};
\node[w] (p4) at (4,-1.4) {}; \node[w] (p5) at (5,-2.1) {}; \node[w] (p6) at (6,-2.8) {}; \node[w] (p7) at (7,-2.1) {};
\draw[thick] (v)--(p1)--(p2)--(p3)--(p4)--(p5)--(p6)--(p7)--(w);
\draw[decorate,decoration={brace,amplitude=5pt}] (8.9,0.1)--(8.9,-2.9) node[midway,right=6pt,align=left] {$a+b+1\leq\ell$\\ layers};
\end{tikzpicture}
\caption{The proof of \cref{ApplyRamsey}. The subdivided edge $P_{vw}$ starts and ends in $V_i$. It has at least $2a+2b$ edges, so it meets at most $a+b+1\leq\ell$ consecutive layers.}
\label{fig:ramsey}
\end{figure}

\begin{proof}
Let $G_n:=K_n^s$ for each integer $n\geq 1$. If $s=0$, then $G_n=K_n$, so $\LAY{\ell}(G_n)=n\to\infty$. (This includes the case $\ell=1$, since then $s=0$.) Now assume that $s\geq 1$, and thus $\ell\geq 2$.
Since $G_n$ is a subgraph of $G_{n+1}$ for each $n$, \cref{LAY-monotone} implies that $\LAY{\ell}(G_1)\leq \LAY{\ell}(G_2)\leq\dotsb$. Suppose, for the sake of contradiction, that this sequence is bounded. Then there is an integer $m\geq 3$ such that $\LAY{\ell}(G_n) =\LAY{\ell}(G_m)$ for every integer $n\geq m$. Consider an integer $n\geq m+1$, which we choose to be sufficiently large below. Then $G_n$ is connected and not complete, so by the definition of $\LAY{\ell}$ there are two cases.

First suppose that $\LAY{\ell}(G_n)=1+\LAY{\ell}(G_n-r)$ for some $r\in V(G_n)$. The graph $G_n-r$ contains a subgraph isomorphic to $G_{n-1}$ (delete an original vertex that is equal to $r$, or that is an end of the subdivided edge containing $r$). Since $\LAY{\ell}$ is monotone (\cref{LAY-monotone}), $\LAY{\ell}(G_n) \geq 1 +\LAY{\ell}(G_{n-1})$. Since $n-1\geq m$, this is a contradiction.

Now assume that for some layering $\LL=(V_0,V_1,\dots)$ of $G_n$,
\[\LAY{\ell}(G_n)=1+ \max_{i\geq 0} \LAY{\ell}(G_n[V_i\cup V_{i+1} \cup\dots \cup V_{i+\ell-1}]).\]
Since $G_n$ is connected and has diameter at most $2s+2$, the number of non-empty layers in $\LL$ is at most $2s+3$. So some layer $V_i$ contains a set $X$ of at least $n/(2s+3)$ original vertices of $G_n$. Let $J$ be a complete graph with $V(J):=X$. For distinct $v,w\in X$, let $P_{vw}$ (see \cref{fig:ramsey}) be the $vw$-path in $G_n$ through the $s$ subdivision vertices of the edge $vw$ of $K_n$. Let $i-a$ and $i+b$ be the minimum and maximum indices of layers that $P_{vw}$ meets, where $a,b\geq 0$. Since $P_{vw}$ starts and ends in $V_i$, and consecutive vertices of $P_{vw}$ are in the same layer or in consecutive layers, $P_{vw}$ has at least $2a+2b$ edges. Since $P_{vw}$ has $s+1\leq 2\ell-1$ edges, $a+b\leq\ell-1$. So $V(P_{vw})\subseteq V_j\cup V_{j+1}\cup \dots \cup V_{j+\ell-1}$, where $j:=i-a\in\{i-\ell+1,\dots,i\}$. Colour the edge $vw$ of $J$ by $j$. There are at most $\ell$ possible colours. Choose $n$ large enough that $n/(2s+3)$ is at least the $\ell$-colour Ramsey number $R_{\ell}(m)$. Thus, for some $j\in\{i-\ell+1,\dots,i\}$ and for some $Y\subseteq X$ with $|Y|=m$, every edge of the complete subgraph $J[Y]$ is coloured $j$. Hence the copy of $G_m$ in $G_n$ whose original vertex-set is $Y$ is contained in $G_n[V_j\cup V_{j+1}\cup \dots\cup V_{j+\ell-1}]$. Since $\LAY{\ell}$ is monotone (\cref{LAY-monotone}), $\LAY{\ell}(G_n)\geq 1+\LAY{\ell}(G_m)$, which is the desired contradiction.
\end{proof}

We now show that analogous results hold for $\lay{\ell}$, $\bfs{\ell}$ and $\BFS{\ell}$. First consider $\lay{\ell}(K_n^s)$.
By \cref{lay-LAY,SubdivBounded}, if $s\geq 2\ell-1$, then
\[\lay{\ell}(K_n^s)\leq \LAY{\ell}(K_n^s)\leq \BFS{\ell}(K_n^s)\leq \ell+2.\]
On the other hand, for $s\in \{1,\dots,2\ell-2\}$ and $n\geq 2$, we have $\omega(K_n^s)=2$, so by \cref{lay-LAY,ApplyRamsey},
\begin{align}
\label{lay-infty}
\lay{\ell}(K_n^s) \geq
\LAY{\ell}(K_n^s) - \omega(K_n^s) =
\LAY{\ell}(K_n^s) - 2\to\infty\text{ as }n\to\infty.
\end{align}
Now consider $\bfs{\ell}$ and $\BFS{\ell}$.
By \cref{bfs-BFS,SubdivBounded}, if $s\geq 2\ell-1$, then
\[\bfs{\ell}(K_n^s)\leq \BFS{\ell}(K_n^s)\leq \ell+2.\]
On the other hand, for $s\in \{1,\dots,2\ell-2\}$, by \cref{bfs-BFS,lay-bfs} and \eqref{lay-infty} (which relies on \cref{ApplyRamsey}),
\[ \BFS{\ell}(K_n^s) \geq \bfs{\ell}(K_n^s) \geq \lay{\ell}(K_n^s) \to\infty\text{ as }n\to\infty.\]

\section{Treewidth and Pathwidth}

This section compares the parameters defined in \cref{MainDefinitions,Layerings} with treewidth and pathwidth. \Cref{ce-sec-ITW-TW} bounds $\itw$, $\ITW$, $\ipw$ and $\IPW$ in terms of treewidth and pathwidth. \Cref{ce-sec-BFS-PW,ce-sec-BFS-TW} show that $\bfs{\ell}$ and $\BFS{\ell}$ are bounded by functions of pathwidth and of treewidth, respectively. Finally, \cref{ttw-tpw} applies these results to layered treewidth and tree-treewidth, two variants of treewidth from the literature.

\subsection{Iterated Treewidth and Pathwidth}
\label{ce-sec-ITW-TW}

This subsection shows that $\itw$, $\ITW$, $\ipw$ and $\IPW$ are bounded above by linear functions of treewidth or pathwidth, and determines when these bounds are tight. As a warm-up, we first consider trees.

\begin{lem}
\label{Trees}
    For every tree $T$,
    \[\itw(T)\leq 1 \text{ and } \ITW(T)\leq 3 \text{ and }
    \ipw(T)\leq 2 \text{ and }    \IPW(T)\leq 4,\]
    and for every integer $\ell\geq 1$,
    \[ \bfs{\ell}(T)\leq \ell \quad\text{and}\quad \BFS{\ell}(T)\leq \ell+1.\]
\end{lem}

\begin{proof}
Root $T$ at an arbitrary node $r\in V(T)$. Let $B_r:=\{r\}$. For each non-root node $x\in V(T)$, if $y$ is the parent of $x$, then let $B_x:=\{x,y\}$. Then $(B_x:x\in V(T))$ is a tree-decomposition of $T$ in which each bag is a clique of $T$ with at most two vertices. Hence $\itw(T)\leq 1$ and $\ITW(T)\leq 1+2=3$. Since $\itw(T)\leq 1$, \cref{PW-TW} implies that $\ipw(T)\leq 2$. Since $\omega(T)\leq 2$, \cref{ITWS-ITW-IPWS-IPW} implies that $\IPW(T)\leq\ipw(T)+\omega(T)\leq 4$.

 To show that $\BFS{\ell}(T)\leq \ell+1$, we prove the following stronger statement for every tree $T$, \[\BFS{\ell}(T)\leq \min\{\rad(T)+1,\ell+1\},\] by induction on $|V(T)|$. If $T=K_1$, then
  $\BFS{\ell}(T) = 1 = \min\{\rad(T)+1,\ell+1\}$, as desired. Now assume that $|V(T)|\geq 2$. Let $r$ be a centre of $T$.

  First suppose that $\rad(T)\leq \ell$. By \cref{DeleteOne}, $\BFS{\ell}(T)\leq\BFS{\ell}(T-r)+1$. Every vertex of $T$ is at distance at most $\rad(T)$ from $r$. Thus, if $X$ is a component of $T-r$ and $u$ is the neighbour of $r$ in $X$, then every vertex of $X$ is at distance at most $\rad(T)-1$ from $u$ in $X$, and so $\rad(X)\leq\rad(T)-1$. By induction, $\BFS{\ell}(X)\leq \rad(X)+1\leq\rad(T)$. Since $\BFS{\ell}(T-r)$ is the maximum of $\BFS{\ell}(X)$ over the components $X$ of $T-r$, it follows that $\BFS{\ell}(T-r)\leq\rad(T)$, and thus $\BFS{\ell}(T)\leq\rad(T)+1$, as desired.

  Now assume that $\rad(T)\geq \ell+1$. In particular, $T$ is not complete. Let $(V_0,V_1,\dots )$ be the BFS layering of $T$ rooted at $r$. Since $r$ is a centre of $T$, the number of non-empty layers is $\rad(T)+1\geq \ell+2$. Let $T'$ be the subgraph of $T$ induced by the union of any $\ell$ consecutive layers. Then $|V(T')|<|V(T)|$. Each component $X$ of $T'$ is a subtree of $T$, and every vertex of $X$ is a descendant (with respect to the rooting at $r$) of the vertex of $X$ closest to $r$, at distance at most $\ell-1$ from that vertex. So $X$ has radius at most $\ell-1$. By induction, $\BFS{\ell}(X)\leq \rad(X)+1\leq \ell$. Hence $\BFS{\ell}(T')\leq \ell$. Since this holds for every set of $\ell$ consecutive layers, the definition of $\BFS{\ell}$ implies that $\BFS{\ell}(T)\leq \ell+1$, as desired.

  The proof that $\bfs{\ell}(T)\leq \ell$ is analogous. In that case, the stronger statement is $\bfs{\ell}(T)\leq\min\{\rad(T),\ell\}$, and the base case uses that $\bfs{\ell}(K_1)=0=\rad(K_1)$.
\end{proof}

The bounds on $\itw$, $\ITW$, $\ipw$ and $\IPW$ in \cref{Trees} are tight. Since every tree $T$ with at least three vertices is not complete, $\itw(T)\geq 1$. Moreover, every tree-decomposition of $T$ has a bag containing an edge, so $\ITW(T)\geq 1+\ITW(K_2)=3$ by \cref{TWH-PWH-Monotone}. For the path parameters, let $S$ be the $1$-subdivision of $K_{1,3}$, with centre $c$, neighbours $a_1,a_2,a_3$ of $c$, and leaves $b_1,b_2,b_3$, where $b_i$ is adjacent to $a_i$. Then $\ipw(S)=2$, as shown in the proof of \cref{PW-TW-Tight}. We now show that $\IPW(S)=4$. By \cref{Trees}, it suffices to show that $\IPW(S)\geq 4$. First, every graph $H$ with $\IPW(H)\leq 2$ is edgeless or complete. Indeed, if $H$ is neither edgeless nor complete, then every path-decomposition of $H$ has a bag containing an edge, and the subgraph $H'$ induced by that bag satisfies $\IPW(H')\geq\IPW(K_2)=2$ by \cref{TWH-PWH-Monotone}, implying that $\IPW(H)\geq 3$. Now suppose for the sake of contradiction that $\IPW(S)\leq 3$. Then $S$ has a path-decomposition in which each bag induces a subgraph with $\IPW$ at most $2$. Thus each bag is an independent set of $S$ or induces a single edge. Since some bag contains both ends of the edge $ca_i$, the set $\{c,a_i\}$ is a bag for each $i\in[3]$. Similarly, $\{a_2,b_2\}$ is a bag. Without loss of generality, the bag $\{c,a_2\}$ is between the bags $\{c,a_1\}$ and $\{c,a_3\}$. The bags containing $c$ are consecutive, so every bag between $\{c,a_1\}$ and $\{c,a_3\}$ contains $c$. Since the bag $\{a_2,b_2\}$ does not contain $c$, it is not between $\{c,a_1\}$ and $\{c,a_3\}$. The bags containing $a_2$ are consecutive and include $\{c,a_2\}$ and $\{a_2,b_2\}$. Thus $a_2$ is in $\{c,a_1\}$ or in $\{c,a_3\}$, which is a contradiction. Hence $\IPW(S)=4$.

The next lemma gives an elementary upper bound on each of $\itw$, $\ITW$, $\ipw$ and $\IPW$ in terms of treewidth or pathwidth.

\begin{lem}
\label{BoundsTrewidthPathwidth}
For every graph $G$,
\begin{alignat*}{3}
    \itw(G) & \leq \tfrac12( \tw(G)+3 )
     & \quad \text{and}\quad &
    \ipw(G) \leq \tfrac12( \pw(G)+3 )\\
    \ITW(G) & \leq \tw(G)+2
     & \text{and}\quad &
    \IPW(G) \leq \pw(G)+2.
\end{alignat*}
\end{lem}

\begin{proof}
If $G$ is complete, then $\itw(G)=0$ and $\ITW(G)=|V(G)|=\tw(G)+1$, and similarly $\ipw(G)=0$ and $\IPW(G)=\pw(G)+1$, so the lemma holds. Now assume that $G$ is not complete. Let $(B_x:x\in V(T))$ be a tree-decomposition of $G$ with $|B_x|\leq\tw(G)+1$ for each $x\in V(T)$. By \cref{nHalf}, $\itw(G[B_x])\leq\frac12|B_x|\leq\frac12(\tw(G)+1)$ for each $x\in V(T)$. Thus, by the definition of $\itw$, $\itw(G)\leq\frac12(\tw(G)+1)+1=\frac12(\tw(G)+3)$, as desired.
By \cref{DeleteVertex} (applied once for each vertex of $B_x$),
$\ITW(G[B_x])\leq |B_x| \leq \tw(G)+1$ for each $x\in V(T)$. Thus, by the definition of $\ITW$, $\ITW(G)\leq \tw(G)+2$, as desired.
The proofs for $\ipw(G)$ and $\IPW(G)$ are analogous, using a path-decomposition of $G$ of width $\pw(G)$.
\end{proof}

The bounds in \cref{BoundsTrewidthPathwidth} are best possible for the complete $k$-partite graph $G=K_{2,\dots,2}$, since $\tw(G)=\pw(G)=2k-2$ (see \citep{FijWoo}). Indeed, by \cref{TWH-CompleteMultipartite},
\[\IPW(G)=\ITW(G)=2k=\tw(G)+2=\pw(G)+2,\]
and by \cref{CompleteMultipartite},
\[\ipw(G)=\itw(G)=k = \floor{ \tfrac12( \tw(G)+3 ) } = \floor{ \tfrac12( \pw(G)+3 ) }.\]
In particular, the bounds on $\itw$ and $\ipw$ in \cref{BoundsTrewidthPathwidth} are tight for every even treewidth or pathwidth $w$.

For graphs of odd treewidth or pathwidth $w$, we do not know whether the bounds on $\itw$ and $\ipw$ in \cref{BoundsTrewidthPathwidth} are tight. For $w=1$, these bounds are not tight, since $\floor{\frac12(1+3)}=2$. Indeed, every graph of treewidth at most $1$ is a forest, and thus has $\itw\leq 1$ by \cref{Trees}. Similarly, every graph of pathwidth at most $1$ is a disjoint union of caterpillars. Every such graph is an interval graph, and thus has $\ipw\leq 1$. For odd $w\geq 3$, the complete multipartite graph with $\frac12(w+1)$ parts of size $2$ and one part of size $1$ has treewidth and pathwidth $w$, and has $\itw=\ipw=\frac12(w+1)$ by \cref{CompleteMultipartite}. This lower bound is $1$ less than the upper bound $\frac12(w+3)$. It is open whether there is a graph $G$ with odd treewidth $w\geq 3$ and $\itw(G)=\frac12(w+3)$, and similarly for pathwidth and $\ipw$. On the other hand, the bounds on $\ITW$ and $\IPW$ in \cref{BoundsTrewidthPathwidth} are tight for every $w\geq 0$. Indeed, the graph obtained from $K_{w+2}$ by deleting one edge is the complete $(w+1)$-partite graph $K_{2,1,\dots,1}$, which has treewidth and pathwidth $w$, and has $\ITW=\IPW=(w+1)+1=w+2$ by \cref{TWH-CompleteMultipartite}.

\subsection{Pathwidth and Iterated BFS}
\label{ce-sec-BFS-PW}

We now show that $\bfs{\ell}$ and $\BFS{\ell}$ are bounded by a linear function of pathwidth, for each fixed $\ell$. \Cref{ce-sec-BFS-TW} extends this result to treewidth, with a weaker bound. We first show that deleting a set $S$ of vertices decreases $\bfs{\ell}$ and $\BFS{\ell}$ by at most $|S|$.

\begin{lem}
\label{BFS-Delete}
For every graph $G$, set $S\subseteq V(G)$ and integer $\ell\geq 1$,
\[\bfs{\ell}(G)\leq \bfs{\ell}(G-S)+|S| \text{ and } \BFS{\ell}(G)\leq \BFS{\ell}(G-S)+|S|.\]
\end{lem}

\begin{proof}
We proceed by induction on $|S|$. If $S=\emptyset$, then there is nothing to prove. Now assume that $S\neq\emptyset$, and let $r\in S$. By \cref{DeleteOne}, $\bfs{\ell}(G)\leq 1+ \bfs{\ell}(G-r)$. Since $(G-r)-(S\setminus\{r\})=G-S$, by induction applied to $G-r$ and $S\setminus\{r\}$,
$\bfs{\ell}(G-r)\leq \bfs{\ell}(G-S)+|S\setminus \{r\}|$.
Hence $\bfs{\ell}(G)\leq
1+ \bfs{\ell}(G-S)+|S\setminus \{r\}| =
\bfs{\ell}(G-S)+|S|$. The proof for $\BFS{\ell}$ is the same.
\end{proof}

\begin{lem}\label{BFS-Pathwidth}
    For every graph $G$ and integer $\ell\geq 1$,
    \[ \bfs{\ell}(G) \leq \BFS{\ell}(G) \leq (\ell+1) \pw(G)+1. \]
\end{lem}

\begin{proof}
By \cref{bfs-BFS}, $\bfs{\ell}(G)\leq\BFS{\ell}(G)$. So it suffices to prove that $\BFS{\ell}(G) \leq (\ell + 1) \pw(G)+1$, which we do by induction on $\pw(G)$. Since $\BFS{\ell}(G)$ is the maximum of $\BFS{\ell}$ over the components of $G$, and since the pathwidth of each component of $G$ is at most $\pw(G)$, we may assume that $G$ is connected. If $G$ is complete, then $\BFS{\ell}(G)=|V(G)|=\pw(G)+1$, as desired. In particular, this covers the base case $\pw(G)=0$, since a connected graph with pathwidth $0$ is $K_1$. Now assume that $G$ is not complete, so $\pw(G)\geq 1$. Let $(B_1,\dots,B_n)$ be a path-decomposition of $G$ of width $\pw(G)$. Let $P$ be a shortest path in $G$ from a vertex in the first bag $B_1$ to a vertex in the last bag $B_n$. Since $P$ is connected, the set of indices $i$ such that $B_i$ intersects $V(P)$ is an interval containing $1$ and $n$. Thus $P$ intersects every bag $B_i$, and so $(B_1\setminus V(P),\dots,B_n\setminus V(P))$ is a path-decomposition of $G-V(P)$ of width at most $\pw(G)-1$. That is, $\pw(G - V(P)) \leq \pw(G)-1$.  Let $v$ be the first vertex of $P$, and let $(V_0,V_1,\dots)$ be the BFS layering of $G$ rooted at $v$. Since $P$ is a shortest path between its endpoints, $P$ meets each layer $V_j$ in at most one vertex. For each $i\geq 0$, let $G_i:= G[V_i\cup \dots\cup V_{i + \ell - 1}]$. Then $|V(P) \cap V(G_i)|\leq \ell$. Since $G_i-V(P)$ is a subgraph of $G-V(P)$, we have $\pw(G_i-V(P))\leq \pw(G-V(P)) \leq\pw(G)-1$. Thus, by induction, $\BFS{\ell}(G_i-V(P))\leq (\ell + 1)(\pw(G) - 1)+1$.
By \cref{BFS-Delete},
 \[  \BFS{\ell}(G_i) \leq |V(G_i) \cap V(P)| + \BFS{\ell}(G_i - V(P) ) \leq \ell+(\ell + 1)(\pw(G) - 1)+1 .    \]
Since $G$ is connected and not complete, the definition of $\BFS{\ell}$ (with root $v$) implies that $\BFS{\ell}(G) \leq 1+\max_{i\geq 0}\BFS{\ell}(G_i)\leq 1+\ell+(\ell + 1)(\pw(G) - 1)+1 = (\ell + 1) \pw(G)+1$, as desired.
\end{proof}

\subsection{Treewidth and Iterated BFS}
\label{ce-sec-BFS-TW}

We now show that $\BFS{\ell}$ (and thus $\bfs{\ell}$) is bounded by a function of treewidth, for each fixed $\ell$ (\cref{BFS-Treewidth2}). This generalises \cref{BFS-Pathwidth}, although the bound is no longer linear in the width. The proof uses the following technical lemma about functions defined on finite sequences.

\begin{lem}\label{lem:crazy-function-2}
    Fix integers $k\geq 0$ and $\ell,\alpha\geq 1$. Let $\set{0, 1, \dots, \ell}^\ast$ denote the set of finite sequences whose entries are in $\set{0, 1, \dots, \ell}$. Let $f \colon \set{0, 1, \dots, \ell}^\ast \to \NN_0$ be a function such that, for all $\sigma \in \set{0, 1, \dots, \ell}^\ast$,
    \begin{itemize}
        \item if the sequence $\sigma$ has a zero entry, then $f(\sigma) = 0$\textup{,}
        \item if the sequence $\sigma$ has more than $k$ entries, then $f(\sigma) = 0$\textup{,}
        \item if $\sigma'$ is a subsequence of $\sigma$, then $f(\sigma) \leq f(\sigma')$\textup{,} and
        \item if $\sigma$ has no zero entry, then writing $\sigma = (\ell_1, \dots, \ell_s)$ with $s \geq 0$ and $\ell_1, \dots, \ell_s \in \set{1, \dots, \ell}$,
        \[
            f(\sigma) \leq \alpha + \max \set[\Big]{f(\ell_1, \dots, \ell_s, \ell), \max_{1 \leq t \leq s} f(\ell_1, \dots, \ell_{t - 1}, \ell_t - 1)}.
        \]
    \end{itemize}
    Then $f(\sigma) \leq \alpha\binom{k + \ell}{\ell}$ for every $\sigma \in \set{0, 1, \dots, \ell}^\ast$.
\end{lem}

\begin{proof}
    Let \defn{$\set{1, \dots, \ell}^{\leq k}$} denote the set of sequences of length at most $k$ whose entries are in $\set{1, \dots, \ell}$.
    The first two properties imply that if $\sigma \notin \set{1, \dots, \ell}^{\leq k}$, then $f(\sigma) = 0$. Since $f$ takes non-negative values, it follows that
    \begin{equation*}
        \max \set[\big]{f(\sigma) \colon \sigma \in \set{0, 1, \dots, \ell}^\ast} = \max \set[\big]{f(\sigma) \colon \sigma \in \set{1, \dots, \ell}^{\leq k}}.
    \end{equation*}
    Next, every $\sigma \in \set{1, \dots, \ell}^{\leq k}$ has a subsequence that is non-decreasing (that is, no entry of the subsequence is smaller than the previous entry). For example, the empty subsequence is non-decreasing. Every subsequence of a sequence in $\set{1, \dots, \ell}^{\leq k}$ is also in $\set{1, \dots, \ell}^{\leq k}$. Thus, by the third property,
    \begin{equation}\label{eq:crazy-function}
        \max \set[\big]{f(\sigma) \colon \sigma \in \set{0, 1, \dots, \ell}^\ast} = \max \set[\big]{f(\sigma) \colon \sigma \in \set{1, \dots, \ell}^{\leq k} \text{ non-decreasing}}.
    \end{equation}
    Define the function $\mathdefn{\pad} \colon \set{1, \dots, \ell}^{\leq k} \to \set{1, \dots, \ell + 1}^k$, where $\pad(\sigma)$ is the sequence obtained from $\sigma$ by appending $k-s$ entries equal to $\ell + 1$, where $s$ is the length of $\sigma$. Thus $\pad(\sigma)$ has length exactly $k$.

    Let \defn{$\prec$} denote the lexicographic ordering on $\set{1, \dots, \ell + 1}^k$.
    We claim that, for every non-decreasing sequence $\sigma \in \set{1, \dots, \ell}^{\leq k}$ other than the sequence of $k$ 1's, there is a non-decreasing sequence $\sigma' \in \set{1, \dots, \ell}^{\leq k}$ such that $f(\sigma) \leq \alpha + f(\sigma')$ and $\pad(\sigma') \prec \pad(\sigma)$.
    To prove this claim, fix a non-decreasing sequence $\sigma \in \set{1, \dots, \ell}^{\leq k}$ that is not the sequence of $k$ 1's.
    Write $\sigma = (\ell_1, \dots, \ell_s)$, where $s \leq k$ and $\ell_i \in \set{1, \dots, \ell}$ for each $i\in[s]$. By the fourth property, $f(\sigma) \leq \alpha + f(\tau)$, where $\tau$ is one of the following sequences:
    \begin{itemize}
        \item $(\ell_1, \dots, \ell_s, \ell)$, and
        \item $(\ell_1, \dots, \ell_{t - 1}, \ell_t - 1)$ for some $t \in \set{1, \dots, s}$.
    \end{itemize}
    Since $\sigma$ is not the sequence of $k$ 1's, either $s<k$ (in which case the first listed sequence is in $\set{1, \dots, \ell}^{\leq k}$) or $\ell_t\geq 2$ for some $t$ (in which case the corresponding second listed sequence is in $\set{1, \dots, \ell}^{\leq k}$). So at least one of the listed sequences is in $\set{1, \dots, \ell}^{\leq k}$. Since $f$ is zero outside $\set{1, \dots, \ell}^{\leq k}$ and $f$ is non-negative, we may assume that $\tau \in \set{1, \dots, \ell}^{\leq k}$.

    First suppose that $\tau = (\ell_1, \dots, \ell_s, \ell)$. Since $\sigma$ is non-decreasing and $\ell_s\leq\ell$, the sequence $\tau$ is non-decreasing. Moreover, $\pad(\sigma)$ and $\pad(\tau)$ agree in the first $s$ entries, and $\pad(\tau)_{s + 1} = \ell < \ell + 1 = \pad(\sigma)_{s + 1}$. Thus $\pad(\tau) \prec \pad(\sigma)$, and so $\sigma':=\tau$ is the required sequence.
    Now suppose that $\tau = (\ell_1, \dots, \ell_{t - 1}, \ell_t - 1)$ for some $t \in \set{1,\dots,s}$. If $\ell_t - 1 < \ell_1$, then let $a:=0$. Otherwise, since $\sigma$ is non-decreasing and $\ell_t-1<\ell_t$, there is a (unique) $a \in \set{1, \dots, t - 1}$ such that $\ell_a \leq \ell_t - 1 < \ell_{a + 1}$. Let $\sigma':=(\ell_1, \dots, \ell_a, \ell_t - 1)$. Then $\sigma'$ is non-decreasing, is in $\set{1, \dots, \ell}^{\leq k}$, and is a subsequence of $\tau$. By the third property, $f(\sigma) \leq \alpha + f(\tau) \leq \alpha + f(\sigma')$. Moreover, $\pad(\sigma)$ and $\pad(\sigma')$ agree in the first $a$ entries, and $\pad(\sigma')_{a + 1} = \ell_t - 1 < \ell_{a + 1} = \pad(\sigma)_{a + 1}$ (this holds even if $a = 0$). Therefore $\pad(\sigma') \prec \pad(\sigma)$, which completes the proof of the claim.

    For every non-decreasing $\sigma \in \set{1, \dots, \ell}^{\leq k}$, the sequence $\pad(\sigma)$ is a non-decreasing sequence in $\set{1, \dots, \allowbreak \ell + 1}^k$. We now prove a second claim. If $\sigma \in \set{1, \dots, \ell}^{\leq k}$ is non-decreasing and $\pad(\sigma)$ is the $m$-th smallest non-decreasing sequence in $\set{1, \dots, \ell + 1}^k$ with respect to $\prec$, then $f(\sigma) \leq \alpha m$. We prove this second claim by induction on $m$. If $m = 1$, then $\pad(\sigma)$ is the sequence of $k$ 1's, and so $\sigma$ is also the sequence of $k$ 1's.
    When the fourth property is applied to this $\sigma$, every sequence appearing in the maximum has either $k + 1$ entries or a zero entry, and so has $f$-value $0$. Thus $f(\sigma) \leq \alpha$ in this case, as claimed. Now suppose that $m > 1$. Then $\sigma$ is not the sequence of $k$ 1's. So, by the first claim, there is a non-decreasing $\sigma' \in \set{1, \dots, \ell}^{\leq k}$ such that $f(\sigma) \leq \alpha + f(\sigma')$ and $\pad(\sigma') \prec \pad(\sigma)$. Since $\pad(\sigma')$ is non-decreasing, $\pad(\sigma')$ is among the first $m - 1$ non-decreasing sequences in $\set{1, \dots, \ell + 1}^k$ with respect to $\prec$. So, by induction, $f(\sigma') \leq \alpha(m - 1)$. Thus $f(\sigma) \leq \alpha + f(\sigma') \leq \alpha m$. This completes the induction, and so the second claim holds.

    The number of non-decreasing sequences in $\set{1, \dots, \ell + 1}^k$ is exactly $\binom{k + \ell}{\ell}$. Thus the second claim implies that $f(\sigma) \leq \alpha \binom{k + \ell}{\ell}$ for every non-decreasing $\sigma \in \set{1, \dots, \ell}^{\leq k}$. Finally, by \eqref{eq:crazy-function}, $f(\sigma) \leq \alpha \binom{k + \ell}{\ell}$ for every $\sigma \in \set{0, 1, \dots, \ell}^\ast$, as desired.
\end{proof}

\begin{thm}
\label{BFS-Treewidth2}
    For every graph $G$ and integer $\ell \geq 1$,
    \[ \BFS{\ell}(G) \leq 2\,\tbinom{\tw(G)+\ell}{\ell}.\]
\end{thm}

\begin{proof}
    Let $G$ be a graph of treewidth $k$. Fix a tree-decomposition $(B_x:x\in V(T))$ of $G$ with width $k$. For each set $X \subseteq V(G)$, define $T_X:=T[\set{x \in V(T) \colon B_x \cap X \neq \emptyset}]$. If $G[X]$ is connected and $X\neq\emptyset$, then $T_X$ is a subtree of $T$.

    For a set $X \subseteq V(G)$ and integers $\ell_1, \dots, \ell_s \allowbreak \in \set{0, 1, \dots, \ell}$, we say that $X$ is \defn{$(\ell_1, \dots, \ell_s)$-enveloped} if there are sets $C_1$, $D_1$, \dots, $C_s$, $D_s \subseteq V(G)$ such that:
    \begin{itemize}
        \item $C_1,\dots,C_s$ are non-empty, and $G[C_1], \dots, G[C_s], G[X]$ are connected,
        \item $T_{C_1}, \dots, T_{C_s}, T_X$ pairwise intersect,
        \item for $i\in[s]$,
        $C_i$ and $D_i$ are disjoint,
        \item for $i\in[s-1]$,
        $C_{i + 1} \cup D_{i + 1} \subseteq D_i$,
        \item for $i\in[s]$, $D_i$ is contained in the ball of radius $\ell_i$ in $G[C_i \cup D_i]$ centred at $C_i$, and
        \item $X \subseteq D_s$ (this condition is vacuous if $s=0$).
    \end{itemize}
    In particular, if $G[X]$ is connected, then $X$ is $()$-enveloped (taking $s = 0$). \Cref{fig:enveloped} illustrates this definition.

\begin{figure}[ht]
\centering
\begin{tikzpicture}[every node/.style={font=\small}]
\draw[rounded corners=10pt] (1.2,-1.7) rectangle (10.6,2.0);
\node at (10.15,1.72) {$D_1$};
\draw[rounded corners=8pt] (4.4,-1.3) rectangle (10.3,1.5);
\node at (9.85,1.18) {$D_2$};
\draw[fill=black!15] (0,0) ellipse (0.8 and 0.9); \node at (0,0.35) {$C_1$};
\draw[fill=black!15] (3,0) ellipse (0.9 and 0.8); \node at (3,0.35) {$C_2$};
\draw[fill=black!35] (7,0) ellipse (1.1 and 0.7); \node at (7,0.25) {$X$};
\draw[dashed,thick] (3.5,-0.35) ellipse (4.3 and 0.35);
\node at (3.5,-1.12) {bag $B$};
\draw[<->] (0.8,1.15) -- node[above,pos=0.6] {$\leq\ell_1$} (2.6,1.15);
\draw[<->] (3.9,0.8) -- node[above,pos=0.65] {$\leq\ell_2$} (5.8,0.8);
\end{tikzpicture}
\caption{An $(\ell_1,\ell_2)$-enveloped set $X$, with $C_2\cup D_2\subseteq D_1$ and $X\subseteq D_2$, where $D_i$ is within distance $\ell_i$ of $C_i$. Some bag $B$ meets $C_1$, $C_2$ and $X$.}
\label{fig:enveloped}
\end{figure}
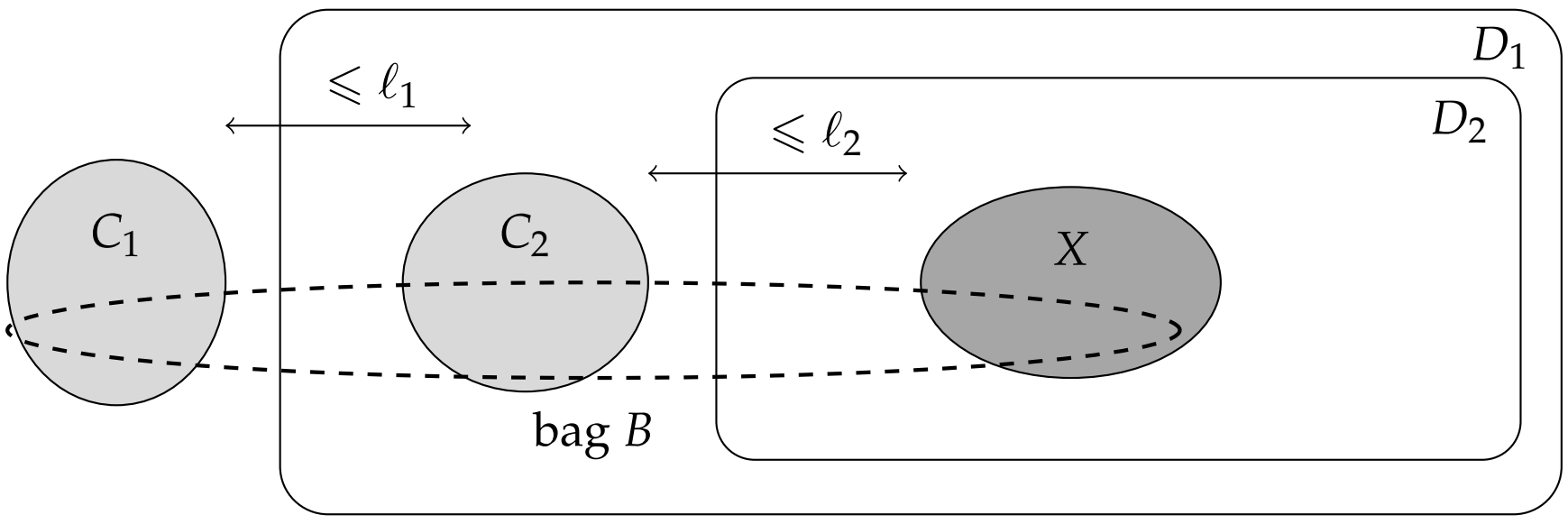

    Define $f \colon \set{0, 1, \dots, \ell}^\ast \to \NN_0$ by
    \[
    f(\ell_1, \dots, \ell_s):=\max\set{\BFS{\ell}(G[X]) \colon X \subseteq V(G) \text{ is } (\ell_1, \dots, \ell_s)\text{-enveloped}},
    \]
    where the maximum is defined to be $0$ if there is no $(\ell_1, \dots, \ell_s)$-enveloped set $X \subseteq V(G)$.

    We now show that $f$ satisfies the hypotheses of \cref{lem:crazy-function-2} with $\alpha=2$.
    To this end, let $\sigma = (\ell_1, \dots, \ell_s) \allowbreak \in \set{0, 1, \dots, \ell}^\ast$, let $X \subseteq V(G)$ be a $\sigma$-enveloped set,
    and let $C_1, D_1, \dots, C_s, D_s \allowbreak \subseteq V(G)$ witness that $X$ is $\sigma$-enveloped. If $X = \emptyset$, then $G[X]$ is the empty graph and $\BFS{\ell}(G[X]) = 0$, so $X$ does not affect the value of $f(\sigma)$. Now assume that $X\neq\emptyset$.

    Since $G[C_1], \dots, G[C_s], G[X]$ are connected, each of $T_{C_1}, \dots, T_{C_s}, T_X$ is a subtree of $T$.
    Since these subtrees pairwise intersect, they have a common node by the Helly property for subtrees of a tree.
    That is, there is a bag $B$ of $(B_x:x\in V(T))$ that intersects all of $C_1, \dots, C_s, X$. This argument holds even if $s = 0$, in which case $B$ can be any bag that intersects $X$.

    First suppose that $\sigma$ has a zero entry. Fix $i\in[s]$ such that $\ell_i = 0$.
    Then $D_i$ is contained in the ball of radius $0$ in $G[C_i \cup D_i]$ centred at $C_i$, so $D_i \subseteq C_i$. Since $C_i$ and $D_i$ are disjoint, $D_i = \emptyset$. This is a contradiction, since
    $\emptyset\neq X \subseteq D_s \subseteq D_{s - 1} \subseteq \dots \subseteq D_i$. Thus no non-empty set is $\sigma$-enveloped, and so $f(\sigma)=0$. This establishes the first hypothesis of \cref{lem:crazy-function-2}.

    Next suppose that $\sigma$ has more than $k$ entries (that is, $s \geq k + 1$). Recall that the bag $B$ intersects all of $C_1, \dots, C_s, X$.
    For $i,j\in[s]$ with $i<j$, we have $C_j \subseteq D_{j - 1} \subseteq \dots \subseteq D_i$, and $D_i$ is disjoint from $C_i$. Similarly, for $i\in[s]$, we have $X \subseteq D_s \subseteq D_{s - 1} \subseteq \dots \subseteq D_i$, and $D_i$ is disjoint from $C_i$.
    Therefore $C_1, \dots, C_s, X$ are pairwise disjoint, and each of these sets intersects $B$.
    Thus $|B| \geq s + 1 \geq k + 2$.
    Hence the tree-decomposition $(B_x:x\in V(T))$ has width at least $k + 1$, which is a contradiction. Thus no non-empty set $X \subseteq V(G)$ is $\sigma$-enveloped, and so $f(\sigma) = 0$. This establishes the second hypothesis of \cref{lem:crazy-function-2}.

    Now let $\sigma' \in \set{0, 1, \dots, \ell}^\ast$ be a subsequence of $\sigma$. That is, there is a set $A \subseteq \set{1, \dots, s}$ such that $\sigma' = (\ell_i \colon i \in A)$. The sequence $(C_i, D_i \colon i \in A)$ witnesses that $X$ is $\sigma'$-enveloped, and so $\BFS{\ell}(G[X]) \leq f(\sigma')$. Since $X$ is an arbitrary non-empty $\sigma$-enveloped set, $f(\sigma) \leq f(\sigma')$. Hence the third hypothesis of \cref{lem:crazy-function-2} holds.

    We now prove the fourth hypothesis of \cref{lem:crazy-function-2}. So assume that $\sigma$ has no zero entry.
    It suffices to show that
\begin{equation}
    \label{goal}
 \BFS{\ell}(G[X]) \leq     2 + \max \set[\Big]{f(\ell_1, \dots, \ell_s, \ell), \max_{1 \leq t \leq s} f(\ell_1, \dots, \ell_{t - 1}, \ell_t - 1)}.
 \end{equation}
   Recall that $C_1, \dots, C_s, X$ all intersect the bag $B$. Fix a vertex $r \in X \cap B$. If $X = \set{r}$, then $\BFS{\ell}(G[X]) = 1$, and so \eqref{goal} holds for $X$.
        Now assume that $X \neq \set{r}$. We now define sets $C_{s+1}$ and $D_{s+1}$ in three cases.

    First suppose that $G[X]$ is complete. Then $\BFS{\ell}(G[X])=|X|=1+\BFS{\ell}(G[X\setminus\{r\}])$. In this case, let $C_{s+1}:=\{r\}$ and $D_{s+1}:=X\setminus\{r\}$.

    Now suppose that $G[X]$ is not complete. Since $G[X]$ is connected, we may use the BFS layering of $G[X]$ rooted at $r$ in the definition of $\BFS{\ell}(G[X])$.
    For $i\geq 0$, let
    $V_i:=\set{v \in X \colon \dist_{G[X]}(r, v) = i}$ and
    $G_i:=G[V_i\cup\dots\cup V_{i+\ell-1}]$. By definition, $\BFS{\ell}(G[X]) \leq 1+\max_{j\geq 0}\BFS{\ell}(G_j)$. If $V_j=\emptyset$, then $V_{j'}=\emptyset$ for all $j'\geq j$, and so $\BFS{\ell}(G_j)=0$. Thus we may choose $i\geq 0$ such that $V_i\neq\emptyset$ and $\BFS{\ell}(G[X]) \leq 1+\BFS{\ell}(G_i)$.

    If $i=0$, then $r\in V(G_0)$.
    If $V(G_0)=\{r\}$ (which happens when $\ell=1$), then $\BFS{\ell}(G[X])\leq 1+\BFS{\ell}(G_0)=2$, and so \eqref{goal} holds for $X$. Otherwise, $G_0-r$ is non-empty.
    By \cref{DeleteOne}, $\BFS{\ell}(G_0)\leq 1+ \BFS{\ell}(G_0-r)$, and $\BFS{\ell}(G_0-r)=\BFS{\ell}(G')$
    for some component $G'$ of $G_0-r$.
    Hence $\BFS{\ell}(G[X])\leq 2+ \BFS{\ell}(G')$.
    In this case, let $C_{s+1}:=\{r\}$ and $D_{s+1}:=V(G')$.

    If $i\geq 1$, then $\BFS{\ell}(G_i)=\BFS{\ell}(G')$ for some component $G'$ of $G_i$.
    Thus $\BFS{\ell}(G[X]) \leq 1+\BFS{\ell}(G')$. In this case,
    let $C_{s + 1}:=V_0 \cup \dots \cup V_{i - 1}$ and $D_{s + 1}:=V(G')$.

    In each of the above three cases, the following properties hold:
    \begin{itemize}
        \item $\BFS{\ell}(G[X]) \leq  2 + \BFS{\ell}(G[D_{s + 1}])$,
        \item $C_{s + 1}$ and $D_{s + 1}$ are disjoint,
        \item $G[C_{s + 1}]$ and $G[D_{s + 1}]$ are connected,
        \item $C_{s + 1} \cup D_{s + 1} \subseteq X \subseteq D_s$,
        \item $D_{s + 1}$ is contained in the ball of radius $\ell$ in $G[C_{s + 1} \cup D_{s + 1}]$ centred at $C_{s + 1}$, and
        \item $r\in C_{s+1}$, and some edge of $G$ joins $C_{s+1}$ and $D_{s+1}$.
    \end{itemize}
    For the last two properties, in the first two cases every vertex of $D_{s+1}$ is joined to $r$ by a path in $G[\{r\}\cup D_{s+1}]$ of length at most $\max\{1,\ell-1\}\leq\ell$, and some vertex of $D_{s+1}$ is adjacent to $r$. In the third case, every vertex $w\in D_{s+1}\cap V_j$ (where $i\leq j\leq i+\ell-1$) is joined to a vertex in $V_{i-1}$ by a path in $G[C_{s+1}\cup D_{s+1}]$ of length $j-i+1\leq\ell$, whose vertices other than the last are in $D_{s+1}$. In particular, some vertex of $D_{s+1}$ is in $V_i$, and is thus adjacent to a vertex in $V_{i-1}\subseteq C_{s+1}$.
    (In fact, in the case $i=0$, $D_{s+1}$ is contained in the ball of radius $\ell-1$ in $G[C_{s+1}\cup D_{s+1}]$ centred at $C_{s+1}$, but we do not use this fact.)

    First suppose that, for every $j\in[s]$, there is an edge of $G$ between $C_j$ and $D_{s + 1}$. Then $T_{C_j}$ and $T_{D_{s + 1}}$ intersect for each $j\in[s]$, and so $T_{C_1}, \dots, T_{C_s}, T_{D_{s + 1}}$ pairwise intersect. Moreover, $T_{C_{s+1}}$ intersects each of these subtrees. Indeed, $r\in C_{s+1}\cap B$ and $B$ intersects each of $C_1,\dots,C_s$, so $T_{C_{s+1}}$ intersects each of $T_{C_1},\dots,T_{C_s}$. Also, some edge of $G$ joins $C_{s+1}$ and $D_{s+1}$, so $T_{C_{s+1}}$ intersects $T_{D_{s+1}}$. Together with the properties listed above, this implies that $C_1$, $D_1$, \dots, $C_{s + 1}$, $D_{s + 1}$ witness that $D_{s + 1}$ is $(\ell_1, \dots, \ell_s, \ell)$-enveloped. This argument also works when $s = 0$. Hence
    \[
    \BFS{\ell}(G[X]) \leq 2 + \BFS{\ell}(G[D_{s + 1}]) \leq 2 +
    f(\ell_1, \dots, \ell_s, \ell),
    \]
    and \eqref{goal} holds for $X$.

    Otherwise, for some $j\in[s]$, there is no edge of $G$ between $C_j$ and $D_{s + 1}$.
    Let $t$ be the minimum such $j$.
    Recall that $D_{s + 1} \subseteq D_s \subseteq \dots \subseteq D_t$, and that $D_t$ is contained in the ball of radius $\ell_t$ in $G[C_t \cup D_t]$ centred at $C_t$.
    Let $d$ be the distance between $C_t$ and $D_{s + 1}$ in $G[C_t \cup D_t]$. Then $d\leq\ell_t$. Since $D_{s+1}\subseteq D_t$ is disjoint from $C_t$ and there is no edge between $C_t$ and $D_{s+1}$, we have $d \geq 2$.
    Let $C_t'$ be the ball of radius $d - 1$ in $G[C_t \cup D_t]$ centred at $C_t$, and let $D'_t:=D_t \setminus C'_t$.
    Then $G[C'_t]$ is connected (since $G[C_t]$ is connected), there is an edge of $G$ between $C'_t$ and $D_{s + 1}$ (by the choice of $d$), $D_{s + 1} \subseteq D'_t$ (since every vertex of $D_{s+1}$ is at distance at least $d$ from $C_t$), and $C'_t \cup D'_t = C_t \cup D_t$ (since $C_t\subseteq C'_t\subseteq C_t\cup D_t$). We claim that $C_1, D_1, \dots, C_{t - 1}, D_{t - 1}, C'_t, D'_t$ witness that $D_{s + 1}$ is $(\ell_1, \dots, \ell_{t - 1}, \ell_t - 1)$-enveloped.

    We have already checked that $G[C_1],\dots,G[C_{t-1}],G[C'_t],G[D_{s+1}]$ are connected.
    Since $C'_t \supseteq C_t$, the subtrees $T_{C_1}, \dots, T_{C_{t - 1}}, T_{C'_t}$ pairwise intersect. Also, by the minimality of $t$ and the construction of $C'_t$, there is an edge of $G$ between $D_{s + 1}$ and each of $C_1, \dots, C_{t - 1}, C'_t$. Therefore $T_{C_1}$, \dots, $T_{C_{t - 1}}$, $T_{C'_t}$, $T_{D_{s + 1}}$ pairwise intersect.
    By construction, $C'_t$ and $D'_t$ are disjoint.
    If $t\geq 2$, then $C'_t \cup D'_t = C_t \cup D_t \subseteq D_{t - 1}$.
    Next, consider a vertex $w\in D'_t$. Since $w\in D_t$, there is a shortest path $Q$ in $G[C_t \cup D_t]$ from $C_t$ to $w$ of length at most $\ell_t$. Since $w\notin C'_t$, this length is at least $d$. The vertex of $Q$ at distance $d-1$ from $C_t$ is in $C'_t$. Thus $w$ is at distance at most $\ell_t - (d - 1) \leq \ell_t - 1$ from $C'_t$ in $G[C_t \cup D_t] = G[C'_t \cup D'_t]$. That is, $D'_t$ is contained in the ball of radius $\ell_t-1$ in $G[C'_t \cup D'_t]$ centred at $C'_t$.
    Finally, we have already checked that $D_{s + 1} \subseteq D'_t$.
    Thus $D_{s + 1}$ is $(\ell_1, \dots, \ell_{t - 1}, \ell_t - 1)$-enveloped, and
    \[
    \BFS{\ell}(G[X]) \leq  2 + \BFS{\ell}(G[D_{s + 1}]) \leq 2 + f(\ell_1, \dots, \ell_{t - 1}, \ell_t - 1).
    \]
    Hence \eqref{goal} holds for $X$.

    This completes the proof of \eqref{goal}. Thus $f$ satisfies all the hypotheses of \cref{lem:crazy-function-2} with $\alpha=2$. By \cref{lem:crazy-function-2}, $f(\sigma) \leq 2\binom{k+\ell}{\ell}$ for every $\sigma \in \set{0, 1, \dots, \ell}^\ast$. The vertex-set of every component of $G$ is $()$-enveloped, and $\BFS{\ell}(G)$ is the maximum of $\BFS{\ell}$ over the components of $G$. Therefore $\BFS{\ell}(G) \leq f(()) \leq 2\tbinom{k + \ell}{\ell} = 2\binom{\tw(G) + \ell}{\ell}$,
    as desired.
\end{proof}

Since every graph of treewidth $k$ is $K_{k+2}$-minor-free, \cref{BFS-Hadwiger} generalises \cref{BFS-Treewidth2} with a slightly worse bound. In the case $\ell=1$, \cref{MinorBFS1} (with $t=\tw(G)+2$) implies that $\bfs{1}(G)\leq\BFS{1}(G)\leq\tw(G)+1$, which improves the bound $2(\tw(G)+1)$ given by \cref{BFS-Treewidth2} by a factor of $2$.

\subsection{Treewidth Variants}
\label{ttw-tpw}

This subsection considers two variants of treewidth from the literature, namely layered treewidth and tree-treewidth. Combined with the results of \cref{ce-sec-ITW-TW,ce-sec-BFS-TW}, these variants give bounds on iterated treewidth and related parameters for planar graphs and, more generally, for graphs of bounded Euler genus and for graphs excluding a fixed minor.

The \defn{layered treewidth $\ltw(G)$} of a graph $G$ is the minimum integer $k$ such that $G$ has a tree-decomposition $(B_x:x\in V(T))$ and a layering $(V_0,V_1,\dots)$ such that $|B_x\cap V_i|\leq k$ for each $x\in V(T)$ and each integer $i\geq 0$. Layered treewidth was introduced by \citet{DMW17} and is now widely studied~\citep{DMW17,DEW17,BDJMW22,DEJMW20,HKW}, with applications to asymptotic dimension~\citep{BBEGLPS24} and clustered colouring~\citep{LW1,LW2,LW3}, for example.

Fix an integer $\ell\geq 1$ and a graph $G$, and let $k:=\ltw(G)$. Let $(B_x:x\in V(T))$ and $(V_0,V_1,\dots)$ be a tree-decomposition and a layering of $G$ that witness that $\ltw(G)=k$. For each $i\geq 0$, let $G_i:=G[V_i\cup V_{i+1}\cup \dots\cup V_{i+\ell-1}]$. Then $(B_x\cap V(G_i):x\in V(T))$ is a tree-decomposition of $G_i$ in which each bag has at most $\ell k$ vertices. Thus $\tw(G_i)\leq \ell k-1$.
By \cref{LAY-BFS} and \cref{BFS-Treewidth2}, $\LAY{\ell}(G_i) \leq \BFS{\ell}(G_i) \leq 2 \binom{(\ell k-1)+\ell}{\ell}$ for each $i\geq 0$.
If $G$ is connected and not complete, then it follows from the definition of $\LAY{\ell}$ that
\[\LAY{\ell}(G)\leq 2 \binom{\ell(k+1)-1}{\ell}+1.\]
This bound also holds if $G$ is complete, since then $|V(G)|\leq 2k$ (as $V(G)$ is contained in some bag and in at most two layers), and $\binom{\ell(k+1)-1}{\ell}\geq\ell k\geq k$. By considering each component separately, the bound also holds if $G$ is disconnected.
Moreover, if $G$ is connected and the above layering is a BFS layering, then the same argument shows that
\[\BFS{\ell}(G) \leq 2 \binom{\ell(k+1)-1}{\ell}+1.\]
These results give bounds for various graph classes. For example, \citet{DMW17} showed that every connected planar graph $G$ has layered treewidth at most $3$ with respect to a BFS layering. Since $\binom{n}{\ell}\leq(\frac{en}{\ell})^\ell$, this result implies that $\LAY{\ell}(G) \leq \BFS{\ell}(G) \leq 2 \binom{4\ell-1}{\ell}+1 \leq 2 (4e)^\ell+1$ for every planar graph $G$. More generally, \citet{DMW17} showed that every connected graph $G$ with Euler genus $g$ has layered treewidth at most $2g+3$ with respect to a BFS layering. This result implies that $\LAY{\ell}(G) \leq \BFS{\ell}(G) \leq 2\binom{\ell(2g+4)-1}{\ell}+1\leq 2 (e(2g+4))^\ell+1$ for every graph $G$ with Euler genus $g$.

\citet{LNW} defined the \defn{tree-treewidth} of a graph $G$, denoted $\ttw(G)$, to be the minimum integer $k$ such that $G$ has a tree-decomposition $(B_x:x\in V(T))$ with $\tw(G[B_x])\leq k$ for each $x\in V(T)$.
Applying \cref{BoundsTrewidthPathwidth} to $G[B_x]$ for each bag $B_x$ of such a tree-decomposition shows that every graph $G$ satisfies $\itw(G) \leq \tfrac12( \ttw(G)+3 )+1$ and
$\ITW(G)\leq  \ttw(G)+3$.
For example, \citet{LNW} showed that $\ttw(G)\leq 3$ for every planar graph $G$. It follows that
$\itw(G) \leq 4$ and $\ITW(G)\leq 6$ for every planar graph $G$.
The bound $\ITW(G)\leq 6$ is tight, since the octahedron $K_{2,2,2}$ is planar and $\ITW(K_{2,2,2})=6$ by \cref{TWH-CompleteMultipartite}. However, the bound $\itw(G)\leq 4$ can be improved, as shown in \cref{Boxicity}.
More generally, \citet{LNW} showed that graphs excluding a fixed minor, and even graphs excluding a fixed odd minor, have bounded tree-treewidth.
This result implies upper bounds on
$\itw(G)$ and $\ITW(G)$ for such graphs $G$, but these bounds are much larger than those obtained by the direct method presented in \cref{Minors-ITW}.

\section{Minors}

This section studies our parameters on graph classes defined by an excluded minor. \Cref{Minors-ITW} shows that $\itw$ and $\ITW$ are bounded by a linear function of $t$ for $K_t$-minor-free graphs, \cref{Minors-BFS} shows that $\BFS{\ell}$ is bounded for $K_t$-minor-free graphs, and the final subsection considers variants of the minor relation.

\subsection{Iterated Treewidth}
\label{Minors-ITW}

This subsection considers the iterated treewidth and iterated pathwidth of graphs defined by an excluded minor. A graph $H$ is a \defn{minor} of a graph $G$ if a graph isomorphic to $H$ can be obtained from $G$ by vertex deletions, edge deletions and edge contractions. A graph $G$ is \defn{$H$-minor-free} if $H$ is not a minor of $G$. Let $G$ be a $K_t$-minor-free graph. 
Hadwiger's Conjecture~\citep{Hadwiger43} asserts that $\chi(G)\leq t-1$. Very recently, \citet{NS26} proved that $\chi(G)\in O(t)$, the so-called Linear Hadwiger Conjecture, with a large hidden constant (also see \citep{Wood26Tweaking,LinearListHadwiger26}), and Hadwiger's Conjecture itself was disproved~\citep{HadwigerDisproof26}.
By \cref{TWS-ChromaticNumber,PWS-ChromaticNumber,TWH-PWH-ChromaticNumber}, it follows that
$\ITW(G)\leq \IPW(G)\in O(t)$ and $\itw(G)\leq \ipw(G)\in O(t)$. Moreover, $\lay{1}(G)\leq\ceil{\log_2\chi(G)}\in O(\log t)$ by \cref{lay-chi}.

\cref{KtMinorFree} below proves the explicit bounds $\itw(G)\leq 2t-3$ and $\ITW(G)\leq 2t-3$ for $t\geq 3$. The following definition is helpful. A graph $G$ is \defn{nearly $K_t$-minor-free} if $V(G)=\emptyset$ or $G-v$ is $K_t$-minor-free for some $v\in V(G)$. A set $S$ of vertices in a graph $G$ is \defn{nearly $K_t$-minor-free} if $G[S]$ is nearly $K_t$-minor-free. The following key lemma, which is of independent interest, enables an induction on $t$.

\begin{lem}
\label{FindDecomp}
For every integer $t\geq 2$, every $K_t$-minor-free graph $G$ has a tree-decomposition such that every bag is nearly $K_{t-1}$-minor-free. 
\end{lem}

\begin{proof}
The idea is to choose a suitable tree-decomposition (defined below) that minimises a potential function, and then show that every leaf bag is contained in the bag of its parent. A \defn{leaf} of a rooted tree $T$ is a non-root node of degree 1. Say a rooted tree-decomposition $(B_x:x\in V(T))$ of $G$ is \defn{suitable} if every non-leaf bag is nearly $K_{t-1}$-minor-free. There exists a suitable tree-decomposition. For example, for every vertex $v$, the tree-decomposition with root bag $\{v\}$ and one leaf bag $V(G)$ is suitable. If $(B_x:x\in V(T))$ is a suitable tree-decomposition of $G$ and $z$ is a leaf of $T$ with parent $p$, then define the \defn{weight} of $z$ to be $|B_z\setminus B_p|$. Let $(B_x:x\in V(T))$ be a suitable tree-decomposition of $G$ that minimises the sum, taken over all leaves $z$ of $T$, of the square of the weight of $z$.

Consider a leaf $z$ of $T$ with parent $p$. We first show that $G[B_z\setminus B_p]$ is connected. Suppose for the sake of contradiction that $G[B_z\setminus B_p]$ is disconnected. Let $C_1,\dots,C_b$ be the components of $G[B_z\setminus B_p]$, where $b\geq 2$. Let $T'$ be obtained from $T$ by replacing $z$ with nodes $z_1,\dots,z_b$, each adjacent to $p$, where $B_{z_i}:= V(C_i)\cup (B_z\cap B_p)$. Since there is no edge between distinct $C_i$ and $C_j$, and every edge with both endpoints in $B_z\cap B_p$ has both endpoints in $B_p$, it follows that $(B_x:x \in V(T'))$ is a suitable tree-decomposition of $G$. The leaf $z$ with weight $\sum_i|V(C_i)|$ is replaced by the leaves $z_1,\dots,z_b$ with weights $|V(C_1)|,\dots,|V(C_b)|$. Since $b\geq 2$, we have $\sum_i|V(C_i)|^2 < (\sum_i|V(C_i)|)^2$, which contradicts the choice of $(B_x:x\in V(T))$. So $G[B_z\setminus B_p]$ is connected.

We now show that every leaf has weight $0$. Suppose for the sake of contradiction that there is a leaf $z$ of $T$ with parent $p$, such that $B_z\setminus B_p\neq\emptyset$ (that is, $z$ has positive weight). Let $N$ be the set of vertices in $B_z\cap B_p$ that have a neighbour in $B_z\setminus B_p$. Then $G[N]$ is $K_{t-1}$-minor-free, since otherwise $G$ would contain a $K_t$-minor (obtained by adding the connected set $B_z\setminus B_p$ as a new branch set to a $K_{t-1}$-minor in $G[N]$). Let $T'$ be obtained from $T$ by replacing the edge $z p$ by a path $z,q,p$, where $q$ is a new node. Let $v$ be any vertex in $B_z\setminus B_p$. Define $B_q:=N\cup\{v\}$, which is nearly $K_{t-1}$-minor-free since $G[B_q]-v=G[N]$. Replace $B_z$ by $B'_z:=(B_z\setminus B_p)\cup N$. Vertices in $(B_z\cap B_p)\setminus N$ have no neighbour in $B_z\setminus B_p$, so all their incident edges within $B_z$ are covered by $B_p$. Every vertex in $N$ is in $B'_z$, $B_q$ and $B_p$. Since $q$ is not a leaf of $T'$ and $B_q$ is nearly $K_{t-1}$-minor-free, it follows that $(B_x:x\in V(T'))$ (with $B'_z$ in place of $B_z$) is a suitable tree-decomposition of $G$. Note that $z$ is a leaf of $T'$ with weight $|B'_z\setminus B_q|=|B_z\setminus B_p|-1$. So the weight of $z$ in $T'$ is strictly less than the weight of $z$ in $T$. The weight of every other leaf is unchanged. This contradicts the choice of $(B_x:x\in V(T))$. So every leaf of $T$ has weight 0. That is, every leaf $z$ of $T$ with parent $p$ satisfies $B_z\subseteq B_p$. Since $B_p$ is nearly $K_{t-1}$-minor-free, so is $B_z$. Thus every bag of $T$ is nearly $K_{t-1}$-minor-free, as desired. 
\end{proof}

In \cref{FindDecomp}, one cannot replace ``nearly $K_{t-1}$-minor-free'' by ``$K_{t-1}$-minor-free'', since $K_{t-1}$ itself would be a counterexample. Indeed, $K_{t-1}$ is $K_t$-minor-free, and every tree-decomposition of $K_{t-1}$ has a bag containing all $t-1$ vertices.

\begin{thm}
\label{KtMinorFree}
For every integer $t\geq 2$, for every $K_t$-minor-free graph $G$, 
\[\itw(G)\leq 2t-3.\]
Moreover, if $t\geq 3$, then $\ITW(G) \leq 2t-3$.
\end{thm}

\begin{proof}
If $t=2$, then $E(G)=\emptyset$, so $G$ has a tree-decomposition in which each bag has one vertex, implying $\itw(G)\leq 1=2t-3$. (In this case, $\ITW(G)=2$ if $G$ has at least two vertices, which is why the second claim assumes $t\geq 3$.) Since $\itw(G)\leq\ITW(G)$, it now suffices to show that $\ITW(G) \leq 2t-3$ for $t\geq 3$, which we prove by induction on $t$. If $t=3$, then $G$ is a forest, and combining the tree-decompositions in the proof of \cref{Trees} for the components of $G$ gives a tree-decomposition of $G$ in which each bag is a clique with at most two vertices. Thus $\ITW(G)\leq 1+2=3=2t-3$. Now assume that $t\geq 4$ and the result holds for $t-1$. If $G$ is complete, then $\ITW(G)=|V(G)|\leq t-1\leq 2t-3$. Now assume that $G$ is not complete. By \cref{FindDecomp}, $G$ has a tree-decomposition such that every bag is nearly $K_{t-1}$-minor-free. Consider a non-empty bag $B$ of this tree-decomposition. Then $G[B]-v$ is $K_{t-1}$-minor-free for some $v\in B$. By induction, $\ITW(G[B]-v)\leq 2(t-1)-3=2t-5$. By \cref{DeleteVertex}, $\ITW(G[B])\leq 2t-4$. This bound also holds for empty bags. By the definition of $\ITW$, it follows that $\ITW(G)\leq 2t-3$.
\end{proof}

The bounds in \cref{KtMinorFree} can be improved to $\itw(G)\leq 2t-6$ and $\ITW(G)\leq 2t-4$ for $t\geq 4$. To see this, run the induction in the proof of \cref{KtMinorFree} separately for $\itw$ and for $\ITW$ (using \cref{DeleteVertex} for each parameter), with base case $t=4$. In the base case, every $K_4$-minor-free graph $G$ has treewidth at most 2, so \cref{BoundsTrewidthPathwidth} implies that $\itw(G)\leq 2$ and $\ITW(G)\leq 4$.
For $t=5$, the resulting bound $\ITW(G)\leq 6$ is best possible, even for planar graphs, since $K_{2,2,2}$ is planar and $\ITW(K_{2,2,2})=6$. The bound $\ITW(G)\leq 6$ for $K_5$-minor-free graphs $G$ also follows from a result of \citet{LNW}, who showed that every $K_5$-minor-free graph has a tree-decomposition in which every bag induces a subgraph of treewidth at most 3. By \cref{BoundsTrewidthPathwidth}, each such bag induces a subgraph with $\ITW$ at most $5$, implying that $\ITW(G)\leq 6$.

In general, \cref{KtMinorFree} is within a constant factor of optimal. If $G$ is the complete $m$-partite graph $K_{2,\dots,2}$, then $\itw(G)=m$ by \cref{CompleteMultipartite}, $\ITW(G)=2m$ by \cref{TWH-CompleteMultipartite}, and the largest complete minor in $G$ has $\floor{\frac32 m}$ vertices (see \citep{BJW11,Wood10,Ivanco88}). Thus $G$ is $K_t$-minor-free when $m=\floor{\frac13(2t-1)}$. For $t\geq 5$, it is an open problem to determine the maximum of $\itw(G)$ taken over all $K_t$-minor-free graphs $G$. This maximum is at least $\floor{\frac13(2t-1)}$ and at most $2t-6$. For $t=4$, these two bounds both equal $2$. Similarly, for $t\geq 6$, it is an open problem to determine the maximum of $\ITW(G)$ taken over all $K_t$-minor-free graphs $G$. This maximum is at least $\max\{t-1,2\floor{\frac13(2t-1)}\}$ (because $\ITW(K_{t-1})=t-1$) and at most $2t-4$. For $t=4$ and $t=5$, these two bounds coincide. For example, for $t=4$, the upper bound $\ITW(G)\leq 2t-4=4$ is attained by $C_4=K_{2,2}$, which is $K_4$-minor-free and satisfies $\ITW(C_4)=4$.

\subsection{Excluded Minors and Iterated BFS}
\label{Minors-BFS}

This subsection shows that, for every $\ell\geq 1$, $\BFS{\ell}$ (and thus $\bfs{\ell}$) is bounded by a polynomial function of $t$ for $K_t$-minor-free graphs. By \cref{tws-pws-lay-bfs}, the result for $\ell=2$ gives another proof that $\ITW$ and $\IPW$ are bounded for $K_t$-minor-free graphs, although with a weaker bound than in \cref{Minors-ITW}. 
We start with the well-known $\ell=1$ case. 

\begin{lem}
\label{MinorBFS1}
For every integer $t\geq 2$, for every $K_t$-minor-free graph $G$, 
\[\bfs{1}(G)\leq \BFS{1}(G)\leq t-1.\]
\end{lem}

\begin{proof}
By \cref{bfs-BFS}, it suffices to show that $\BFS{1}(G)\leq t-1$, which we prove by induction on $t$. If $t=2$ then $E(G)=\emptyset$ and $\BFS{1}(G)=1$, as desired. Now assume that $t\geq 3$. Let $G$ be a $K_t$-minor-free graph. Since $\BFS{1}$ of a graph is the maximum over its components, and every complete $K_t$-minor-free graph has at most $t-1$ vertices, we may assume that $G$ is connected and not complete. Let $r$ be any vertex in $G$. For each $i\geq 0$, let $V_i:=\{v\in V(G):\dist_G(r,v)=i\}$. Then $V_0=\{r\}$, so $G[V_0]$ is $K_{t-1}$-minor-free. For $i\geq 1$, the graph $G[V_i]$ is $K_{t-1}$-minor-free, since $G[V_0\cup\dots\cup V_{i-1}]$ is connected and every vertex in $V_i$ has a neighbour in $V_{i-1}$. (Otherwise, adding $V_0\cup\dots\cup V_{i-1}$ as a new branch set to a $K_{t-1}$-minor in $G[V_i]$ would give a $K_t$-minor in $G$.) By induction, $\BFS{1}(G[V_i])\leq t-2$ for each $i\geq 0$. By the definition of $\BFS{1}$ applied with the BFS layering rooted at $r$, it follows that $\BFS{1}(G)\leq t-1$, as desired.
\end{proof}

The proof for $\ell\geq 2$ is a variant of the proof of \cref{BFS-Treewidth2}. In the proof of \cref{BFS-Treewidth2}, the root of each BFS layering is chosen in a bag that intersects each of the sets $C_1,\dots,C_s$. No such bag is available in a $K_t$-minor-free graph. Instead, we choose the root $v$ arbitrarily, and for each $j\in[s]$, we join $v$ by a shortest path in the current graph to a vertex with a neighbour in $C_j$. Each such path has at most one vertex in each BFS layer rooted at $v$, so deleting these paths costs at most $(t-2)\ell$ in each window, as in the proof of \cref{BFS-Pathwidth}. The new set $C_{s+1}$ contains these paths, so the sets $C_1,\dots,C_{s+1}$ pairwise touch. Thus they form a clique minor, which bounds $s$.

\begin{thm}
\label{BFS-Hadwiger}
For all integers $t\geq 3$ and $\ell\geq 1$, every $K_t$-minor-free graph $G$ satisfies
\[\bfs{\ell}(G)\leq\BFS{\ell}(G)\leq\big(1+(t-2)\ell\big)\tbinom{t-2+\ell}{\ell}.\]
\end{thm}

\begin{proof}
By \cref{bfs-BFS}, it suffices to show the upper bound on $\BFS{\ell}(G)$. Let $k:=t-2$ and $\alpha:=1+(t-2)\ell$. Recall that two sets of vertices \defn{touch} if they intersect or some edge of $G$ joins them.

For a set $X\subseteq V(G)$ and integers $\ell_1,\dots,\ell_s\in\{0,1,\dots,\ell\}$, say that $X$ is \defn{$(\ell_1,\dots,\ell_s)$-enveloped} if $X\neq\emptyset$ and there are sets $C_1,D_1,\dots,C_s,D_s\subseteq V(G)$ such that:
\begin{itemize}
\item $C_1,\dots,C_s$ are non-empty, and $G[C_1],\dots,G[C_s],G[X]$ are connected,
\item $C_1,\dots,C_s,X$ pairwise touch,
\item for $i\in[s]$, $C_i$ and $D_i$ are disjoint,
\item for $i\in[s-1]$, $C_{i+1}\cup D_{i+1}\subseteq D_i$,
\item for $i\in[s]$, $D_i$ is contained in the ball of radius $\ell_i$ in $G[C_i\cup D_i]$ centred at $C_i$, and
\item $X\subseteq D_s$ (this condition is vacuous if $s=0$).
\end{itemize}
This is the definition from the proof of \cref{BFS-Treewidth2}, except that $X\neq\emptyset$, and $C_1,\dots,C_s,X$ pairwise touch instead of $T_{C_1},\dots,T_{C_s},T_X$ pairwise intersecting.

Suppose that $X$ is $(\ell_1,\dots,\ell_s)$-enveloped. For $1\leq i<j\leq s$, we have $C_j\subseteq D_i$. For $i\in[s]$, we have $X\subseteq D_s\subseteq D_i$, and $D_i$ is disjoint from $C_i$. So $C_1,\dots,C_s,X$ are pairwise disjoint, and thus are the branch sets of a $K_{s+1}$-model in $G$. Since $G$ is $K_t$-minor-free, $s\leq t-2=k$.

For $\sigma\in\{0,1,\dots,\ell\}^\ast$, define
\[f(\sigma):=\max\{\BFS{\ell}(G[X]):X\subseteq V(G)\text{ is $\sigma$-enveloped}\},\]
where the maximum is $0$ if there is no $\sigma$-enveloped set. We now show that $f$ satisfies the hypotheses of \cref{lem:crazy-function-2}.

Let $\sigma=(\ell_1,\dots,\ell_s)$. First suppose that $\ell_i=0$ for some $i\in[s]$. If $X$ is $\sigma$-enveloped, then $D_i\subseteq C_i$, so $D_i=\emptyset$ and $X\subseteq D_s\subseteq\dots\subseteq D_i=\emptyset$, which is a contradiction. So $f(\sigma)=0$. If $s>k$, then no set is $\sigma$-enveloped by the previous paragraph, so $f(\sigma)=0$. If $\sigma'=(\ell_i:i\in A)$ is a subsequence of $\sigma$ and $X$ is $\sigma$-enveloped, then $(C_i,D_i:i\in A)$ witnesses that $X$ is $\sigma'$-enveloped. So $f(\sigma)\leq f(\sigma')$. This establishes the first three hypotheses of \cref{lem:crazy-function-2}.

For the fourth hypothesis, assume that $\sigma$ has no zero entry. We may assume that $s\leq k$, since otherwise $f(\sigma)=0$. Let $X$ be a $\sigma$-enveloped set, witnessed by $C_1,D_1,\dots,C_s,D_s$. It suffices to show that
\begin{equation}
\label{goalHadwiger}
\BFS{\ell}(G[X])\leq\alpha+\max\Big\{f(\ell_1,\dots,\ell_s,\ell),\max_{j\in[s]}f(\ell_1,\dots,\ell_{j-1},\ell_j-1)\Big\}.
\end{equation}
If $G[X]$ is complete, then $|X|\leq t-1$ since $G$ is $K_t$-minor-free, so $\BFS{\ell}(G[X])=|X|\leq t-1\leq\alpha$, as desired. Now assume that $G[X]$ is not complete.

Let $v$ be any vertex in $X$. For each $j\in[s]$, since $X$ and $C_j$ touch and are disjoint, some vertex $x_j\in X$ has a neighbour in $C_j$. Let $Q_j$ be a shortest path in $G[X]$ from $v$ to $x_j$. Let $H:=\{v\}\cup V(Q_1)\cup\dots\cup V(Q_s)$. So $G[H]$ is connected. Let $(V_0,V_1,\dots)$ be the BFS layering of $G[X]$ rooted at $v$. For $i\geq 0$, let $G_i:=G[V_i\cup\dots\cup V_{i+\ell-1}]$. Each $Q_j$ has at most one vertex in each layer, and $V_0=\{v\}$. So $|V(G_i)\cap H|\leq\max\{1,s\}\,\ell\leq(t-2)\ell$ for each $i\geq 0$. By the definition of $\BFS{\ell}$ (with root $v$) and by \cref{BFS-Delete},
\[\BFS{\ell}(G[X])\leq 1+\max_{i\geq 0}\BFS{\ell}(G_i)\leq \alpha+\max_{i\geq 0}\BFS{\ell}(G_i-H).\]
If $G_i-H$ is empty for each $i\geq 0$, then $\BFS{\ell}(G[X])\leq\alpha$, as desired. Otherwise, there is an integer $i\geq 0$ and a component of $G_i-H$, with vertex-set $D$ say, such that $\BFS{\ell}(G[X])\leq\alpha+\BFS{\ell}(G[D])$.

Let $C$ be the vertex-set of the component of $G[X\setminus D]$ containing $v$. Since $G[H]$ is connected, $v\in H$ and $H\cap D=\emptyset$, we have $H\subseteq C$. So $x_j\in C$, and $C$ touches $C_j$ for each $j\in[s]$.

We now show that $D$ is contained in the ball of radius $\ell$ in $G[C\cup D]$ centred at $C$. Let $w\in D\cap V_m$, where $i\leq m\leq i+\ell-1$. Let $w_m,w_{m-1},\dots,w_0$ be a path in $G[X]$ with $w_m=w$, $w_0=v$, and $w_p\in V_p$ for each $p$. Since $v\in H$, we have $v\notin D$. Let $q$ be maximum such that $w_q\notin D$. If $q\geq i$, then $w_q\in V(G_i)\setminus D$ is adjacent to $w_{q+1}\in D$, so $w_q\in H\subseteq C$. Otherwise, $q=i-1$ (since $w_{q+1}\in D\subseteq V(G_i)$), and $w_q,\dots,w_0$ is a path in $G[X\setminus D]$, so $w_q\in C$. In both cases, $w_m,\dots,w_q$ is a path in $G[C\cup D]$ from $w$ to $C$ of length $m-q\leq\ell$, as desired. In particular, since $D\neq\emptyset$, the sets $C$ and $D$ touch.

First suppose that $D$ touches each of $C_1,\dots,C_s$. Let $C_{s+1}:=C$ and $D_{s+1}:=D$. Then $C_{s+1}$ is non-empty, $G[C_{s+1}]$ and $G[D]$ are connected, $C_1,\dots,C_{s+1},D$ pairwise touch, $C_{s+1}\cap D_{s+1}=\emptyset$, $C_{s+1}\cup D_{s+1}\subseteq X\subseteq D_s$, and $D_{s+1}$ is contained in the ball of radius $\ell$ in $G[C_{s+1}\cup D_{s+1}]$ centred at $C_{s+1}$. So $C_1,D_1,\dots,C_{s+1},D_{s+1}$ witness that $D$ is $(\ell_1,\dots,\ell_s,\ell)$-enveloped, and $\BFS{\ell}(G[X])\leq\alpha+f(\ell_1,\dots,\ell_s,\ell)$, as desired.

Otherwise, let $j$ be the minimum element of $[s]$ such that $D$ does not touch $C_j$. Let $d$ be the distance between $C_j$ and $D$ in $G[C_j\cup D_j]$. Since $\emptyset\neq D\subseteq X\subseteq D_j$, we have $2\leq d\leq\ell_j$. Let $C'_j$ be the ball of radius $d-1$ in $G[C_j\cup D_j]$ centred at $C_j$, and let $D'_j:=D_j\setminus C'_j$. As shown in the proof of \cref{BFS-Treewidth2}, $G[C'_j]$ is connected, $C'_j$ touches $D$, $D\subseteq D'_j$, $C'_j\cup D'_j=C_j\cup D_j$ (which is contained in $D_{j-1}$ if $j\geq 2$), and $D'_j$ is contained in the ball of radius $\ell_j-1$ in $G[C'_j\cup D'_j]$ centred at $C'_j$. By the minimality of $j$, $D$ touches $C_i$ for each $i<j$. Since $C_j\subseteq C'_j$, the set $C'_j$ touches $C_i$ for each $i<j$. So $C_1,D_1,\dots,C_{j-1},D_{j-1},C'_j,D'_j$ witness that $D$ is $(\ell_1,\dots,\ell_{j-1},\ell_j-1)$-enveloped, and $\BFS{\ell}(G[X])\leq\alpha+f(\ell_1,\dots,\ell_{j-1},\ell_j-1)$, as desired.

This proves \eqref{goalHadwiger}. By \cref{lem:crazy-function-2}, $f(\sigma)\leq\alpha\binom{k+\ell}{\ell}$ for every $\sigma\in\{0,1,\dots,\ell\}^\ast$. The vertex-set of each component of $G$ is $()$-enveloped, and $\BFS{\ell}(G)$ is the maximum of $\BFS{\ell}$ over the components of $G$. Hence
\[\BFS{\ell}(G)\leq f(())\leq\big(1+(t-2)\ell\big)\tbinom{t-2+\ell}{\ell}.\qedhere\]
\end{proof}

\subsection{Minor Variants}

This subsection shows that the methods of \cref{Minors-ITW} and of the previous subsection extend to two variants of graph minors, namely odd minors and dominating minors. For odd minors, we combine \cref{KtMinorFree} with \cref{TWS-ChromaticNumber}.

A \defn{model} of a graph $X$ in a graph $G$ is a function $\phi$ such that:
\begin{itemize}
\item $\phi(x)$ is a non-empty subtree of $G$ for each $x\in V(X)$,
\item $V(\phi(x))\cap V(\phi(y))=\emptyset$ for distinct $x,y\in V(X)$, and
\item for each edge $xy\in E(X)$, $\phi(xy)$ is an edge of $G$ with one endpoint in $V(\phi(x))$ and the other endpoint in $V(\phi(y))$.
\end{itemize}
Observe that $X$ is a minor of $G$ if and only if there is a model of $X$ in $G$. A model $\phi$ of $X$ in $G$ is \defn{odd} if there is a $2$-colouring of $\bigcup_{x\in V(X)}V(\phi(x))$ such that both endpoints of $\phi(xy)$ receive the same colour for each edge $xy\in E(X)$, and $\phi(x)$ is properly coloured for each $x\in V(X)$ (that is, adjacent vertices in $\phi(x)$ receive distinct colours). For a graph $X$, a graph $G$ is \defn{odd-$X$-minor-free} if there is no odd model of $X$ in $G$.

A graph $G$ has an odd model of $K_3$ if and only if $G$ has an odd cycle. Thus $G$ is odd-$K_3$-minor-free if and only if $G$ is bipartite. Much more generally, Gerards and Seymour conjectured (see \citep{JT95,GGRSV09}) that every odd-$K_t$-minor-free graph is $(t-1)$-colourable. \citet{KSSW25} recently disproved this conjecture by constructing a class of odd-$K_t$-minor-free graphs with chromatic number at least $(\frac32-o(1))t$. \citet{Steiner22} showed that the maximum chromatic number of odd-$K_t$-minor-free graphs is at most twice the maximum chromatic number of $K_t$-minor-free graphs. So by the Linear Hadwiger Theorem~\citep{NS26}, every odd-$K_t$-minor-free graph $G$ is $O(t)$-colourable, and thus $\LAY{1}(G)\in O(t)$ by \cref{LAY-chi} and $\lay{1}(G)\in O(\log t)$ by \cref{lay-chi}. Steiner's argument leads to the following explicit upper bounds.

\begin{thm}
\label{OddMinor}
For every integer $t\geq 2$ and every odd-$K_t$-minor-free graph $G$,
\begin{align*}
 \itw(G)  \leq  4t-5    \text{ and }   & \ITW(G) \leq 5t-6  \\
\ipw(G)  \leq  8t-10   \text{ and }   & \IPW(G) \leq 10t-12.
\end{align*}
\end{thm}

\begin{proof}
\citet{Steiner22} showed that $G$ has a vertex-partition $X_1,\dots,X_m$ such that $G[X_i]$ is connected and bipartite for every $i\in[m]$, and contracting each $X_i$ into a single vertex $x_i$ yields a $K_t$-minor-free graph $H$. If $H$ is complete, then $|V(H)|\leq t-1$, so $V(G)$ is the union of at most $t-1$ of the sets $X_i$, and $\itw(G)\leq\chi(G)\leq 2t-2\leq 4t-5$ by \cref{TWS-ChromaticNumber}. Now assume that $H$ is not complete. By \cref{KtMinorFree}, $H$ has a recursive system of tree-decompositions of depth at most $2t-3$ such that each unrefined bag is a clique of $H$. Since $H$ is $K_t$-minor-free, each unrefined bag has size at most $t-1$. Replace every instance of $x_i$ by $X_i$ (for each $i\in[m]$) to obtain a recursive system of tree-decompositions of $G$ of depth at most $2t-3$, in which each unrefined bag is the union of at most $t-1$ of the sets $X_1,\dots,X_m$. Since each $G[X_i]$ is bipartite, the subgraph of $G$ induced by each unrefined bag is $(2t-2)$-colourable, and thus has $\itw$ at most $2t-2$ by \cref{TWS-ChromaticNumber}. Refining each unrefined bag by a recursive system that witnesses this bound shows that $\itw(G)\leq (2t-3)+(2t-2)=4t-5$. Since $K_t$ has an odd model of $K_t$ (in which each branch set is a single vertex and all vertices receive the same colour), $\omega(G)\leq t-1$. By \cref{ITWS-ITW-IPWS-IPW}, $\ITW(G)\leq \itw(G)+\omega(G)\leq (4t-5)+(t-1)=5t-6$. The bounds on $\ipw(G)$ and $\IPW(G)$ now follow from \cref{PW-TW}.
\end{proof}

For $t\geq 4$, the same proof, using the bound $\itw(H)\leq 2t-6$ from the remark after \cref{KtMinorFree} in place of $2t-3$, shows that every odd-$K_t$-minor-free graph $G$ satisfies $\itw(G)\leq 4t-8$, $\ITW(G)\leq 5t-9$, $\ipw(G)\leq 8t-16$ and $\IPW(G)\leq 10t-18$.

We now consider dominating minors, which were introduced by \citet{IW25}. A \defn{dominating $K_t$-model} in a graph $G$ is a sequence $(T_1,\dots,T_t)$ of pairwise disjoint trees in $G$ such that, whenever $1\leq i<j\leq t$, every vertex in $T_j$ has a neighbour in $T_i$. Replacing ``every vertex in $T_j$'' by ``some vertex in $T_j$'' gives the standard definition of a $K_t$-model, and $G$ has such a model if and only if $K_t$ is a minor of $G$. The proof of \cref{FindDecomp} shows that every graph $G$ with no dominating $K_t$-model has a tree-decomposition such that every bag $B$ has a vertex $v$ such that $G[B]-v$ has no dominating $K_{t-1}$-model. The only change in the proof is the following. In the notation of that proof, $G[B_z\setminus B_p]$ is connected and every vertex in $N$ has a neighbour in $B_z\setminus B_p$. So if $(T_1,\dots,T_{t-1})$ were a dominating $K_{t-1}$-model in $G[N]$, then $(T_0,T_1,\dots,T_{t-1})$ would be a dominating $K_t$-model in $G$, where $T_0$ is a spanning tree of $G[B_z\setminus B_p]$.
A proof analogous to that of \cref{KtMinorFree} then shows that $\itw(G)\leq 2t-3$ for every graph $G$ with no dominating $K_t$-model, and that $\ITW(G)\leq 2t-3$ if, in addition, $t\geq 3$. Similarly, the proof of \cref{MinorBFS1} extends to show that for every integer $t\geq 2$, every graph $G$ with no dominating $K_t$-model satisfies $\bfs{1}(G)\leq \BFS{1}(G)\leq t-1$. 
On the other hand, for all integers $\ell\geq 2$ and $t\geq 4$, each of $\LAY{\ell}$, $\lay{\ell}$, $\BFS{\ell}$ and $\bfs{\ell}$ is unbounded on the class of graphs with no dominating $K_t$-model (since $K_n^1$ has no dominating $K_4$-model \citep{IW25}, and $\LAY{\ell}(K_n^1)\to\infty$ as $n\to\infty$ by \cref{ApplyRamsey,lay-LAY}).

\subsection*{Acknowledgements}

This research was initiated at the workshop `\href{https://www.matrix-inst.org.au/events/global-structure-and-geometry-of-graphs/}{Global Structure and Geometry of Graphs}' held in April 2026 at MATRIX in Creswick, Australia. Thanks to the participants, especially Vida Dujmovi\'c, Gwenaël Joret and Pat Morin, for inspiring conversations.

\subsection*{Statement of AI Use}

The main results in the paper were first obtained without using AI, and a complete draft of the paper was written by hand. This included a proof of \cref{BFS-Hadwiger} only in the $\ell\leq 2$ case and using the Graph Minor Structure Theorem. GPT-6 and Claude Opus 5.5 were used to proofread the draft, and they discovered that the proof of \cref{BFS-Treewidth2} for bounded treewidth graphs can be extended to the excluded minor setting, thus proving \cref{BFS-Hadwiger} in full. Claude Opus 5.5 drew the figures.

{\fontsize{10pt}{11pt}\selectfont
\def\soft#1{\leavevmode\setbox0=\hbox{h}\dimen7=\ht0\advance \dimen7
  by-1ex\relax\if t#1\relax\rlap{\raise.6\dimen7
  \hbox{\kern.3ex\char'47}}#1\relax\else\if T#1\relax
  \rlap{\raise.5\dimen7\hbox{\kern1.3ex\char'47}}#1\relax \else\if
  d#1\relax\rlap{\raise.5\dimen7\hbox{\kern.9ex \char'47}}#1\relax\else\if
  D#1\relax\rlap{\raise.5\dimen7 \hbox{\kern1.4ex\char'47}}#1\relax\else\if
  l#1\relax \rlap{\raise.5\dimen7\hbox{\kern.4ex\char'47}}#1\relax \else\if
  L#1\relax\rlap{\raise.5\dimen7\hbox{\kern.7ex
  \char'47}}#1\relax\else\message{accent \string\soft \space #1 not
  defined!}#1\relax\fi\fi\fi\fi\fi\fi}

}
\end{document}